\documentclass[oneside,reqno,a4paper,11pt]{amsart}
\usepackage{bm}
\usepackage{amsfonts}
\usepackage{amsmath,amsfonts,amssymb,amscd,mathrsfs}
\usepackage{cite}
\usepackage{latexsym, epsfig}
\usepackage{CJK,bbm,color,soul,supertabular,longtable,verbatim}
\usepackage[warning, easyold,math]{easyeqn}
\usepackage{graphicx}
\usepackage{color}
\usepackage[toc,page]{appendix}
\usepackage{latexsym, amsfonts,mathrsfs, amsmath, amssymb, amscd, epsfig}
\usepackage{mathrsfs}
\usepackage{ esint }
\usepackage{amsthm}
\usepackage{etex}
\usepackage{epstopdf}
\usepackage{yhmath}
\usepackage{tikz}
\usepackage{hyperref}
\hypersetup{
	colorlinks=true,
	linkcolor=blue,
	anchorcolor=blue,
	citecolor=blue}

\newtheorem {theorem}{Theorem}[section]
\newtheorem {lemma}[theorem]{{\bf Lemma}}
\newtheorem {proposition}[theorem]{\bf Proposition}
\newtheorem {corollary}[theorem]{{\bf Corollary}}

\theoremstyle{remark}
\newtheorem {remark}{{\bf Remark}}[section]

\theoremstyle{definition}
\newtheorem {definition}{{\bf Definition}}[section]
\theoremstyle{plain} \numberwithin {equation}{section}

\graphicspath{{./figure/}{./figures/}{./image/}{./images/}}

\DeclareMathOperator*{\arccot}{arccot}
\begin{document}
	\vspace{1cm}
	
	\title[]{The well-posedness of the axisymmetric incompressible cavity flow with swirl and vorticity$^*$}
\author[Jianfeng Cheng,\\Lu Liu,\\Zhenlei Pei]{Jianfeng Cheng$^{1}$, Lu Liu$^{1}$ $^\dag$, Zhenlei Pei$^{2}$ }	
\thanks{$^1$Department of Mathematics, Sichuan University, Chengdu 610065, P. R. China.}
\thanks{$^2$School of Mathematics and Statistics, Henan University, Kaifeng 475004, P. R. China.}
\thanks{$^*$Cheng is supported in part by National Key R\&D Program of China (No. 2022YFA1007700), National Natural Science Foundation of China (No. 12371237 and No. 12526202) and Sichuan Provincial Natural Science Foundation (No. 2026NSFSCZY0123). Pei is supported in part by National Natural Science Foundation of China (Grant No. 12601422) and Henan Province Postdoctoral Research Initiation Project.}
\thanks{E-Mail: jfcheng@scu.edu.cn (J. Cheng), E-mail: lliu@stu.scu.edu.cn (L. Liu), E-mail: zlpei@henu.edu.cn (Z. Pei).}
\thanks{$\dag$ Corresponding author.}
	\maketitle
	\begin{abstract}
	In the 1980s, Friedman [Axially symmetric cavities in rotational flows, Comm. Partial Differential Equations, 8(1983), pp.949-997]  proved the well-posedness of three-dimensional axisymmetric incompressible cavity flows with zero swirl and special vorticity.  In this paper, we will extend this
result to cases with swirl  and general vorticity. Using the stream function formulation, we reduce the  axisymmetric incompressible cavity flow problem to a nonlinear minimization problem with a free boundary. We construct a Weiss-type monotonicity formula and apply blow-up analysis to establish the regularity of the free boundary. Under suitable structural assumptions on the incoming axial velocity and for sufficiently small incoming swirl, we  establish the existence of a solution to the incompressible cavity flow problem with swirl and general vorticity. Moreover, we show that the free boundary detaches smoothly from the endpoint of the obstacle. Finally, we establish the uniqueness of the constant flow speed on the free boundary.
	\end{abstract}
	
	\begin{center}
		\begin{minipage}{5.5in}
			
		\end{minipage}
	\end{center}
	
	\

	\everymath{\displaystyle}
	\newcommand {\eqdef }{\ensuremath {\stackrel {\mathrm {\Delta}}{=}}}
	
	\def\Xint #1{\mathchoice
		{\XXint \displaystyle \textstyle {#1}} %
		{\XXint \textstyle \scriptstyle {#1}} %
		{\XXint \scriptstyle \scriptscriptstyle {#1}} %
		{\XXint \scriptscriptstyle \scriptscriptstyle {#1}} %
		\!\int}
	\def\XXint #1#2#3{{\setbox 0=\hbox {$#1{#2#3}{\int }$}
			\vcenter {\hbox {$#2#3$}}\kern -.5\wd 0}}
	\def\ddashint {\Xint =}
	\def\dashint {\Xint -}
	\def\clockint {\Xint \circlearrowright } 
	\def\counterint {\Xint \rotcirclearrowleft } 
	\def\rotcirclearrowleft {\mathpalette {\RotLSymbol { -30}}\circlearrowleft }
	\def\RotLSymbol #1#2#3{\rotatebox [ origin =c ]{#1}{$#2#3$}}
	
	\pagenumbering{Roman}
	\setcounter{page}{1}
	\tableofcontents

	\setcounter{page}{1}
	\pagenumbering{arabic}
	\section{Introduction and main results}
	\subsection{Introduction}
	\
	\newline
	\indent
	This paper studies the axisymmetric incompressible cavity flow with swirl and general vorticity, which describes an inviscid steady fluid past an obstacle in a symmetric nozzle. The cavity flow problems commonly arise in both physical experiments and engineering applications, and their mathematical theory has drawn considerable attention from mathematicians and engineers alike. Early work on incompressible cavity flows with vanishing vorticity has produced rich results: Garabedian, Lewy and Schiffer \cite{GLS} proved the existence of solutions for the three-dimensional axisymmetric Riabouchinsky model via variational methods; Gilbarg and Serrin \cite{G,S1,S2} established comparison theorems for elliptic equations with free boundaries, and thereby obtained a series of qualitative results for two-dimensional and axisymmetric free streamline problems; Caffarelli and Friedman \cite{CF} proved the existence of solutions for infinite cavity flow using the Riabouchinsky model as an auxiliary truncation; and subsequently, in collaboration with Alt \cite{AC,ACF6}, established a regularity theory for free boundaries of linear elliptic equations by a variational approach and geometric measure theory, laying the foundation for the well-posedness of related free streamline problems; Friedman and Vogel \cite{FV} investigated the two-dimensional symmetric cavity flow in a channel with an oscillating nozzle wall and showed that the free boundary oscillates no faster than the nozzle wall; Brock \cite{B1,B2} established the existence of solutions to axisymmetric finite cavity flows.
	
	For the case with vorticity but without swirl, Friedman \cite{F} developed a regularity theory for free boundaries of Poisson equations, thereby obtaining the well-posedness of two-dimensional and axisymmetric cavity flows with linear vorticity; Cheng, Du and Zhang established the well-posedness of two-dimensional cavity flow with constant vorticity \cite{CDZ1}; some of the authors of this paper \cite{CP} have also studied the geometric properties of the two-dimensional cavity flow with linear vorticity. For more results on axisymmetric free streamline problems, we refer to \cite{CDX,CGX,CLP,L1,L2,W,WW} and the references therein.
	
	However, to the best of our knowledge, the well-posedness of the axisymmetric incompressible cavity flow with swirl remains open. The main difficulty is that the stream function satisfies an elliptic equation which is both nonlinear and singular near the symmetry axis. Thus, the regularity analysis of the free boundary and the solution becomes highly challenging. At present, well-posedness results for steady ideal fluids with swirl are mostly limited to nozzle flow problems without free boundaries. For example, Duan and Weng \cite{DW} established the well-posedness of compressible subsonic Euler flows in a smooth axisymmetric nozzle; Bae and Weng \cite{BW} extended it to the Euler-Poisson system; Deng, Wang and Xiang \cite{DWX} proved the existence and uniqueness of solutions for compressible subsonic Euler flows in a piecewise smooth axisymmetric nozzle.
	
	Based on the above progress, we will investigate the axisymmetric incompressible cavity flow problem with swirl, which is governed by the steady axisymmetric Euler equations. Using the stream approach, the cavity flow problem is transformed into a Bernoulli-type free boundary problem for a nonlinear elliptic equation of the stream function. We first establish the regularity of the free boundary using a Weiss-type monotonicity formula and blow-up analysis. To overcome the singularity of the elliptic equation that may arise due to the presence of swirl and vorticity, we carefully characterize the structural condition of the right-hand side and prove that a comparison theorem holds. Choosing the velocity on the free boundary as a parameter, we prove that there exists a  parameter such that the cavity flow problem admits a  solution and the free boundary detaches smoothly from the endpoint of the obstacle.
	
	\subsection{ Axisymmetric incompressible cavity flow problem}
	\
	\newline
	\indent
	In this paper, we investigate  a three-dimensional  axisymmetric  incompressible cavity flow  described by the following steady  Euler equations
	\begin{equation}\label{a1}
		\left\{
		\begin{aligned}
			&\nabla\cdot\textbf{u}=0,\\
			&\left(\textbf{u}\cdot\nabla\right)\textbf{u}+\nabla p=0,		
		\end{aligned}
		\right.
	\end{equation}
	where $\textbf{u}=\left(u_1,u_2,u_3\right)\left(\textbf{x}\right)$ is the velocity,   $p=p\left(\textbf{x}\right)$ is the pressure of the flow and $\textbf{x}=\left(x_1,x_2,x_3\right)\in\mathbb{R}^3$.	
	In the cylindrical coordinates, set
	\begin{equation*}
		x_1=x,\quad x_2=y\cos\theta \text{\quad and\quad}x_3=y\sin\theta.
	\end{equation*}
	Then one has
	\begin{equation*}
		\textbf{u}(\textbf{x})=u\left(x,y\right)\textbf{e}_x+v\left(x,y\right)\textbf{e}_y+w\left(x,y\right)\textbf{e}_\theta\text{\quad and\quad}p=p\left(x,y\right),
	\end{equation*}where the orthonormal basis vectors are given by $\boldsymbol{e}_x = (1,0,0)^T$, $\boldsymbol{e}_y = (0, \cos\theta, \sin\theta)^T$, and $\boldsymbol{e}_\theta = (0, -\sin\theta, \cos\theta)^T$.
	Moreover, $u$, $v$ and $w$ represent the axial, radial  and  swirl velocities respectively.
	Through a direct calculation, the Euler equations  \eqref{a1} can be reduced to the following  axisymmetric Euler equations
	\begin{equation}\label{a2}
		\left\{
		\begin{aligned}
			&\partial_x\left(yu\right)+\partial_y\left(yv\right)=0;\\
			&u\partial_xu+v\partial_yu+\partial_xp=0;\\
			&u\partial_xv+v\partial_yv+\partial_yp=\frac{w^2}{y};\\
			&u\partial_x\left(yw\right)+v\partial_y\left(yw\right)=0,
		\end{aligned}
		\right.
	\end{equation}
	and we denote $\mathcal{W}=\mathcal{W}_x\textbf{e}_x+\mathcal{W}_y\textbf{e}_y+\mathcal{W}_\theta\textbf{e}_\theta$ as the vorticity of the incompressible flow, where $$\mathcal{W}_x=\frac{w}{y}+\partial_yw,\quad \mathcal{W}_y=-\partial_xw\text{\quad and\quad}\mathcal{W}_\theta=\partial_xv-\partial_yu.$$
	\begin{figure}[htbp]
		\includegraphics[width=80mm]{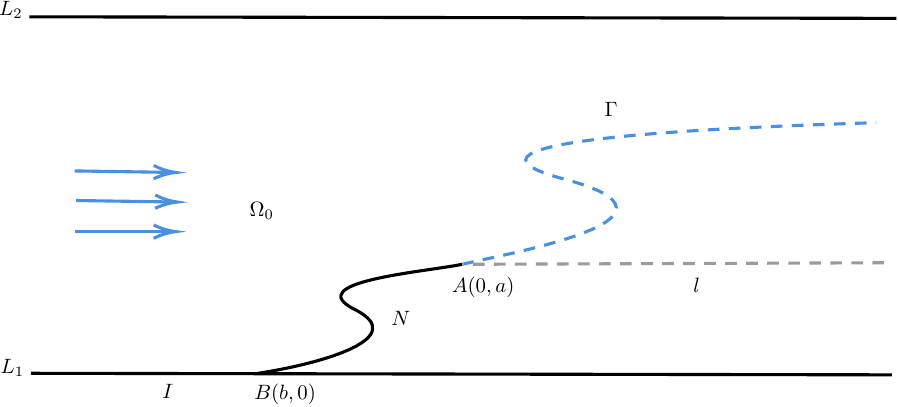}
		\caption{The cavity flow}
		\label{wjd}
	\end{figure}
	
	In order to investigate the cavity flow with swirl and vorticity, we introduce some relevant notations and assumptions on the nozzle wall and the obstacle as shown in Figure \ref{wjd}.
	Let $L_1:y=0$ and $L_2:y=H$ be the  axis of symmetry and the nozzle wall, respectively. Denote $I=\left\{\left(x,0\right)\mid-\infty<x<b\right\}$ and $l=\left\{\left(x,a\right)\mid0<x<+\infty\right\}$. For some $0<\alpha<1$,
	we consider an axially symmetric obstacle $N:x=g\left(y\right)\in C^{2,\alpha}\left([0,a]\right)$ with the starting point $B=\left(b,0\right)$ and the endpoint $A=(0,a)$, which  satisfies
	\begin{equation}\label{a3}
		g\left(0\right)=b\text{\quad and\quad}g\left(a\right)=0.
	\end{equation}
	Here $0<a<H$.
	
	For the steady ideal flow,
	the boundary $L_1\cup L_2\cup N\cup\Gamma$ is impermeable, so that the velocity satisfies the slip boundary condition
	\begin{equation}\label{a4}
		\left(u,v,w\right)\cdot \mathbf{n}=0\text{\quad on }I\cup L_2\cup N\cup \Gamma,
	\end{equation}
	where $\mathbf{n}$ is the outer normal vector to $I\cup L_2\cup N\cup \Gamma$ and $\Gamma$ is the free boundary.
	
	
	We assume that the incoming axial velocity $u(x,y)$, the radial velocity $v(x,y)$, the swirl velocity $w(x,y)$ and the incoming pressure $p(x,y)$ satisfy that for any $y\in[0,H]$,
	\begin{equation}\label{a5}
		(u(x,y),v(x,y),w(x,y),p(x,y))\to(u_0(y),0,w_0(y),p_0(y)) \text{\quad as $x\to-\infty,$}
		\end{equation}
		where
		  $u_0(y),w_0(y)\in C^2\left([0,H]\right)$, and $p_0'(y)=\frac{w_0^2(y)}{y}$. Moreover, we  assume that $u_0$ satisfies
	\begin{equation}\label{a6}
		u_0(0)>0,\quad \lim\limits_{y\to0}\frac{u_0'\left(y\right)}{y}=0\text{\quad and\quad} u_0''(y)y-u_0'(y)\geq0\text{\quad for any}\ y\in\left[0,H\right],
	\end{equation}
	and
	\begin{equation}\label{a7}
	\sup\limits_{y\in[0,H]}\frac{1}{y}\left(\frac{u_0'\left(y\right)}{y}\right)'<+\infty.
	\end{equation}
	We also assume that
	\begin{equation}\label{a8}
		w_0(0)=w_0'(0)=0\text{\quad and\quad$|w_0''(y)|\leq\delta_0$\quad for any }y\in[0,H],
	\end{equation}
	where $\delta_0$ is a small positive constant depending on $u_0(0)$.
	
	The continuity equation $\eqref{a2}_1$ implies that the incoming mass flux $Q_0$ is given by
	\begin{equation}\label{a9}
		Q_0=\int_{0}^{H}2\pi yu_0\left(y\right)~dy.
	\end{equation}
Let $\mathcal{B}=\frac{u^2+v^2+w^2}{2}+p$ be  Bernoulli's function. It follows from the Euler equations \eqref{a2} that $\left(u,v,w,p\right)$ satisfies  Bernoulli's law
	\begin{equation}\label{a10}
		\left(u,v\right)\cdot\nabla \mathcal{B}=0\text{\quad in }\Omega_0,
	\end{equation}
	and
	\begin{equation}\label{a11}
	\left(u,v\right)\cdot\nabla (yw)=0\ \text{\quad in }\Omega_0,
	\end{equation}
	where $\Omega_0$ bounded by $L_1$, $L_2$, $N$ and $\Gamma$ is the fluid domain (see Figure \ref{wjd}).
	
	The effects of the surface tension and gravity can be neglected. Then we can assume that the pressure  $p$ equals the end pressure  $p_e$ on the free boundary $\Gamma$.   It follows from  Bernoulli's law \eqref{a10}  that
	\begin{equation}\label{a12}
		q=\sqrt{u^2+v^2+w^2}=\sqrt{2\left(\mathcal{B}_\Gamma-p_{\mathrm{e}}\right)}=\lambda\text{\quad on the free boundary }\Gamma,
	\end{equation}
	where the constant  $\mathcal{B}_\Gamma=\frac{u_0^2\left(0\right)}{2}+p_{0}(0)$ is Bernoulli's constant on the free boundary $\Gamma$, due to $w_0(0)=0$.
	In this paper, we shall choose $\lambda$ as a parameter, and show that there exists a unique $\lambda$, such that the free boundary $\Gamma$ satisfies the continuous fit condition (see \eqref{a13} in Definition \ref{d1.1}).
	
	Next, we introduce the definition of the solution to the axisymmetric incompressible cavity flow problem.
	\begin{definition}\label{d1.1}
		A vector $\left(u, v, w, p, \lambda, \Gamma\right)$ is called a solution to the axisymmetric incompressible cavity flow problem, provided that
		
		(1) the free boundary $\Gamma$ can be described by a $C^2$-smooth function $x=k\left(y\right)$,  and there exists a constant $h\in\left(a,H\right)$ such that
		\begin{equation*}
			\lim\limits_{y\to h^-}k\left(y\right)=+\infty,
		\end{equation*}
		where $h$ is the asymptotic height of the free boundary $\Gamma$ in the downstream;
		
		(2) the free boundary $\Gamma$ satisfies the continuous and smooth fit conditions at the separation point $A$, namely,
		\begin{equation}\label{a13}
			k\left(a\right)=g\left(a\right)\text{ and }\lim\limits_{y\to a^+}k'\left(y\right)=k'\left(a\right)=g'\left(a\right);
		\end{equation}
		
		(3) $\left(u, v, w, p\right)\in \left(C^{1,\alpha}\left(\Omega_0\right)\cap C^0\left(\overline{\Omega_0}\right)\right)^4$ satisfies the Euler equations \eqref{a2}, the boundary conditions \eqref{a4} and \eqref{a12}, and the incoming velocity conditions \eqref{a5}, \eqref{a6}, \eqref{a7} and \eqref{a8}.				
		\end{definition}
		\subsection{Main results}
		\
		\newline
		\indent
		The first result is concerned with the existence of a solution to the axisymmetric incompressible cavity flow problem.
		\begin{theorem}\label{T1.1}
			Let $N$ be the axially symmetric obstacle satisfying \eqref{a3}. For any given end pressure $p_{\mathrm{e}}>0$, there exists a solution $\left(u, v, w, p, \lambda, \Gamma\right)$ to the axisymmetric incompressible cavity flow problem. Moreover, the solution has the following properties:
		
		$(1)$ there exists a large constant $x_0>0$ such that the free boundary $\Gamma\cap\left\{x>x_0\right\}$ can be expressed by a $C^1$-smooth function $y=m\left(x\right)$, and
		$$m\left(x\right)\to h\text{ and }m'\left(x\right)\to 0\text{\quad as } x\to+\infty,$$
	where $h$ is the asymptotic height of the free boundary $\Gamma$ in the downstream;
		
		$(2)$ the radial velocity $v>0$ in $\overline{\Omega_0}\setminus \{I\cup L_2\};$
		
		$(3)$  in the upstream, the solution satisfies the following asymptotic behaviors
		$$\left(u\left(x,y\right),v\left(x,y\right),w\left(x,y\right),p\left(x,y\right)\right)\to \left(u_0\left(y\right),0,w_0\left(y\right),p_0\left(y\right)\right)$$
		and
		$$\nabla u\left(x,y\right)\to\left(0,u_0'\left(y\right)\right),\nabla v\left(x,y\right)\to\left(0,0\right),\nabla w\left(x,y\right)\to\left(0,w_0'\left(y\right)\right),\nabla p\left(x,y\right)\to\left(0,\frac{w_0^2(y)}{y}\right)$$
		uniformly in any compact subset of $\left(0,H\right)$ as $x\to{-\infty}.$
		
			In the downstream, one has
	    $$\left(u\left(x,y\right),v\left(x,y\right),w\left(x,y\right),p\left(x,y\right)\right)\to \left(u_1\left(y\right),0,w_1\left(y\right),p_1\left(y\right)\right)$$
	    and
	    $$\nabla u\left(x,y\right)\to\left(0,u_1'\left(y\right)\right),\nabla v\left(x,y\right)\to\left(0,0\right),\nabla w\left(x,y\right)\to\left(0,w_1'\left(y\right)\right),\nabla p\left(x,y\right)\to\left(0,\frac{w_1^2(y)}{y}\right)$$
	    uniformly in any compact subset of $\left(h,H\right)$ as $x\to{+\infty}.$
		\end{theorem}
		
\begin{remark}
Since the free boundary $\Gamma$ is not known \emph{a priori}, we choose the free boundary speed $\lambda$ to be a parameter. By investigating the relationship between the free boundary $\Gamma$ and $\lambda$, we will show that there exists a $\lambda$ such that $\Gamma$ is connected smoothly at the endpoint $A$.
\end{remark}
\begin{remark}In the previous work \cite{F}, Friedman studied three-dimensional axisymmetric incompressible cavity flows with special vorticity $\left(\mathcal{W}_x,\mathcal{W}_y,\mathcal{W}_\theta\right)=\left(0,0,\rho y\right)$ and the swirl $w=0$, where the constant $\rho\geq 0$. By transforming the incompressible fluid into a free boundary problem for the Poisson equation using the stream function method, he established the regularity of the free boundary and the well-posedness of the axisymmetric incompressible cavity flow problem via variational theory. In this paper, we consider the axisymmetric incompressible cavity flow problem with $w\neq0$ and general vorticity, which corresponds to a Bernoulli-type free boundary problem for a nonlinear elliptic equation. We will establish the regularity of the free boundary using variational methods and a Weiss-type monotonicity formula (see Section 3).
\end{remark}

\begin{remark}
For the axisymmetric incompressible cavity flow without swirl and vorticity, the stream function $\psi$ satisfies $\Delta \psi -\partial_y\psi/y=0$ in $\Omega_0$, so one can use the potential function theory to obtain the H\"older continuity of $\frac{\nabla\psi}y$ near the symmetry axis.
However, there is no potential function for rotational cavity flow with swirl.  Therefore, we transform the elliptic equation $\eqref{b15}_1$ into a five-dimensional elliptic equation. And by applying the standard elliptic estimates, we establish the regularity of   $\frac{\nabla\psi}y$ near the symmetry axis. Moreover,  we will choose  suitable barrier functions that yield the required estimates for $\psi$ near the corner point $B$. Using a blow-up argument, we then show that $\frac{\nabla\psi(x,y)}{y}$ is  continuous at $B$. See Lemma \ref{L6.2} for details.
\end{remark}
The following result establishes the uniqueness of free boundary speed $\lambda$.
\begin{theorem}\label{T1.2}
Let $(\psi_{1},\Gamma_{1},\lambda_1)$ and $(\psi_{2},\Gamma_{2},\lambda_2)$ be two solutions to the axisymmetric incompressible cavity flow problem.
Then $\lambda_1=\lambda_2$.
\end{theorem}
The rest of this paper is structured as follows. In Section \ref{s2}, the stream function formulation is employed to reduce the axisymmetric cavity flow problem with swirl and general vorticity to a Bernoulli-type free boundary problem for a nonlinear elliptic equation. We then establish  the existence of a minimizer for the truncated variational problem. In Section \ref{s3}, we derive a Weiss-type monotonicity formula and apply blow-up analysis to prove the regularity of the free boundary. In Section \ref{s4}, we prove some significant properties of the minimizer and the free boundary.  We also establish the almost continuous fit condition of the free boundary. Based on the almost continuous fit condition in Section \ref{s4}, we verify the continuous and smooth fit conditions of the free boundary in Section \ref{s5}. In Section \ref{s6}, we establish the existence of a solution to the cavity flow with swirl and complete the proof of Theorem \ref{T1.1}. In this proof, we apply a five-dimensional reformulation to remove the  singularity of $\nabla\psi/y$ at the symmetry axis. Moreover, we prove the uniqueness of the free boundary speed by a sliding argument, which yields Theorem \ref{T1.2}. In Appendix \ref{sa}, we establish a comparison principle for the stream function equation under the smallness assumption on the incoming swirl and prove the uniqueness for the limiting Dirichlet problem in an infinite strip. In Appendix \ref{sb}, we derive a uniform gradient bound for the minimizer near the free boundary.
\section{The free boundary problem and the truncated variational problem}\label{s2}
In this section, we employ the stream function theory to reformulate the axisymmetric incompressible cavity flow problem as a Bernoulli-type free boundary problem for a nonlinear elliptic equation. To study this elliptic free boundary problem, we follow the variational theory proposed by Alt, Caffarelli and Friedman in \cite{AC,ACF3}. Then we establish the existence and interior Lipschitz continuity of the minimizer to the truncated variational problem.
\subsection{The free boundary problem of the stream function}
\
\newline
\indent	
In this subsection, we use the stream function approach to reduce the axisymmetric cavity flow problem to a nonlinear elliptic equation with a free boundary.

It follows from the continuity equation $\eqref{a2}_1$  that there exists a stream function $\psi\left(x,y\right)$ such that
\begin{equation}\label{b1}
\partial_x\psi=-yv\text{\quad and\quad }\partial_y\psi=yu.
\end{equation}
By virtue of the slip condition \eqref{a4}, we give the following Dirichlet boundary conditions for $\psi$
$$
\psi=0 \text { on } I \cup N\cup\Gamma\text { and } \psi=Q \text { on } L_2,
$$
where $Q=\frac{Q_0}{2\pi}$ and $Q_0>0$ is the total mass flux defined in \eqref{a9}.
Let $\Omega$ denote the possible fluid domain bounded by $I,~N,~l$ and $L_2$, and let  $\Omega_0=\Omega\cap\left\{\psi>0\right\}$ be the fluid domain.

 Define
 \begin{equation*}
 	\bar\psi(y)=\int_{0}^{y}tu_0(t)~dt.
 \end{equation*}
 Since $u_0(y)\in C^2\left(\left[0,H\right]\right)$, it is easy to check that
 \begin{equation} \label{b2}
 0\leq\bar\psi(y)\leq  Cy^2 \text{\quad  in $[0,H]$\quad  and\quad}\bar\psi(y)\leq \int_{0}^{H}tu_0(t)~dt=Q,
 \end{equation}
 where the constant $C$ is independent of $y$.
We aim to find a solution $(u,v,w,p)$ with $v>0$ in $\Omega_0$. Then for any point $X=\left(x,y\right)\in\Omega_0$, it can be pulled back along one streamline to the point $\left(-\infty,\kappa\left(\psi\left(X\right)\right)\right)$, and one has
\begin{equation*}
\psi\left(X\right)=\int_0^{\kappa\left(\psi\left(X\right)\right)} tu_0\left(t\right) \ dt,
\end{equation*}
which implies $\kappa\left(t\right)$ can be determined uniquely by
\begin{equation}\label{b3}
\left\{
\begin{aligned}
&1=\kappa\left(t\right)\kappa'\left(t\right)u_0\left(\kappa\left(t\right)\right)\text{\quad for $t\in(0,Q]$},\\
&
\kappa\left(0\right)=0.
\end{aligned}
\right.
\end{equation}
It is easy to see that $\kappa\left(Q\right)=H.$
For any $\psi\leq\bar\psi$, it follows that
\begin{equation}\label{b4}
\kappa\left(\psi(x,y)\right)\leq y\text{\quad in $\Omega$}.
\end{equation}

Next, we denote the free boundary $\Gamma=D\cap\partial\left\{\psi>0\right\}$, where $D=\Omega\cap\left\{y>a\right\}$.
By virtue of  Bernoulli's law \eqref{a10} and \eqref{a11}, for any $\psi\in[0,Q]$, we can define
\begin{equation}\label{b5}
\mathcal{B}\left(\psi\right)=\frac{u^2+v^2+w^2}{2}+p=\frac{u_0^2(\kappa(\psi))+w^2_0(\kappa(\psi))}{2}+p_0(\kappa(\psi)),
\end{equation}
and
\begin{equation}\label{b6}
\Lambda\left(\psi\right)=yw\left(x,y\right)=\kappa\left(\psi\right)w_0\left(\kappa\left(\psi\right)\right),
\end{equation}
on each streamline, which implies that
\begin{equation}\label{b7}
\frac{u^2+v^2}{2}+p=\frac{u_0^2(\kappa(\psi))+w^2_0(\kappa(\psi))}{2}+p_0(\kappa(\psi))-\frac{\Lambda^2(\psi)}{2y^2}.
\end{equation}

According to $\eqref{a2}_2$ and \eqref{b5}, we deduce that
\begin{equation*}
\begin{aligned}
\mathcal{W}_\theta&=\partial_xv-\partial_yu\\
&=\partial_xv+\frac{1}{v}\left(u\partial_xu+\partial_xp\right)\\
&=\frac{\partial_x\mathcal{B}}{v}-\frac{ww_x}{v}\\
&=-y\mathcal{B}'(\psi)+\frac{\Lambda(\psi)\Lambda'(\psi)}{y},
\end{aligned}
\end{equation*}
which yields that the stream function $\psi$ satisfies the elliptic equation
\begin{equation}\label{b8}
\mathrm{div}\left(\frac{\nabla\psi}{y}\right)-y\mathcal{B}'\left(\psi\right)+\frac{\Lambda\left(\psi\right)\Lambda'\left(\psi\right)}{y}=0\text{\quad in $\Omega_0$}.
\end{equation}
Utilizing \eqref{b3} and \eqref{b5}, we define
\begin{equation*}
\begin{aligned}
f\left(\psi,y\right)&=
y\mathcal{B}'\left(\psi\right)-\frac{\Lambda\left(\psi\right)\Lambda'\left(\psi\right)}{y}\\
&=\frac{yu_0'(\kappa(\psi))}{\kappa(\psi)}+\frac{yw_0(\kappa(\psi))(\kappa(\psi)w_0'(\kappa(\psi))+w_0(\kappa(\psi)))}{u_0(\kappa(\psi))}\left(\frac{1}{\kappa^2(\psi)}-\frac{1}{y^2}\right).
\end{aligned}
\end{equation*}
Let $$\mathfrak{f}(t,y)=\frac{yu_0'(t)}{t}+\frac{yw_0(t)(tw_0'(t)+w_0(t))}{u_0(t)}\left(\frac{1}{t^2}-\frac{1}{y^2}\right),$$
where $t\in[0,H]$. A direct calculation gives that
\begin{equation}\label{b9}
	\begin{aligned}
		\frac{\partial_t\mathfrak{f}\left(t,y\right)}{t}&=\frac{y}{t}\left(\frac{u_0'(t)}{t}\right)'+\frac{y(t(w_0'(t))^2+3w_0(t)w_0'(t)+tw_0(t)w_0''(t))}{u_0(t)t}\left(\frac{1}{t^2}-\frac{1}{y^2}\right)\\
		&\quad+\frac{y(tw_0(t)w_0'(t)+w_0^2(t))}{u_0^2(t)t}\left(\frac{u_0'(t)}{y^2}-\frac{u_0'(t)t+2u_0(t)}{t^3}\right).
	\end{aligned}	
\end{equation}
It follows from \eqref{a8} that
\begin{equation}\label{b10}
	|w_0\left(t\right)|\leq \delta_0 t^2,\  |w_0'\left(t\right)|\leq \delta_0 t\text{\quad and\quad}||w_0||_{C^2\left([0,H]\right)}\leq\delta_1\text{\quad for any $t\in[0,H]$},
\end{equation}
where $\delta_1=\delta_0(H^2+H+1)$.
Next, set $t=\kappa(\psi)$. By means of \eqref{a6}, \eqref{b4} and \eqref{b10}, we derive that
\begin{equation}\label{b11}
|f(\psi,y)|=|\mathfrak{f}(t,y)|\leq H\sup\limits_{t\in[0,H]}\left|\frac{u_0'(t)}{t}\right|+C\delta_1\leq F_0,
\end{equation}
where the constant $F_0$ is independent of $y$.

In view of \eqref{a6}, we deduce that
\begin{equation}\label{b12}
	u_0'(y)\geq0\text{\quad for any }y\in[0,H].
\end{equation}
Then  it follows from \eqref{a6}, \eqref{a7}, \eqref{b4}, \eqref{b9}, \eqref{b10} and \eqref{b12} that
\begin{equation}\label{b13}
-C\delta_1\leq\partial_\psi f(\psi,y)=\frac{\partial_t\mathfrak{f}(t,y)}{tu_0(t)}\leq\frac{H}{u_0(0)}\sup\limits_{t\in[0,H]}\frac{1}{t}\left(\frac{u_0'(t)}{t}\right)'+C\delta_1:=F^*,
\end{equation}
where the positive constants $C$ and $F^*$ are independent of $y.$

In light of the definition of the stream function $\psi$
and \eqref{b7}, we find that
\begin{equation}\label{b14}
\frac{1}{2}\left|\frac{\nabla \psi}{y}\right|^2+p=\frac{u_0^2(\kappa(\psi))+w_0^2(\kappa(\psi))}{2}+p_{0}(\kappa(\psi))-\frac{\Lambda^2(\psi)}{2y^2}\text{\quad on each streamline}.
\end{equation}
Combining conditions \eqref{a12} and \eqref{b7} with $\Lambda(0)=\kappa(0)w_0(\kappa(0))=0$ yields
$$\left|\frac{\nabla \psi}{y}\right|=\sqrt{\lambda^2-\frac{\Lambda^2(0)}{y^2}}=\lambda\text{\quad on the free boundary }\Gamma.$$

Thus,  the axisymmetric  incompressible cavity flow problem can be reformulated as a free boundary problem for $\psi$, namely,
\begin{equation}\label{b15}
\left\{
\begin{aligned}
&\mathrm{div}\left(\frac{\nabla\psi}{y}\right)-f(\psi,y)=0 \text {\quad in } \Omega_0; \\
&\psi=0\text {\quad on } I\cup N\cup\Gamma;~\psi=Q \text {\quad on } L_2;\\
&\frac{1}{y} \frac{\partial \psi}{\partial\nu}=\lambda \text {\quad on } \Gamma,
\end{aligned}
\right.
\end{equation}
where $\nu$ is the inner normal vector of the free boundary $\Gamma$.

\begin{remark}
	From \eqref{b11}, one has that $f(\psi,y)$ defined in \eqref{b8} is bounded, which rules out the singularity of the right-hand side of $\eqref{b15}_1$. In section 3, we will use the Weiss monotonicity formula and blow-up analysis to establish the regularity of the free boundary $\Gamma$.
\end{remark}

\begin{remark}
	In the presence of swirl, $\partial_\psi f(\psi,y)$ may take negative values in $[0,Q]$. Under the structural assumptions on the incoming axial velocity $u_0$, sufficiently small incoming swirl controls the negative part of $\partial_\psi f(\psi,y)$. An  energy estimate and Hardy’s inequality then yield a comparison principle (see Theorem \ref{TA.1}). We use this principle in a sliding argument to prove the uniqueness of $\lambda$.
\end{remark}

Next, we shall show that  the Euler equations \eqref{a2} are equivalent to the  free boundary problem \eqref{b6}, \eqref{b14} and \eqref{b15}.
\begin{proposition}\label{P2.1}
Let $\left(u,v,w,p\right)\in \left(C^2\left(\Omega_0\right)\cap C^0\left(\overline{\Omega_0}\right)\right)^4$ with $\partial_x\psi=-yv$ and $\partial_y\psi=yu$ satisfy  $v>0$ in $\Omega_0$.
Additionally, assume that  $(u,v,w,p)$ fulfills the   asymptotic behaviors
\begin{equation}\label{b16}
\left(u,v,w,p\right)\to \left(u_0\left(y\right),0,w_0(y),p_{0}(y)\right),\\
\end{equation}
and
\begin{equation}\label{b17}
\nabla u\to\left(0,u_0'\left(y\right)\right),\nabla v\to (0,0), \nabla w\to\left(0,w_0'\left(y\right)\right) \text{ and }\nabla p\to\left(0,\frac{w_0^2(y)}{y}\right),
\end{equation}
uniformly in any compact subset of $\left(0,H\right)$ as $x\to{-\infty}.$ Then the Euler system \eqref{a2} is equivalent to the equations \eqref{b6}, \eqref{b14} and \eqref{b15}.
\end{proposition}
\begin{proof}
The preceding derivation implies that any solution $\left(u,v,w,p\right)$ of the Euler system \eqref{a2} satisfies \eqref{b6}, \eqref{b14} and \eqref{b15}.

On the other hand, the definition of $\psi$ immediately yields
\begin{equation}\label{b18}
\partial_x\left(yu\right)+\partial_y\left(yv\right)=\partial_{yx}\psi-\partial_{xy}\psi=0\text{\quad and\quad $(u,v)\cdot\nabla\psi=0$ in }\Omega_0.
\end{equation}
It follows from \eqref{b6} that
\begin{equation*}
(u,v)\cdot\nabla\left(yw\right)=\kappa'(\psi)\left[w_0(\kappa(\psi))+\kappa(\psi)w_0'(\kappa(\psi))\right](u,v)\cdot\nabla\psi=0\text{\quad in }\Omega_0.
\end{equation*}
With the aid of  \eqref{b15}, one has
\begin{equation}\label{b19}
\begin{aligned}
	\left(u,v\right)\cdot\nabla\left(\frac{\mathcal{W}_\theta}{y}\right)=(u,v)\cdot\nabla\left(-\mathcal{B}'\left(\psi\right)+\frac{\Lambda\left(\psi\right)\Lambda'\left(\psi\right)}{y^2}\right)
=\frac{2w\partial_xw}{y^2}
\end{aligned}
\end{equation}
in $\Omega_0$, where we used \eqref{b18}, $yw=\Lambda\left(\psi\right)$ and $\partial_xw=-v\Lambda'\left(\psi\right).$ By means of \eqref{b18} and \eqref{b19}, we deduce that
\begin{equation*}
\begin{aligned}
&\partial_y\left(u\partial_xu+v\partial_yu+\partial_xp\right)-\partial_x\left(u\partial_xv+v\partial_yv+\partial_yp-\frac{w^2}{y}\right)\\
=&-y(u,v)\cdot\nabla\left(\frac{\mathcal{W_\theta}}{y}\right)+\frac{2w\partial_xw}{y}\\
=&0 \text{\quad in }\Omega_0.
\end{aligned}
\end{equation*}
Hence, there exists a function $\varPsi\left(x,y\right)$ such that
\begin{equation*}
\partial_x\varPsi=u\partial_xu+v\partial_yu+\partial_xp\text{\quad and\quad}\partial_y\varPsi=u\partial_xv+v\partial_yv+\partial_yp-\frac{w^2}{y}\text{\quad in }\Omega_0,
\end{equation*}
which together with \eqref{b14} yields
\begin{equation}\label{b20}
\begin{aligned}
	\left(u,v\right)\cdot\nabla\varPsi&=(u,v)\cdot\nabla\left(\frac{u^2+v^2}{2}+p\right)-\frac{vw^2}{y}\\
	&=\left(u,v\right)\cdot\nabla\left(\frac{u_0^2\left(\kappa\left(\psi\right)\right)+w_0^2\left(\kappa\left(\psi\right)\right)}{2}+p_{0}\left(\kappa\left(\psi\right)\right)-\frac{\Lambda^2\left(\psi\right)}{2y^2}\right)-\frac{vw^2}{y}\\
	&=\frac{v\Lambda^2(\psi)}{y^3}-\frac{vw^2}{y}\\
	&=0\text{\quad in }\Omega_0.
\end{aligned}
\end{equation}
Moreover, the asymptotic behaviors \eqref{b16} and \eqref{b17} give that  $$\partial_y\varPsi\left(x,y\right)\to0 \text{ as } x\to-\infty\text{\quad for any $y\in\left(0,H\right)$},$$ therefore $$\varPsi\left(x,y\right)\to C\text{ as } x\to-\infty\text{\quad for any $y\in\left(0,H\right)$,}$$ where the constant $C$ is independent of $y$.

Finally, the fact $v>0$ in $\Omega_0$ implies that any streamline through some point in $\Omega_0$ cannot touch the boundaries $I,~L_2,~ N\text{ and }\Gamma.$
As a result, the equation \eqref{b20} yields that $$\varPsi\left(x,y\right)\equiv C \text{\quad in }\Omega_0,$$and thus
$$\partial_x\varPsi=\partial_y\varPsi\equiv0\text{\quad in } \Omega_0,$$ from which we immediately conclude that $(u,v,w,p)$ satisfies the Euler equations  \eqref{a2}.
\end{proof}
\subsection{The asymptotic height $h$ of the free boundary $\Gamma$}
\
\newline
\indent
In this subsection, we investigate the dependence of the asymptotic height
$h$ of the free boundary $\Gamma$ on the parameter $\lambda$. More precisely, we show that the asymptotic height $h=h_\lambda$ is strictly increasing with respect to $\lambda$.

For any point $\left(-\infty,s\right)$ with $s\in[0,H)$ and $\lambda>0$, there exists a unique point  $\left(+\infty,\chi\left(s;\lambda\right)\right)$ in the downstream, which can be pulled back along one streamline to $\left(-\infty,s\right)$.
Suppose that $(u,v,w,p)$ fulfills $v>0$ in $\overline\Omega_0\setminus\{I\cup L_2\}$ and the   asymptotic behaviors \eqref{b16} and \eqref{b17}. Moreover, assume that
 \begin{equation*}
\left(u,v,w,p\right)\to \left(u_1\left(y\right),0,w_1(y),p_{1}(y)\right),
\end{equation*}
and
\begin{equation*}
\nabla u\to\left(0,u_1'\left(y\right)\right),\nabla v\to (0,0), \nabla w\to\left(0,w_1'\left(y\right)\right) \text{ and }\nabla p\to\left(0,\frac{w_1^2(y)}{y}\right),
\end{equation*}
uniformly in any compact subset of $\left(h,H\right)$ as $x\to+\infty,$ where $h=\chi(0;\lambda)\geq a$ is the asymptotic height of the free boundary $\Gamma$.
Then the conservation of mass implies that $\chi\left(s;\lambda\right)$ satisfies
\begin{equation*}
\int_{0}^{s}yu_0\left(y\right)~dy=\int_{h}^{\chi\left(s;\lambda\right)}yu_1\left(y\right)~dy,
\end{equation*}
and
\begin{equation}\label{b21}
su_0\left(s\right)=\frac{1}{2}u_1\left(\chi(s;\lambda)\right)\frac{d}{ds}\chi^2\left(s;\lambda\right)\text{\quad for any $s\in[0,H)$}.
\end{equation}

On the other hand,  it follows from  Bernoulli's law \eqref{a10} that
\begin{equation}\label{b22}
\frac{u_0^2\left(s\right)+w_0^2\left(s\right)}{2}+p_{0}\left(s\right)=\frac{u_1^2\left(\chi\left(s;\lambda\right)\right)+w_1^2\left(\chi\left(s;\lambda\right)\right)}{2}+p_1\left(\chi\left(s;\lambda\right)\right),
\end{equation}
and
\begin{equation}\label{b23}
\frac{u_0^2\left(0\right)}{2}+p_{0}\left(0\right)=\frac{u_1^2\left(h\right)}{2}+p_{\mathrm{e}}=\frac{\lambda^2}{2}+p_{\mathrm{e}}\text{\quad on the free boundary $\Gamma$}.
\end{equation}
By virtue of \eqref{b22} and \eqref{b23}, one has
\begin{equation}\label{b24}
\begin{aligned}
u_1^2\left(\chi\left(s;\lambda\right)\right)&=\lambda^2+u_0^2(s)+w_0^2(s)-w_1^2(\chi(s;\lambda))-u_0^2(0)\\&\quad+2\left(p_{0}(s)-p_{0}(0)-\left(p_1(\chi(s;\lambda))-p_{\mathrm{e}}\right)\right).
\end{aligned}
\end{equation}
Since $p_{0}'(y)=\frac{w_0^2(y)}{y}$ and $w_0(0)=0$, one has
\begin{equation*}
2(p_{0}(s)-p_{0}(0))+w_0^2(s)=\int_{0}^{s}\frac{d}{dt}(2p_{0}(t)+w^2_0(t))~dt=\int_{0}^{s}\frac{\frac{d}{dt}(tw_0(t))^2}{t^2}\ dt.
\end{equation*}
Similarly, we have
\begin{equation*}
2(p_1(\chi\left(s;\lambda\right))-p_{\mathrm{e}})+w_1^2(\chi(s;\lambda))
=\int_{0}^{s}\frac{\frac{d}{dt}\left(tw_0(t)\right)^2}{\chi^2(t;\lambda)}\ dt.
\end{equation*}
Hence, \eqref{b24} can be written as
\begin{equation}\label{b25}
	\begin{aligned}
		u_1^2\left(\chi\left(s;\lambda\right)\right)&=\lambda^2+u_0^2(s)-u_0^2(0)+\int_{0}^{s}\left(\frac{1}{t^2}-\frac{1}{\chi^2\left(t;\lambda\right)}\right)\frac{d}{dt}(tw_0(t))^2\ dt.
	\end{aligned}
\end{equation}
According to \eqref{b10} and the condition $v>0$, one has $s\leq\chi(s;\lambda)$ for any $s\in[0,H)$ and
\begin{equation*}
	\left|\int_{0}^{s}\left(\frac{1}{t^2}-\frac{1}{\chi^2\left(t;\lambda\right)}\right)\frac{d}{dt}(tw_0(t))^2\ dt\right|\leq\delta_0^2H^4\text{\quad for any }s\in[0,H),
\end{equation*}
which together with \eqref{b12} and \eqref{b25} yields that
\begin{equation*}
		u_1^2\left(\chi\left(s;\lambda\right)\right)\geq	\lambda^2-\delta_0^2H^4.
\end{equation*}
Then for any $\lambda>\delta_0H^2$, one has
\begin{equation}\label{b26}
	u_1\left(\chi(s;\lambda)\right)>0,
\end{equation}
which together with \eqref{b21} implies that
\begin{equation}\label{b27}
	\frac{1}{2}\frac{d}{ds}\chi^2\left(s;\lambda\right)=\frac{su_0\left(s\right)}{u_1\left(\chi\left(s;\lambda\right)\right)}\text{\quad for any $s\in[0,H)$}.
\end{equation}
Integrating  \eqref{b27} from $s$ to $H$ for any $s\in[0,H)$ yields that
\begin{equation}\label{b28}
	\begin{aligned}
	\chi^2(s;\lambda)&=H^2-2\int_{s}^{H}\frac{tu_0(t)}{u_1\left(\chi\left(t;\lambda\right)\right)}\ dt\\
	&=H^2-2\int_{s}^{H}\frac{zu_0(z)}{\sqrt{\lambda^2+u_0^2(z)-u_0^2(0)+\int_{0}^{z}\left(\frac{1}{t^2}-\frac{1}{\chi^2(t;\lambda)}\right)\frac{d}{dt}(tw_0(t))^2\ dt}}~dz,
	\end{aligned}
\end{equation}
for any $\lambda>\delta_0H^2$, where we used the equality \eqref{b25}.
Moreover, if $s=0$ in \eqref{b28}, we find that $h=h_\lambda=\chi(0;\lambda)$ satisfies
\begin{equation}\label{b29}
	h^2=H^2-2\int_{0}^{H}\frac{su_0(s)}{\sqrt{\lambda^2+u_0^2(s)-u_0^2(0)+\int_{0}^{s}\left(\frac{1}{t^2}-\frac{1}{\chi^2(t;\lambda)}\right)\frac{d}{dt}(tw_0(t))^2\ dt}}~ds.
\end{equation}
Next, we define $\lambda_a$ by
\begin{equation}\label{b30}
	a^2=H^2-2\int_{0}^{H}\frac{su_0(s)}{\sqrt{\lambda_a^2+u_0^2(s)-u_0^2(0)+\int_{0}^{s}\left(\frac{1}{t^2}-\frac{1}{\chi^2(t;\lambda_a)}\right)\frac{d}{dt}(tw_0(t))^2\ dt}}~ds.
\end{equation}

In view of \eqref{b30}, one can check that
\begin{equation*}
	\lambda_a^2> u_0^2(0)-\delta_0^2H^4\geq\frac{1}{2}u_0^2(0)\geq\delta_0^2H^4,
\end{equation*}
provided that $\delta_0\leq\frac{u_0(0)}{\sqrt{2}H^2}$.
Next, we claim that
\begin{equation}\label{b31}
	\frac{d\chi(s;\lambda)}{d\lambda}>0\text{\quad for any }\lambda\geq\lambda_a.
\end{equation}
This yields that $h=h_\lambda=\chi(0;\lambda)$ can be  determined uniquely by \eqref{b29} for any $\lambda\geq\lambda_a.$

It follows  from \eqref{b24}  that
\begin{equation*}
	\begin{aligned}
	\frac{du_1^2(\chi(s;\lambda))}{d\lambda}&=2\lambda+2\frac{(sw_0(s))^2}{\chi^3(s;\lambda)}\frac{d\chi(s;\lambda)}{d\lambda}-2p_1'(\chi(s;\lambda))\frac{d\chi(s;\lambda)}{d\lambda}\\
	&=2\lambda+2\frac{d\chi(s;\lambda)}{d\lambda}\left(\frac{w_1^2(\chi(s;\lambda))}{\chi(s;\lambda)}-p_1'(\chi(s;\lambda))\right)\\
	&=2\lambda,
	\end{aligned}
\end{equation*}
which together with \eqref{b28} implies that \eqref{b31} is true.

 Hence, by means of \eqref{b31}, we obtain that the asymptotic height $h=h_\lambda$ is strictly  increasing with respect to $\lambda,$ and
 \begin{equation*}
  h_{\lambda_a}=a.
\end{equation*}
\begin{remark}\label{R2.4}

In light of \eqref{b26} and \eqref{b27}, we have
\begin{equation*}
	\frac{d}{ds}\chi(s;\lambda)>0\text{\quad for any } \lambda\geq\lambda_a \text{ and }0<s<H.
\end{equation*}
Therefore, there exists a function $s=\chi^{-1}(t;\lambda)$ for any $t\in(h,H).$ Consequently, $w_1(t)$, $p_1(t)$ and $u_1(t)$ in the  downstream can be described uniquely by
\begin{equation*}
w_1(t)=\frac{\chi^{-1}(t;\lambda)w_0(\chi^{-1}(t;\lambda))}{t},
\end{equation*}
\begin{equation*}
	p_1(t)=\int_{h}^{t}p_1'(s)\ ds+p_{\mathrm{e}}=\int_{h}^{t}\frac{\left(\chi^{-1}(s;\lambda)\right)^2w_0^2\left(\chi^{-1}(s;\lambda)\right)}{s^3}~ds+p_{\mathrm{e}},
\end{equation*}
and
\begin{equation}\label{b32}
	\begin{aligned}
	u_1^2(t)&=\lambda^2+u_0^2(\chi^{-1}(t;\lambda))-u_0^2(0)\\
	&\quad+\int_{h}^{t}\left(\frac{1}{(\chi^{-1}(s;\lambda))^2}-\frac{1}{s^2}\right)\frac{d}{ds}\chi^{-1}(s;\lambda)\frac{d}{d\chi^{-1}}(\chi^{-1}w_0(\chi^{-1}))^2\ ds,
	\end{aligned}
\end{equation}
respectively. Here $\lambda\geq\lambda_a$ and $t\in[h,H)$.
\end{remark}

 \subsection{The truncated variational problem}
 \
 \newline
 \indent
 In this subsection, we utilize the variational method developed by Alt, Caffarelli and Friedman in \cite{AC,ACF3} to study the elliptic free boundary problem \eqref{b15}. We need to truncate the domain $\Omega$ because it is unbounded.

 Since it is not known a priori  whether   $\psi\geq 0$ in $\Omega$, an extension of $f(\psi, y)$ is required.
 By virtue of \eqref{b10}, we find that
 \begin{equation*}
 	\lim\limits_{y\to0}\frac{w_0(y)w_0'(y)}{y}=0\text{\quad and\quad}\lim\limits_{y\to0}\frac{w_0^2(y)}{y^2}=0,
 \end{equation*}
 which together with \eqref{a6}  and \eqref{b4} implies that
 \begin{equation}\label{b33}
 	f(0,y)=0\text{\quad for any $y\in[0,H]$}.
 \end{equation}
 Thus we can extend the function $f(\psi,y)$ to a $C^{0,1}\left((-\infty,Q]\right)$ function with respect to $\psi$ (still denoted by $f(\psi,y)$), which satisfies
 \begin{equation}\label{b34}
 	f(z,y)=0\text{\quad if  $z\leq0$}.
 \end{equation}

\begin{figure}[htbp]
 	\includegraphics[width=100mm]{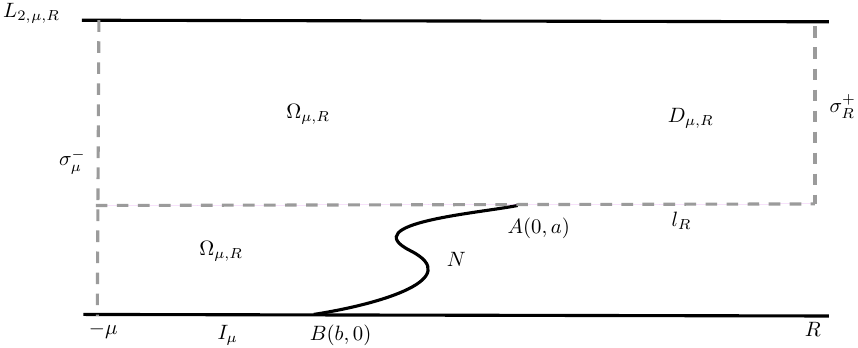}
 	\caption{The truncated domain $\Omega_{\mu,R}$}
 	\label{jd}
 \end{figure}

Set	$\bar\mu=1+\max\limits_{y\in[0,a]}\left|g(y)\right|$. For any $\mu,R>\overline\mu$, let
 \begin{equation*}
 	\begin{aligned}
 		I_\mu&=\left\{\left(x, 0\right) \mid-\mu\leq x\leq b\right\}, ~
 		l_R=\left\{\left(x,a\right)\mid 0\leq x\leq R\right\},~
 		L_{2,\mu,R}=\left\{\left(x,H\right)\mid-\mu\leq x\leq R\right\},\\ \sigma_\mu^-&=\left\{\left(-\mu,y\right)\mid0\leq y\leq H\right\}\text{\quad and\quad}\sigma_R^+=\left\{\left(R,y\right)\mid a\leq y\leq H\right\}.
 	\end{aligned}
 \end{equation*}	
 The truncated domain  $\Omega_{\mu,R}=\Omega\cap\{-\mu<x<R\}$ (see Figure  \ref{jd}) is bounded by
 $$
 I_\mu,~N,~l_R,~\sigma_R^+,~L_{2,\mu,R}\text{ and }\sigma_\mu^-.
 $$
 We also set $D_{\mu,R}=\Omega_{\mu,R}\cap\left\{y>a\right\}$.

 Let  $b_\lambda^3=H^3-\frac{Q\min\{a,1\}}{\lambda+F_0}$, where $F_0$ is the constant from \eqref{b11}.  An admissible set is defined as
 \begin{equation*}
 	\begin{aligned}
 		K_{\lambda,\mu,R}=\big\{\phi\in H^1_{\mathrm{loc}}\left(\mathbb{R}^2\right)\mid~&\phi =0 \text { lies below } I\cup N\cup l_{R},~ \phi=Q \text { lies above }L_2,\\& \phi=\bar\psi \text { on }\sigma_\mu^-,~  \phi=\phi_{\lambda} \text { on } \sigma_R^+,~\phi\leq\bar\psi ~\text{a.e. in }\mathbb{R}^2\big\},
 	\end{aligned}
 \end{equation*}
 where  $\phi_\lambda(y)=\frac{\lambda+F_0}{\min\{a,1\}}\max\left\{0,y^3-b_\lambda^3\right\}$.

 Now we define the functional in the truncated domain $\Omega_{\mu,R}$ as follows
 \begin{equation*}	
 	J_{\lambda,\mu,R}\left(\phi\right)=\int_{\Omega_{\mu,R}} \frac{\left|\nabla \phi\right|^2}{y}+F\left(\phi,y\right)+\lambda^2y I_{\left\{\phi>0\right\} \cap D_{\mu,R}}~dX,
 \end{equation*}
 where $F\left(\phi,y\right)=2\int_{0}^{\phi}f(s,y)~ds=2y\mathcal{B}\left(\phi\right)-\frac{\Lambda^2\left(\phi\right)}{y}-2y\mathcal{B}(0)$, $I_E$ is the indicator function of a set $E$, and we denote $dX=dxdy$ for simplicity.

Next, we define the truncated variational problem $\left(P_{\lambda,\mu,R}\right)$ in the truncated domain $\Omega_{\mu,R}$.

 \textbf{The truncated variational problem} $\left(P_{\lambda,\mu,R}\right)$.
 For any $\lambda\geq\lambda_a$ and $\mu,R>\bar\mu$, find a $\psi_{\lambda,\mu,R}\in K_{\lambda,\mu,R}$ such that
 \begin{equation*}
 	J_{\lambda,\mu,R}\left(\psi_{\lambda,\mu,R}\right)=\inf\limits_{\phi\in K_{\lambda,\mu,R}}J_{\lambda,\mu,R}\left(\phi\right).
 \end{equation*}

Subsequently, we prove that there exists a minimizer $\psi_{\lambda,\mu,R}\in C^{0,1}(\Omega_{\mu,R})$ to the truncated variational problem $\left(P_{\lambda,\mu,R}\right)$.
 \begin{theorem}\label{T2.2}
 	For any $\lambda\geq\lambda_a$ and $\mu,R>\bar\mu$, the truncated variational problem $\left(P_{\lambda,\mu,R}\right)$ admits a minimizer $\psi_{\lambda,\mu,R}\in C^{0,1}(\Omega_{\mu,R})$  satisfying $0\leq\psi_{\lambda,\mu,R}\leq Q$ in $\Omega_{\mu,R}$. Moreover, the minimizer $\psi_{\lambda,\mu,R}$ is a subsolution  of the elliptic equation \eqref{b8} in $\Omega_{\mu,R}$ and  $\psi_{\lambda,\mu,R}$ solves \eqref{b8} in $\Omega_{\mu,R}\cap\{\psi_{\lambda,\mu,R}>0\}$. 	
 \end{theorem}
 \begin{proof} 	
 	Define
 	$$\sigma=\min\limits_{y\in[0,a]}g(y)\text{\quad and\quad}\zeta(x)=\frac{1}{\sigma+\mu}\max\{\min\{(2\sigma-\mu-3x),\sigma+\mu\},0\}.$$
 	Then, set $\phi_1(x,y)=\zeta(x)\bar\psi(y)$.
 	By means of the definition of $\bar\psi(y)$, we reach that
 	$$\left|\frac{\bar\psi'(y)}{y}\right|=|u_0(y)|\leq||u_0||_{L^{\infty}\left([0,H]\right)},$$which together with \eqref{b2} implies
 	\begin{equation}\label{b35}
 		\frac{|\nabla\phi_1(x,y)|}{y}\leq C \text{\quad in $\Omega_{\mu,R}\cap\left\{y<\frac{a}{4}\right\}$},
 	\end{equation}
 	where the constant $C$ is independent of  $\mu$ and $R$. Thus, we can choose a function $\bar\phi\in K_{\lambda,\mu,R}$ such that $\bar\phi=\phi_1$ in $\Omega_{\mu,R}\cap\left\{y<\frac
 	{a}{4}\right\}$. Hence, it follows from \eqref{b35} that
 	\begin{equation*}
 		\begin{aligned}
 			J_{\lambda,\mu,R}\left(\bar\phi\right)&=\int_{\Omega_{\mu,R}\cap\left\{y<\frac{a}{4}\right\}} \frac{\left|\nabla \phi_1\right|^2}{y}+F\left(\phi_1,y\right)+\lambda^2y I_{\left\{\phi_1>0\right\} \cap D_{\mu,R}}~dX\\
 			&\quad+\int_{\Omega_{\mu,R}\cap\left\{y\geq\frac{a}{4}\right\}} \frac{\left|\nabla \bar\phi\right|^2}{y}+F\left(\bar\phi,y\right)+\lambda^2y I_{\left\{\bar\phi>0\right\} \cap D_{\mu,R}}~dX\\
 			&<+\infty.
 		\end{aligned}
 	\end{equation*}
 By adapting  the similar arguments in Lemma 1.1 of \cite{ACF3}, we obtain that there exists a minimizer $\psi_{\lambda,\mu,R}$ to the truncated variational problem $\left(P_{\lambda,\mu,R}\right)$. Combining Theorem \ref{TB.1} with Harnack's inequality in \cite{GT}, we conclude  that $\psi_{\lambda,\mu,R}$ is Lipschitz continuous in any compact subset of $\Omega_{\mu,R}.$
 	
 	It follows from \eqref{b2} that $$\psi_{\lambda,\mu,R}\leq\bar\psi\leq Q\text{\quad in }\Omega_{\mu,R}.$$
 	On the other hand, by virtue of  the minimality of $\psi_{\lambda,\mu,R}$ and \eqref{b34}, one has
 	\begin{equation*}
 		\begin{aligned}
 			0&\geq J_{\lambda,\mu,R}\left(\psi_{\lambda,\mu,R}\right)-J_{\lambda,\mu,R}\left(\max\{0,\psi_{\lambda,\mu,R}\}\right)\\&=\int_{\Omega_{\mu,R}\cap\{\psi_{\lambda,\mu,R}<0\}}\frac{|\nabla\psi_{\lambda,\mu,R}|^2}{y}+F(\psi_{\lambda,\mu,R},y)\ dX\\
 			&=\int_{\Omega_{\mu,R}\cap\{\psi_{\lambda,\mu,R}<0\}}\frac{|\nabla\psi_{\lambda,\mu,R}|^2}{y}~dX.
 		\end{aligned}
 	\end{equation*}
 	Hence, $0\leq\psi_{\lambda,\mu,R}\leq Q$  in $\Omega_{\mu,R}$.
 	
 	For any non-negative $\eta\in C_c^\infty\left(\Omega_{\mu,R}\right)$ and  $\varepsilon>0$, it is easy to check that $\psi_{\lambda,\mu,R}-\varepsilon\eta\in K_{\lambda,\mu,R}$ and $\{\psi_{\lambda,\mu,R}-\varepsilon\eta>0\}\subset\{\psi_{\lambda,\mu,R}>0\}$.  Then the minimality of $\psi_{\lambda,\mu,R}$ gives that
 	\begin{equation*}
 		\begin{aligned}
 			0&\geq\lim\limits_{\varepsilon\to0}\frac{1}{\varepsilon}\left(J_{\lambda,\mu,R}\left(\psi_{\lambda,\mu,R}\right)-J_{\lambda,\mu,R}\left(\psi_{\lambda,\mu,R}-\varepsilon\eta\right)\right)\\
 			&=\lim\limits_{\varepsilon\to0}\frac{1}{\varepsilon}\int_{\Omega_{\mu,R}}\frac{|\nabla\psi_{\lambda,\mu,R}|^2}{y}-\frac{|\nabla(\psi_{\lambda,\mu,R}-\varepsilon\eta)|^2}{y}+F(\psi_{\lambda,\mu,R},y)-F(\psi_{\lambda,\mu,R}-\varepsilon\eta,y)\ dX\\
 			&\quad+\lim\limits_{\varepsilon\to0}\frac{1}{\varepsilon}\int_{\Omega_{\mu,R}}\lambda^2y\left(I_{\{\psi_{\lambda,\mu,R}>0\}\cap D_{\mu,R}}-I_{\{\psi_{\lambda,\mu,R}-\varepsilon\eta>0\}\cap D_{\mu,R}}\right)~dX\\
 			&\geq\int_{\Omega_{\mu,R}}\frac{2\nabla\psi_{\lambda,\mu,R}\cdot\nabla\eta}{y}+2f(\psi_{\lambda,\mu,R},y)\eta~dX,\\
 		\end{aligned}
 	\end{equation*}
 	which gives that $\psi_{\lambda,\mu,R}$ is a subsolution of \eqref{b8} in $\Omega_{\mu,R}$.
 	
 	It follows from $\psi_{\lambda,\mu,R}\in C^{0,1}\left(\Omega_{\mu,R}\right)$ that $\Omega_{\mu,R}\cap\{\psi_{\lambda,\mu,R}>0\}$ is open. For any $\eta\in C_c^\infty\left(\Omega_{\mu,R}\cap\{\psi_{\lambda,\mu,R}>0\}\right)$ and small $\varepsilon>0$, it is easy to check that $\psi_{\lambda,\mu,R}-\varepsilon\eta\in K_{\lambda,\mu,R}$ and $\{\psi_{\lambda,\mu,R}-\varepsilon\eta>0\}\subset\{\psi_{\lambda,\mu,R}>0\}$. Hence,
 	\begin{equation*}
 		\begin{aligned}
 			0&\geq\lim\limits_{\varepsilon\to0}\frac{1}{\varepsilon}\int_{\Omega_{\mu,R}
 			}\frac{|\nabla\psi_{\lambda,\mu,R}|^2}{y}-\frac{|\nabla(\psi_{\lambda,\mu,R}-\varepsilon\eta)|^2}{y}+F(\psi_{\lambda,\mu,R},y)-F(\psi_{\lambda,\mu,R}-\varepsilon\eta,y)~dX\\
 			&=\int_{\Omega_{\mu,R}}\frac{2\nabla\psi_{\lambda,\mu,R}\cdot\nabla\eta}{y}+2f(\psi_{\lambda,\mu,R},y)\eta~dX,\\
 		\end{aligned}
 	\end{equation*}
 	which gives that $\psi_{\lambda,\mu,R}$ is a solution of \eqref{b8} in $\Omega_{\mu,R}\cap\{\psi_{\lambda,\mu,R}>0\}$.
 \end{proof}
\section{The regularity of the free boundary $\Gamma_{\lambda,\mu,R}$}\label{s3}
In this section, we apply the blow-up analysis and  establish the Weiss monotonicity formula to show that the  blow-up limits  are one-homogeneous. Furthermore, we prove that every  blow-up limit is a half-plane solution,  and the minimizer $\psi_{\lambda,\mu,R}$ is a viscosity solution to \eqref{b15}. Finally, we show that the free boundary $\Gamma_{\lambda,\mu,R}$ is $C^{2,\varsigma}$-smooth.

\subsection{The Lipschitz continuity  and the Non-degeneracy  of the minimizer $\psi_{\lambda,\mu,R}$}
\
\newline
\indent

 Define $$\mathcal{P}=\left\{A,P_{1,\mu},P_{2,\mu},P_{3,R},P_{4,R},P_{5,R}\right\}$$ as the  set consisting of the points
 where $\partial\Omega_{\mu,R}$ and $\phi_\lambda$ are not $C^{2,\alpha}$-smooth,
 where
 \begin{equation*}
 	P_{1,\mu}=(-\mu,0),\  P_{2,\mu}=(-\mu,H),\ P_{3,R}=(R,H),\ P_{4,R}=(R,b_\lambda)\text{ and } P_{5,R}=(R,a).
 \end{equation*}
 Then we will establish the Lipschitz continuity of the  minimizer $\psi_{\lambda,\mu,R}(x,y)$  near the boundary $\partial\Omega_{\mu,R}$ in the following lemma.
 \begin{lemma}\label{L3.1}
 	For any $\lambda\geq\lambda_a$ and $\mu,R\geq\bar{\mu}$,
 	the minimizer $\psi_{\lambda,\mu,R}$ is Lipschitz continuous in
 	$\overline{\Omega_{\mu,R}}\setminus\bigcup_{X\in\mathcal{P}} B_\delta(X)$ for any small $\delta>0$. Moreover, there exists a constant $C=C(\delta)$ such that
 	\begin{equation*}
 		\frac{\left|\nabla\psi_{\lambda,\mu,R}(x,y)\right|}{y}\leq C(\delta)\text{\quad in }\Omega_{\mu,R}\cap\left\{y<\frac{a}{4}\right\}.
 	\end{equation*}
 \end{lemma}
 \begin{proof}
 According to Theorem \ref{T2.2}, it suffices to establish the Lipschitz continuity of $\psi_{\lambda,\mu,R}$ near $l_R$ and $I_\mu$, and we proceed in two steps.
 	
 	\textbf{Step 1. }$\psi_{\lambda,\mu,R}$ is Lipschitz continuous near $l_R.$
 	
 	Set $$d\left(X\right)=\mathrm{dist}\left(X,\Gamma_{\lambda,\mu,R}\right)\text{\quad and\quad} s\left(X\right)=\mathrm{dist}\left(X,l_R\right),$$where $X=(x,y)\in\Omega_{\mu,R}.$
 	
 	Let $X_0=(x_0,y_0)\in D_{\mu,R}\cap\left\{(x,y)\mid \frac{\delta}{2}\leq x\leq R-\frac{\delta}{2},a<y\leq\frac{a+H}{2} \right\}$. If  $d\left(X_0\right)<s\left(X_0\right)$, one can utilize Theorem \ref{TB.1} to obtain that
 	\begin{equation*}
 		\frac{	\left|\nabla\psi_{\lambda,\mu,R}\left(X_0\right)\right|}{y_0}\leq C(\delta).
 	\end{equation*}
 	
Next, we assume that  $d\left(X_0\right)\geq s\left(X_0\right)$, denote
 	$$\hat s=\frac{1}{2}\min\left\{1,\delta\right\}\text{\quad and\quad} X_1=\left(x_0,a\right).$$
 	Then let $\varphi$ be the solution of the following Dirichlet problem
 	\begin{equation*}
 		\left\{
 		\begin{aligned}
 			&\mathrm{div}\left(\frac{\nabla\varphi}{y}\right)=f\left(\varphi,y\right) \text{\quad in }B_{\hat{s}}\left(X_1\right)\cap\{y>a\},\\
 			&\varphi=\psi_{\lambda,\mu,R}\text{\quad on }\partial B_{\hat s}\left(X_1\right)\cap\{y>a\};~\varphi=0\text{\quad on }B_{\hat s}\left(X_1\right)\cap\{y=a\}.
 		\end{aligned}
 		\right.
 	\end{equation*}
 	It follows from Theorem \ref{TA.1} that
 	\begin{equation*}
 		0\leq\varphi\leq\bar\psi\leq Q\text{\quad in }B_{\hat{s}}\left(X_1\right)\cap\{y>a\}.
 	\end{equation*}
 	Therefore, the elliptic estimates yield that
 	\begin{equation*}
 		||\nabla\varphi||_{L^\infty\left(B_{\frac{\hat s}{2}}\left(X_1\right)\cap\{y>a\}\right)}\leq\frac{C}{\hat s}\left(||\varphi||_{L^\infty\left(B_{\hat s}\left(X_1\right)\right)\cap\{y>a\}}+\hat s F_0\right)\leq\frac{C(\delta)}{\hat s}.
 	\end{equation*}
 	By using Theorem \ref{TA.1} again, we reach that
 	\begin{equation*}
 		\psi_{\lambda,\mu,R}(x,y)\leq\varphi(x,y) \leq C(\delta)\frac{y-a}{\hat s }\text{\quad in }B_{\frac{\hat s}{2}}\left(X_1\right)\cap\{y>a\}.
 	\end{equation*}
 	
 	Next, we consider the following two cases for $s=s\left(X_0\right)$.
 	
 	\textbf{Case 1.} $s=y_0-a<\frac{\hat s}{4}$.
 	
 	In this case, it is easy to check that
 	\begin{equation*}
 		B_s\left(X_0\right)\subset B_{\frac{\hat s}{2}}\left(X_1\right)\cap\{y>a\}.
 	\end{equation*}
 	Therefore, one has
 	\begin{equation*}
 		\psi_{\lambda,\mu,R}(x,y)\leq C(\delta)\frac{y-a}{\hat s}\leq C(\delta)\frac{y_0+s-a}{\hat s}\leq C(\delta)\frac{2s}{\hat s} \text{\quad in }B_s\left(X_0\right),
 	\end{equation*}
 	which together with the elliptic estimates implies that
 	\begin{equation*}
 		|\nabla\psi_{\lambda,\mu,R}\left(X_0\right)|\leq\frac{C}{s}\left(||\psi_{\lambda,\mu,R}||_{L^\infty\left( B_s\left(X_0\right)\right)}+sF_0\right)\leq\frac{C(\delta)}{\hat s}.
 	\end{equation*}
 	
 	\textbf{Case 2. }  $s\geq\frac{\hat s}{4}$.
 	
 	In this case, we have
 	\begin{equation*}
 		\mathrm{div}\left(\frac{\nabla\psi_{\lambda,\mu,R}}{y}\right)=f\left(\psi_{\lambda,\mu,R},y\right)\text{\quad in }B_{\frac{\hat s}{4}}\left(X_0\right).
 	\end{equation*}
 	Hence, the elliptic estimates yield that
 	\begin{equation*}
 		|\nabla\psi_{\lambda,\mu,R}\left(X_0\right)|\leq\frac{C}{\hat s}\left(||\psi_{\lambda,\mu,R}||_{L^\infty\left( B_{\frac{\hat s}{4}}\left(X_0\right)\right)}+ \frac{\hat s}{4}F_0\right)\leq\frac{C}{\hat s}.
 	\end{equation*}
 	
 	\textbf{Step 2.}  We will prove that $\frac{|\nabla\psi_{\lambda,\mu,R}|}{y}$ is bounded near $I_\mu$.
 	
 	Let $X_0=(x_0,y_0)\in\Omega_{\mu,R}\cap\left\{(x,y)\mid x>-\mu+\frac{\delta}{2},0<y<\frac{a}{4}\right\}$. We consider the function
 	$$\psi_{\rho_0}\left(\bar X\right)=\frac{\psi_{\lambda,\mu,R}\left(X_0+\rho_0\bar X\right)}{\rho_0^2}\text{\quad with }\rho_0=\frac{1}{2}\min\{y_0,\delta\},$$
 	which satisfies
 	\begin{equation*}
 		\mathrm{div}\left(\frac{\nabla\psi_{\rho_0}}{y_0/\rho_0+\bar y}\right)=\rho_0f\left(\rho_0^2\psi_{\rho_0},y_0+\rho_0\bar y\right)\text{\quad in } B_1(0)\cap\{\bar x<g_{\rho_0}(\bar y)\}.
 	\end{equation*}
 	Here  $g_{\rho_0}(\bar y)=\frac{g\left(y_0+\rho_0\bar y\right)-x_0}{\rho_0}$.
 	It is easy to check that $\left|\frac{1}{y_0/\rho_0+\bar y}\right|\leq1.$
 	In view of \eqref{b2},
 	 one has
 	\begin{equation*}
 		\psi_{\rho_0}\left(\bar X\right)\leq\frac{C_0(y_0+\rho_0\bar y)^2}{\rho_0^2}\leq C(\delta).
 	\end{equation*}
 	Noticing that $\psi_{\rho_0}\left(\bar X\right)=0$ on $\bar x=g_{\rho_0}\left(\bar y\right)$, $g_{\rho_0}'(\bar y)=g'(y_0+\rho_0\bar y)$ and $g(y)\in C^{2,\alpha}\left([0,a]\right)$, we can utilize the standard elliptic estimates to derive that
 	\begin{equation*}
 		\left|\left|\nabla\psi_{\rho_0}\right|\right|_{L^\infty\left(B_{\frac{1}{4}}(0)\cap\{\bar x<g_{\rho_0}\left(\bar y\right)\}\right)}\leq C\left(\left|\left|\psi_{\rho_0}\right|\right|_{L^\infty\left(B_1(0)\cap \{\bar x<g_{\rho_0}(\bar y)\}\right)}+F_0\right)\leq C(\delta),
 	\end{equation*}
 	which gives that
 	\begin{equation*}
 		\left|\nabla\psi_{\lambda,\mu,R}\left(X_0\right)\right|=\rho_0\left|\nabla\psi_{\rho_0}(0)\right|\leq C(\delta)y_0.
 	\end{equation*}
 \end{proof}
 Next, we will establish the non-degeneracy lemma.
 \begin{lemma}\label{L3.2}
 	For any $\lambda\geq\lambda_a$ and $\mu,R>\bar \mu$, there exist a positive constant $C_*$  and a small $r_1\leq\min\left\{\frac{a}{2},\frac{C_*\lambda}{2F_0}\right\}$, such that
 	for any small ball  $B_{r}\left(X_{0}\right)\subset\Omega_{\mu,R}$ with $X_0=(x_0,y_0)\in D_{\mu,R}$ and $r\leq r_1$,
 	\begin{equation}\label{c1}
 		\frac{1}{r}\left(\fint_{B_{r}\left(X_{0}\right)}\psi_{\lambda,\mu,R}^{2}~dX\right)^{\frac{1}{2}}
 		\leq C_*\lambda y_0
 	\end{equation}
 	implies that
 	\begin{equation*}
 		\psi_{\lambda,\mu,R}(x,y)\equiv0\text{\quad in $B_{\frac{r}{8} }\left(X_0\right)\cap D_{\mu,R}$}.
 	\end{equation*}
 \end{lemma}	
 \begin{proof}
 	It is easy to see that $B_{\frac{r}{8} }\left(X_0\right)\cap D_{\mu,R}$ can be covered by  $N$  balls $B_{\bar r}(X_i)\subset B_{\frac{r}{4} }\left(X_0\right)\cap D_{\mu,R}$ with $\bar r=\frac{r}{16}$ and $X_i=(x_i,y_i)$, $i=1,\cdots,N$. Then it suffices to prove that
 	\begin{equation*}
 		\psi_{\lambda,\mu,R}\equiv0\text{\quad in $B_{\bar r}(X_i)$},
 	\end{equation*}
 	provided that \eqref{c1} holds.
 	We consider the function
 	\begin{equation*}
 		\psi_{\bar r}\left(X\right)=\frac{\psi_{\lambda,\mu,R}\left(X_i+\bar rX\right)}{\bar ry_i},
 	\end{equation*}
 	where $X=(x,y)\in B_1(0)$. Thus, one has
 	\begin{equation*}
 		\mathrm{div}\left(\frac{y_i\nabla\psi_{\bar r}}{y_i+\bar ry}\right)
 		-\bar rf\left(\bar ry_i\psi_{\bar r},y_i+\bar ry\right)\geq0\text{\quad in $B_1(0)$}.
 	\end{equation*}
 	It is easy to check that $\frac{a}{H}\leq\frac{y_i}{y_i+\bar ry}\leq\frac{2H}{a}$.
 	Denote
 	\begin{equation*}
 		\varepsilon=\sup_{B_{2}(0)}\psi_{\bar r}.
 	\end{equation*}
 	It follows from Theorem 8.17 in \cite{GT} and \eqref{c1} that
 	\begin{equation}\label{c2}
 		\varepsilon\leq C\left[\left(\fint_{B_{16}\left(\frac{X_0-X_i}{\bar r}\right)}\psi_{\bar r}^{2}~dX\right)^{\frac{1}{2}}
 		+\bar rF_0\right]\leq C\left(C_*\lambda+\bar rF_0\right).
 	\end{equation}
 	
 	Define $\phi$ as the solution of the following Dirichlet problem
 	\begin{equation*}
 		\left\{
 		\begin{aligned}
 			&\mathrm{div}\left(\frac{y_i\nabla\phi}{y_i+\bar ry}\right)-\bar rf\left(\bar ry_i\phi,y_i+\bar ry\right)=0 \text{\quad in }B_{2}(0)\setminus B_{1}(0);\\
 			&\phi=0\text{\quad in }  B_{1}(0);~\phi=\varepsilon\text{\quad outside }B_{2}(0).
 		\end{aligned}
 		\right.
 	\end{equation*}
 	The standard elliptic estimates yield that
 	\begin{equation}\label{c3}
 		\sup_{\partial B_{1}(0)}|\nabla\phi|
 		\leq C\left(\sup_{B_{2}(0)}\phi+\bar r|f\left(\bar ry_i\phi,y_i+\bar ry\right)|\right)
 		\leq C\left(\varepsilon+\bar rF_0\right).
 	\end{equation}
 	
 	Set $\Phi=\min\left\{\psi_{\bar r},\phi\right\}$ and $D_{\mu,\bar r}=\left\{X\mid X_i+\bar rX\in D_{\mu,R}\right\}$. In view of the minimality of $\psi_{\lambda,\mu,R}$, one has
 	\begin{equation*}
 		\begin{aligned}
 			&\int_{B_{2}(0)}\frac{y_i^2}{y_i+\bar ry}|\nabla\psi_{\bar r}|^2
 			+F\left(\bar ry_i\psi_{\bar r},y_i+\bar ry\right)
 			+\lambda^2\left(y_i+\bar ry\right)I_{\left\{\psi_{\bar r}>0\right\}\cap D_{\mu,\bar r}}~dX\\
 			\leq&\int_{B_{2}(0)}\frac{y_i^2}{y_i+\bar ry}|\nabla\Phi|^2
 			+F\left(\bar ry_i\Phi,y_i+\bar ry\right)
 			+\lambda^2\left(y_i+\bar ry\right)I_{\left\{\Phi>0\right\}\cap D_{\mu,\bar r}}~dX,
 		\end{aligned}
 	\end{equation*}
 	which together with \eqref{c3} implies that
 	\begin{equation*}
 		\begin{aligned}
 			&\int_{B_{1}(0)}\left(\frac{y_i^2}{y_i+\bar ry}|\nabla\psi_{\bar r}|^2
 			+F(\bar ry_i\psi_{\bar r},y_i+\bar ry)
 			+\lambda^2\left(y_i+\bar ry\right)I_{\{\psi_{\bar r}>0\}}\right)~dX\\
 			\leq&\int_{B_{2}(0)\setminus B_{1}(0)}
 			\left(\frac{y_i^2}{y_i+\bar ry}\left(|\nabla\Phi|^2-|\nabla\psi_{\bar r}|^2\right)
 			+F(\bar ry_i\Phi,y_i+\bar ry)-F(\bar ry_i\psi_{\bar r},y_i+\bar ry)\right)dX\\
 			\leq&\int_{B_{2}(0)\setminus B_{1}(0)}
 			-\frac{y_i^2}{y_i+\bar ry}|\nabla\left(\Phi-\psi_{\bar r}\right)|^2
 			+C_0\bar r^2y_i^2\delta_1\left(\Phi-\psi_{\bar r}\right)^2~dX\\
 		&+\int_{\partial B_{1}(0)}\frac{2y_i^2}{y_i+\bar ry}
 			\left(\Phi-\psi_{\bar r}\right)
 			\frac{\partial\phi}{\partial\nu}~d\mathcal{H}^1\\
 			\leq&\int_{B_{2}(0)\setminus B_{1}(0)}
 			\left(-\frac{y_i^2}{y_i+\bar ry}+C_1\bar r^2y_i^2\delta_1\right)|\nabla\left(\Phi-\psi_{\bar r}\right)|^2~dX\\
 			&+\int_{\partial B_{1}(0)}\frac{2y_i^2}{y_i+\bar ry}
 			\left(\Phi-\psi_{\bar r}\right)
 			\frac{\partial\phi}{\partial\nu}~d\mathcal{H}^1\\
 			\leq& C\left(\varepsilon+\bar rF_0\right)\int_{\partial B_{1}(0)}\psi_{\bar r}~d\mathcal{H}^1,
 		\end{aligned}
 	\end{equation*}
 	provided that $\delta_1\leq\frac{2}{aH^2C_1}$. Here $\nu$ is the unit normal vector of $\partial B_1(0)$, and we have used the fact
 	\begin{equation*}
 		\int_{B_{2}(0)\setminus B_{1}(0)}I_{\left\{\Phi>0\right\}\cap D_{\mu,\bar r}}
 		-I_{\left\{\psi_{\bar r}>0\right\}\cap D_{\mu,\bar r}}~dX\leq0.
 	\end{equation*}
 	
 	Since $\frac{a}{2}\leq y_i+\bar ry<H$,
 	one can utilize the trace theorem to deduce that
 	\begin{equation*}
 		\begin{aligned}
 				\int_{B_{1}(0)}|\nabla\psi_{\bar r}|^2
 			+\lambda^2I_{\left\{\psi_{\bar r}>0\right\}}~dX
 			\leq&
 			C\int_{B_{1}(0)}\frac{y_i^2}{y_i+\bar ry}|\nabla\psi_{\bar r}|^2
 			+\lambda^2\left(y_i+\bar ry\right)I_{\left\{\psi_{\bar r}>0\right\}}~dX\\
 			\leq& C\left(\varepsilon+\bar rF_0\right)\left(\int_{\partial B_{1}(0)}\psi_{\bar r}~d\mathcal{H}^1+\int_{B_{1}(0)}\psi_{\bar r}~dX\right)\\
 			\leq& C\varepsilon_0
 			\int_{B_{1}(0)}\psi_{\bar r}
 			I_{\left\{\psi_{\bar r}>0\right\}}
 			+C|\nabla\psi_{\bar r}|
 			I_{\left\{\psi_{\bar r}>0\right\}}~dX\\
 		\leq& C\left(\frac{\varepsilon_0^2}{\lambda^2}
 			+\frac{\varepsilon_0}{\lambda}\right)
 			\int_{B_{1}(0)}|\nabla\psi_{\bar r}|^2
 			+\lambda^2I_{\left\{\psi_{\bar r}>0\right\}}~dX,
 		\end{aligned}
 	\end{equation*}
 	where $\varepsilon_0=\varepsilon+\bar rF_0$. In view of \eqref{c2}, one has
 	\begin{equation*}
 		\frac{\varepsilon_0}{\lambda}=\frac{\varepsilon+\bar rF_0}{\lambda}\leq
 		C\left(C_*+\frac{2\bar rF_0}{\lambda}\right)
 		\leq CC_*,
 	\end{equation*}
 	which gives that $\frac{\varepsilon_0}{\lambda}$ is small enough, provided that $C_*$ is small enough. Thus, it is easy to check that
 	\begin{equation*}
 		\int_{B_{1}(0)}|\nabla\psi_{\bar r}|^2
 		+\lambda^2I_{\left\{\psi_{\bar r}>0\right\}}~dX=0
 	\end{equation*}
 	for sufficiently small $C_*$, which implies that $$\psi_{\bar r}=0 \text{\quad in } B_{1}(0)$$ for sufficiently small $C_*$.
 \end{proof}
 \begin{remark}\label{R3.1}
 	If $B_{r}(X_0)\cap\partial\Omega_{\mu,R}\neq\varnothing$ and
 	$\psi_{\lambda,\mu,R}=0$ on $B_{r}(X_0)\cap\partial\Omega_{\mu,R}$, then the results in  non-degeneracy Lemma \ref{L3.2} remain valid.
 \end{remark}

 \subsection{Blow-up limits}
 \
 \newline
 \indent
In this subsection, we introduce the definition of the blow-up sequence and study some significant properties of the blow-up limits.

 Let $X_0=(x_0,y_0)\in\Gamma_{\lambda,\mu,R}$ and $\psi_{\lambda,\mu,R}$ be the  minimizer of the truncated variational problem  $\left(P_{\lambda,\mu,R}\right)$, and we consider the blow-up sequence
 \begin{equation}\label{c4}
 	\psi_n\left(X\right)=\frac{\psi_{\lambda,\mu,R}\left(X_0+\rho_nX\right)}{\rho_n},
 \end{equation}
 where $X=(x,y)$ and  $\rho_n\to0$ as $n\to\infty$. By virtue of Theorem \ref{TB.1} and Remark \ref{RB.1}, we obtain that for any $R>0$,
 \begin{equation*}
 	\left|\nabla\psi_n\left(X\right)\right|=\left|\nabla\psi_{\lambda,\mu,R}\left(X_0+\rho_nX\right)\right|\leq C_0
\ \ \text{and}\ \
 	\left|\psi_n(X)\right|\leq C_0 \left|X\right| \ \ \text{in}\ \ B_R(0),
 \end{equation*}
 provided that $n$ is sufficiently large, where the constant $C_0$ is independent of $n$. Thus there exists  a subsequence $\{\psi_n\}$, such that
 \begin{equation}\label{c5}
 	\psi_n\to\psi_0\text{ weakly in }H^1\left(K\right),\quad\psi_n\to\psi_0\text{\quad in }C^\gamma\left(K\right)\text{ \quad for any }0<\gamma <1,
 \end{equation}
 and
 \begin{equation*}
 	\nabla\psi_n\to\nabla\psi_0\text{ weakly star in }L^{\infty}\left(K\right),
 \end{equation*}
 where $K\subset\subset\mathbb{R}^2.$

 Next, we shall investigate the blow-up limit $\psi_0$ in the following lemma.
 \begin{lemma}\label{L3.3}
 	The blow-up limit $\psi_0$ satisfies
 	
 	$(1)$ $\partial\{\psi_n>0\}\to\partial\{\psi_0>0\}$ locally in the Hausdorff distance in $\mathbb{R}^2$;
 	
 	$(2)$ $I_{\{\psi_n>0\}}\to I_{\{\psi_0>0\}}$ in $L^1\left(K\right)$, where $K\subset\subset\mathbb{R}^2$;
 	
 	$(3)$ $\nabla\psi_n\to\nabla\psi_0$ strongly  in $L^2\left(K\right)$;
 	
 	$(4)$ for any $l>0$, every blow-up limit $\psi_0$ is a minimizer of
 	\begin{equation*}
 		J_0\left(\phi\right)=\int_{B_l(0)}|\nabla\phi|^2+\lambda^2y_0^2I_{\{\phi>0\}}~dX,
 	\end{equation*}
 	for any $\phi\in H^1\left(B_l(0)\right)$ with $\phi=\psi_0$ on $\partial B_l(0)$.
 \end{lemma}
 \begin{proof}
 	$(1)$. For any $\bar X=\left(\bar x,\bar y\right) \notin\partial\{\psi_0>0\}$, the continuity of
 	$\psi_0$
 	guarantees that there exists a small $s>0$ such that
 	$B_s\left(\bar X\right)\cap\partial\{\psi_0>0\}=\varnothing.$ Next, we aim to show
 	\begin{equation}\label{c6}
 		B_{\frac{s}{4}}\left(\bar X\right)\cap\partial\{\psi_n>0\}=\varnothing.
 	\end{equation}
 	For the case $\psi_0>0$ in
 	$B_s\left(\bar X\right)$, it follows from \eqref{c5} that \eqref{c6} is true. If $\psi_0\equiv0$, by using \eqref{c5} again, one has for any small $\varepsilon>0$, there exists an $N(\varepsilon)$, such that
 	\begin{equation*}
 		\frac{2}{s}\left(\fint_{B_{\frac{s}{2}}\left(\bar X\right)}\psi_n^2~dX\right)^{\frac{1}{2}}\leq\frac{2\varepsilon}{s}\leq\lambda C_*(y_0+\rho_n\bar y),
 	\end{equation*}
 	for any $n>N(\varepsilon)$, which together with non-degeneracy Lemma \ref{L3.2} implies that $\psi_n\equiv 0$ in $B_{\frac{s}{4}}\left(\bar X\right)$, thus  \eqref{c6} remains valid.
 	
 	On the other hand, if $\bar X\notin\partial\{\psi_n>0\}$, then it follows from the continuity of $\psi_n$ that there exists a small $s>0$, such that $B_s\left(\bar X\right)\cap\partial\{\psi_n>0\}=\varnothing$.
 	
 	Next, we claim that
 	\begin{equation}\label{c7}
 		B_{\frac{s}{4}}\left(\bar X\right)\cap\partial\{\psi_0>0\}=\varnothing.
 	\end{equation}
 	If $\psi_n>0$ in $B_s\left(\bar X\right)$, we get
 	$$\mathrm{div}\left(\frac{\nabla\psi_n}{y_0+\rho_ny}\right)-\rho_nf(\rho_n\psi_n,y_0+\rho_n y)=0\text{\quad in $B_s\left(\bar X\right)$}.$$ Therefore,
 	\begin{equation}\label{c8}
 		\Delta\psi_0=0 \text{ and }\psi_0\geq0\text{\quad in $B_{\frac{s}{2}}\left(\bar X\right)$}.
 	\end{equation}
 	It follows from Theorem \ref{TA.1} that
 	$$\text{either $\psi_0>0$ or $\psi_0\equiv0$\quad in $B_{\frac{s}{2}}\left(\bar X\right)$},$$thus the claim \eqref{c7} is true.
 	
 	If $\psi_n\equiv0$ in $B_s\left(\bar X\right)$, the claim \eqref{c7} continues to hold due to $\psi_0\equiv0$ in this case.
 	
 	$(2)$. For any $\bar X=(\bar x,\bar y)\in\partial\{\psi_0>0\},$ owing to Step 1, there exists a sequence $\{X_n\}$ with $X_n=(x_n,y_n)\in\partial\{\psi_n>0\}$ such that $X_n\to\bar X.$ It is easy to check that
 	\begin{equation*}
 		X_0+\rho_n X_n\in\partial\{\psi_{\lambda,\mu,R}>0\}.
 	\end{equation*}
 	By virtue of \eqref{c5}  and Lemma \ref{L3.2} , we obtain that
 	\begin{equation*}
 		\frac{1}{r}\left(\fint_{B_r\left(X_n\right)}\psi_n^2~dX\right)^{\frac{1}{2}}=\frac{1}{r\rho_n}\left(\fint_{B_{r\rho_n}\left( X_0+\rho_nX_n\right)}\psi_{\lambda,\mu,R}^2~dX\right)^{\frac{1}{2}}\geq C_*\lambda (y_0+\rho_ny_n),
 	\end{equation*}
 	for some sufficiently large $n$,
 	which implies that
 	\begin{equation}\label{c9}
 		\frac{1}{r}\left(\fint_{B_r\left(\bar X\right)}\psi_0^2~dX\right)^{\frac{1}{2}}\geq C_*\lambda y_0\ \ \text{for any $r>0$}.
 	\end{equation}
 	Next, we claim that
 	\begin{equation}\label{c10}
 		\mathcal{L}^2\left(\partial\{\psi_0>0\}\right)=0,
 	\end{equation}
 	where $	\mathcal{L}^2$ is the two-dimensional Lebesgue measure on $\mathbb{R}^2$. This implies that $$I_{\{\psi_n>0\}}\to I_{\{\psi_0>0\}}\text{ in } L^1\left(K\right), \text{\quad where } K\subset\subset\mathbb{R}^2.$$
 	
 	The proof of \eqref{c10} reduces to demonstrating that
 	\begin{equation}\label{c11}
 		c<\frac{\mathcal{L}^2\left(B_r\left(\bar X\right)\cap\{\psi_0>0\}\right)}{\mathcal{L}^2\left(B_r\left(\bar X\right)\right)}<1-c,
 	\end{equation}
 	where the constant $c\in(0,1).$
 	By means of \eqref{c9}, we reach that there exists a point $Z\in B_{\frac{r}{2}}\left(\bar X\right)$ and a small constant $c_1$, such that $\psi_0\left(Z\right)\geq c_1>0$. Thus the continuity of $\psi_0$ gives that  $$\psi_0>0 \text{\quad in  $B_{lr }\left(Z\right)$},$$for some small $l$. This yields the left-hand side of \eqref{c11}.
 	
 	Next, we prove the right-hand side of \eqref{c11} by  contradiction. Suppose that
 	\begin{equation*}
 		\mathcal{L}^2\left(B_r\left(\bar X\right)\cap\{\psi_0=0\}\right)=0,
 	\end{equation*}
 	then there exist subsequences $\{X_n\}$ and $\{\psi_n\}$
 	such that
 	\begin{equation*}
 		\lim\limits_{n\to\infty}\mathcal{L}^2\left(B_r\left( X_n\right)\cap\{\psi_n=0\}\right)=0.
 	\end{equation*}
 	Let $\Psi_n$ be the solution of the following Dirichlet problem
 	$$
 \begin{cases}
 \mathrm{div}\left(\frac{\nabla\Psi_n}{y_0+\rho_ny}\right)-\rho_nf\left(\rho_n\Psi_n,y_0+\rho_ny\right)=0	&\text{\quad in $B_r\left(X_n\right)$},\\
 \Psi_n=\psi_n&\text{\quad on $\partial B_r\left(X_n\right)$}.
 \end{cases}
 $$
 	The minimality of $\psi_n$ implies that
 	\begin{equation*}
 		\begin{aligned}
 			\int_{B_r\left(X_n\right)}\left|\nabla\left(\Psi_n-\psi_n\right)\right|^2~dX\leq C\int_{B_r\left(X_n\right)} I_{\{\psi_n=0\}}~dX\to0\text{\quad as $n\to\infty$}.
 		\end{aligned}
 	\end{equation*}
 	 This together with \eqref{c5} gives that
 	$$\Delta\psi_0=\Delta\Psi_0=0\text{\quad in $B_{\frac{r}{2}}\left(\bar X\right)$}.$$ Hence, the strong maximum principle gives that $$\psi_0\equiv0\text{\quad in $B_{\frac{r}{2}}\left(\bar X\right)$ due to $\psi_0\left(\bar X\right)=0$},$$
 	which contradicts \eqref{c9}.
 	
 	$(3)$.   It follows from \eqref{c5} that $\psi_n\to\psi_0\text{ weakly in $H^1\left(K\right)$}.$ Thus, the proof reduces to verifying that
 	\begin{equation*}
 		\limsup_{n\to\infty}\int_{\mathbb{R}^2}\frac{|\nabla\psi_n|^2}{y_0+\rho_ny}\eta~dX=\int_{\mathbb{R}^2}\frac{|\nabla\psi_0|^2}{y_0}\eta~dX\text{\quad for any $\eta\in C_c^1\left(\mathbb{R}^2\right)$}.
 	\end{equation*}
 	
 	By virtue of \eqref{c8}, it is easy to check that
 		\begin{equation*}
 			\Delta\psi_0=0 \text{\quad in } \{\psi_0>0\}.
 		\end{equation*}
 		Next, for any $\eta\in C_c^1\left(\mathbb{R}^2\right)$, we deduce that
 		\begin{equation*}
 			\begin{aligned}
 				\int_{\mathbb{R}^2}\frac{|\nabla\psi_n|^2}{y_0+\rho_ny}\eta~dX&=\lim\limits_{\varepsilon\to0}\int_{\mathbb{R}^2\cap\{\psi_n>0\}}\frac{\nabla\left(\max\left\{\psi_n-\varepsilon,0\right\}^{1+\varepsilon}\right)\cdot\nabla\psi_n}{y_0+\rho_ny}\eta~dX\\
 				&=-\lim\limits_{\varepsilon\to0}\int_{\mathbb{R}^2\cap\{\psi_n>0\}}\max\left\{\psi_n-\varepsilon,0\right\}^{1+\varepsilon}\mathrm{div}\left(\frac{\nabla\psi_n}{y_0+\rho_ny}\eta\right)~dX\\
 				&=-\int_{\mathbb{R}^2}\psi_n\left(\frac{\nabla\psi_n\cdot\nabla\eta}{y_0+\rho_ny}+\rho_nf\left(\rho_n\psi_n,y_0+\rho_ny\right)\eta\right)~dX,
 			\end{aligned}
 		\end{equation*}
 		which implies that
 		\begin{equation*}
 				\limsup_{n\to\infty}\int_{\mathbb{R}^2}\frac{|\nabla\psi_n|^2}{y_0+\rho_ny}\eta~dX=-\int_{\mathbb{R}^2}\psi_0\frac{\nabla\psi_0\cdot\nabla\eta}{y_0}~dX
 		=\int_{\mathbb{R}^2}\frac{|\nabla\psi_0|^2}{y_0}\eta~dX.
 		\end{equation*}
 		
 		$(4)$. For any $\phi\in H^1\left(B_l\left(0\right)\right)$ with $\phi=\psi_0$ on $\partial B_l\left(0\right)$, we define
 		\begin{equation*}
 			\phi_n=\phi+\left(1-\eta_\varepsilon\right)\left(\psi_n-\psi_0\right),
 		\end{equation*}
 		where $\eta_\varepsilon\left(X\right)=\min\left\{\frac{\mathrm{dist}\left(X,\mathbb{R}^2\setminus B_l\left(0\right)\right)}{\varepsilon},1\right\}\in C_0^{0,1}\left(B_l(0)\right)$ and fulfills $0\leq\eta_\varepsilon\leq 1$.
 		
 		Notice that
 		\begin{equation*}
 			\phi_n=\psi_n\text{\quad outside } B_l\left(0\right),
 		\end{equation*}
 		which implies that
 		\begin{equation}\label{c12}
 			\begin{aligned}
 				&\int_{B_l(0)}\frac{|\nabla\psi_n|^2}{y_0+\rho_ny}+F(\rho_n\psi_n,y_0+\rho_ny)+\lambda^2(y_0+\rho_ny)I_{\{\psi_n>0\}\cap D_{\mu,\rho_n}}~dX\\
 				\leq&\int_{B_l(0)}\frac{|\nabla\phi_n|^2}{y_0+\rho_ny}+F(\rho_n\phi_n,y_0+\rho_ny)+\lambda^2(y_0+\rho_ny)I_{\{\phi_n>0\}\cap D_{\mu,\rho_n}}~dX\\
 				\leq&\int_{B_l(0)}\frac{|\nabla\phi_n|^2}{y_0+\rho_ny}+F(\rho_n\phi_n,y_0+\rho_ny)+\lambda^2(y_0+\rho_ny)\left(I_{\{\phi>0\}}+I_{\{\eta_\varepsilon<1\}}\right)~dX,
 			\end{aligned}
 		\end{equation}
 		where $D_{\mu,\rho_n}=\{X\mid X_0+\rho_nX\in D_{\mu,R}\}$ and we used the fact that
 		\begin{equation*}
 			\{\phi_n>0\}\subset\{\phi>0\}\cup\{\eta_\varepsilon<1\}.
 		\end{equation*}
 		Now taking the limit $n\to\infty$ in \eqref{c12}, and utilizing the results in the statements (2) and (3), we obtain that
 		\begin{equation*}
 			\begin{aligned}
 				\int_{B_l(0)}\frac{|\nabla\psi_0|^2}{y_0}+\lambda^2y_0I_{\{\psi_0>0\}}~dX\leq\int_{B_l(0)}\frac{|\nabla\phi|^2}{y_0}+\lambda^2y_0\left(I_{\{\phi>0\}}+I_{\{\eta_\varepsilon<1\}}\right)~dX.
 			\end{aligned}
 		\end{equation*}
 		Taking $\varepsilon\to0$ in the above completes the proof of the statement (4).
 	\end{proof}

	\subsection{One-homogeneity of the blow-up limits}
 	\
 	\newline
 	\indent
In this subsection, we first establish the Weiss monotonicity formula to show the one-homogeneity of the blow-up limit $\psi_0$. Subsequently, we show that the blow-up limit $\psi_0$ is a half-plane solution and the minimizer $\psi_{\lambda,\mu,R}$ solves equation  \eqref{b15} in the viscosity sense.
Next, based on the "flatness implies $C^{1,\varsigma}$" result (see Theorem 1.4 in \cite{DFS}) and the higher regularity result (see Theorem 2 in \cite{KN}), we conclude that the free boundary $\Gamma_{\lambda,\mu,R}$ is $C^{2,\varsigma}$-smooth.
 		For the simplification of notation, denote
 	$$\psi=\psi_{\lambda,\mu,R}$$ as the minimizer of the truncated variational problem $(P_{\lambda,\mu,R})$ in this subsection.
 	
 	We first introduce the Weiss boundary adjusted energy.
 	\begin{definition}(Weiss boundary adjusted energy)\label{dy3.1}
 		For any $\lambda\geq\lambda_a$ and $\mu,R\geq\bar\mu$, let $\psi$ be a minimizer  of the truncated variational problem $(P_{\lambda,\mu,R})$, and  let $B_r\left(X_0\right)\subset\Omega_{\mu,R}$ with $X_0=(x_0,y_0)\in\Gamma_{\lambda,\mu,R}$.  Then for any $r\leq\frac{y_0}{2}$, we define
 		\begin{equation*}
 			W\left(\psi,X_0;r\right)=\frac{1}{r^2}\int_{B_r\left(X_0\right)}\frac{|\nabla\psi|^2}{y}+F(\psi,y)+\lambda^2yI_{\{\psi>0\}\cap D_{\mu,R}}~dX-\frac{1}{r^3}\int_{\partial B_r\left(X_0\right)}\frac{\psi^2}{y}~d\mathcal{H}^1
 		\end{equation*}
 		as the Weiss boundary adjusted energy.
 	\end{definition}
 We next establish the monotonicity formula, which serves as the most important tool in this subsection.
 	\begin{theorem}$($Weiss monotonicity formula$)$ \label{T3.4}
 		For the Weiss boundary adjusted energy $W\left(\psi,X_0;r\right)$ defined in Definition \ref{dy3.1}, one has
 		\begin{equation}\label{c13}
 			\begin{aligned}
 				\partial_rW\left(\psi,X_0;r\right)
 				&=\frac{2}{r^2}\int_{\partial B_r\left(X_0\right)}\frac{1}{y}\left(\partial_\nu\psi-\frac{\psi}{r}\right)^2~d\mathcal{H}^1+\frac{1}{r^4}\int_{\partial B_r\left(X_0\right)}\frac{y-y_0}{y^2}\psi^2~d\mathcal{H}^1\\
 				&\quad+\frac{1}{r^3}\int_{ B_r\left(X_0\right)}2\psi f(\psi,y)+\lambda^2(y-y_0)I_{\{\psi>0\}\cap D_{\mu,R}}\ dX\\
 				&\quad+\frac{1}{r^3}\int_{ B_r\left(X_0\right)}(y-y_0)\left(-\frac{|\nabla\psi|^2}{y^2}+\partial_2F(\psi,y)\right)~dX,
 			\end{aligned}
 		\end{equation}
 		where $\nu$ is the outer normal vector of $\partial  B_r\left(X_0\right)$, and $\partial_2F$ denotes the partial derivative of
 		$F$ with respect to the second argument.
 	\end{theorem}
 	\begin{proof}Denote\begin{equation*}
 			M\left(\psi,X_0;r\right)=
 			\frac{1}{r^2}\int_{B_r\left(X_0\right)}\frac{|\nabla\psi|^2}{y}+F(\psi,y)+\lambda^2yI_{\{\psi>0\}\cap D_{\mu,R}}~dX
 		\end{equation*}
 		and
 		\begin{equation*}
 			K\left(\psi,X_0;r\right)=	\frac{1}{r^3}\int_{\partial B_r\left(X_0\right)}\frac{\psi^2}{y}~d\mathcal{H}^1=\int_{\partial B_1\left(0\right)}\frac{\psi_r^2}{y_0+ry}~d\mathcal{H}^1,
 		\end{equation*}
 		where $\psi_r(X)=\frac{\psi(X_0+rX)}{r}$. One has \begin{equation*}
 			W\left(\psi,X_0;r\right)=M\left(\psi,X_0;r\right)-K\left(\psi,X_0;r\right).
 		\end{equation*}
 		It is easy to check that
 		\begin{equation}\label{c14}
 			\frac{\partial\psi_r(X)}{\partial r}=\frac{\nabla\psi(X_0+rX)\cdot X}{r}-\frac{\psi(X_0+rX)}{r^2}.
 		\end{equation}

 		\textbf{Step 1. }A direct computation gives that
 		\begin{equation}\label{c15}
 			\begin{aligned}
 				\partial_rM\left(\psi,X_0;r\right)=&-\frac{2}{r^3}\int_{B_r\left(X_0\right)}\frac{|\nabla\psi|^2}{y}+F(\psi,y)+\lambda^2yI_{\{\psi>0\}\cap D_{\mu,R}}~dX\\
 				&+\frac{1}{r^2}\int_{\partial B_r\left(X_0\right)}\frac{|\nabla\psi|^2}{y}+F(\psi,y)+\lambda^2yI_{\{\psi>0\}\cap D_{\mu,R}}~d\mathcal{H}^1,
 			\end{aligned}
 		\end{equation}
 		and
 		\begin{equation}\label{c16}
 			\begin{aligned}
 				\partial_rK\left(\psi,X_0;r\right)=&\int_{\partial B_1\left(0\right)}\frac{2\psi_r\partial_r\psi_r}{y_0+ry}~d\mathcal{H}^1-\int_{\partial B_1\left(0\right)}\frac{y\psi^2_r}{(y_0+ry)^2}~d\mathcal{H}^1\\
 				=&\frac{2}{r^3}\int_{\partial B_r\left(X_0\right)}\frac{\psi\partial_\nu\psi}{y}~d\mathcal{H}^1-\frac{1}{r^4}\int_{\partial B_r\left(X_0\right)}\frac{2}{y}\psi^2+\frac{y-y_0}{y^2}\psi^2~d\mathcal{H}^1,
 		\end{aligned}\end{equation}
 		where we have used \eqref{c14} and $\nu$ is the outer normal vector of $\partial B_r\left(X_0\right)$.
 		
 		\textbf{Step 2. }In this step, we first derive the  domain variational formula
 		\begin{equation}\label{c17}
 			\begin{aligned}
 				0&=\int_{B_r\left(X_0\right)}\left(\frac{|\nabla\psi|^2}{y}+F(\psi,y)+\lambda^2yI_{\{\psi>0\}\cap D_{\mu,R}}\right)\mathrm{div}\eta-\frac{2\nabla\psi\cdot D\eta\nabla\psi}{y} dX\\
 				&\quad+\int_{B_r\left(X_0\right)}\left(-\frac{|\nabla\psi|^2}{y^2}+\partial_2F(\psi,y)+\lambda^2I_{\{\psi>0\}\cap D_{\mu,R}}\right)\eta_2~dX,
 			\end{aligned}
 		\end{equation}
 		for any $\eta\left(X\right)=\left(\eta_1\left(X\right),\eta_2\left(X\right)\right)\in C_c^1\left(B_r\left(X_0\right);\mathbb{R}^2\right)$. Here $\partial_2F$ denotes the partial derivative of
 		$F$ with respect to the second argument.
 		
 		Let $\Psi_\varepsilon\left(X\right)=X+\varepsilon\eta\left(X\right)$ for any $\varepsilon>0$, $\Phi_\varepsilon=\Psi_\varepsilon^{-1}$
 		and $\psi_\varepsilon=\psi\circ\Phi_\varepsilon.$ Note that
 		$$D\Psi_\varepsilon=\mathcal{I}+\varepsilon D\eta, \ \ \mathrm{det}D\Psi_\varepsilon=1+\varepsilon\mathrm{div}\eta+o(\varepsilon)\text{\quad and\quad }[D\Psi_\varepsilon]^{-1}=\mathcal{I}-\varepsilon D\eta+o(\varepsilon),$$where $\mathcal{I}$ is the identity matrix.
 		Thus one has
 		\begin{equation*}
 			\begin{aligned}
 				J_{\lambda,r}(\psi_\varepsilon)=&\int_{B_r\left(X_0\right)}\frac{|\nabla\psi_\varepsilon|^2}{y}~dX+\int_{B_r\left(X_0\right)}F(\psi_\varepsilon,y)~dX+\int_{B_r\left(X_0\right)}\lambda^2yI_{\{\psi_\varepsilon>0\}\cap D_{\varepsilon}}~dX\\
 				=&\int_{B_r\left(X_0\right)}\frac{1}{y+\varepsilon\eta_2}\left(|\nabla\psi|^2+\varepsilon|\nabla\psi|^2\mathrm{div}\eta-2\varepsilon\nabla\psi\cdot D\eta\nabla\psi\right)dX\\
 				&+\int_{B_r\left(X_0\right)}F(\psi,y+\varepsilon\eta_2)+\varepsilon F(\psi,y+\varepsilon\eta_2)\mathrm{div}\eta~dX\\
 				&+\int_{B_r\left(X_0\right)}\lambda^2(y+\varepsilon\eta_2)I_{\{\psi>0\}\cap D_{\mu,R}}+\lambda^2y\varepsilon I_{\{\psi>0\}\cap D_{\mu,R}}\mathrm{div}\eta~dX+o(\varepsilon),
 			\end{aligned}	
 		\end{equation*}
 		where $D_\varepsilon=\{X\mid\Phi_\varepsilon(X)\in D_{\mu,R}\}$.
 		This together with the minimality of $\psi$ implies that	
 		$$
 		\lim\limits_{\varepsilon\to0}\frac{J_{\lambda,r}(\psi_\varepsilon)-J_{\lambda,r}(\psi)}{\varepsilon}=0,	
 		$$
 		which gives that the identity \eqref{c17} holds.
 		
 		\textbf{Step 3. }In this step, we shall give the following Pohožaev-type identity
 		\begin{equation}\label{c18}
 			\begin{aligned}
 				0&=2\int_{B_r\left(X_0\right)}F(\psi,y)+\lambda^2yI_{\{\psi>0\}\cap D_{\mu,R}}~dX+2r\int_{\partial B_r\left(X_0\right)}\frac{\left(\partial_\nu\psi\right)^2}{y}~d\mathcal{H}^1\\
 				&\quad-r \int_{\partial B_r\left(X_0\right)}\frac{|\nabla\psi|^2}{y}+F(\psi,y)+\lambda^2yI_{\{\psi>0\}\cap D_{\mu,R}}~d\mathcal{H}^1\\
 				&\quad+\int_{ B_r\left(X_0\right)}(y-y_0)\left(-\frac{|\nabla\psi|^2}{y^2}+\partial_2F(\psi,y)+\lambda^2I_{\{\psi>0\}\cap D_{\mu,R}}\right)\ dX,
 			\end{aligned}
 		\end{equation}
 		where $\partial_2F$ denotes the partial derivative of
 		$F$ with respect to the second argument.

 		For any $\varepsilon>0$, we define \begin{equation}\label{c19}
 			\xi_\varepsilon\left(X\right)=\max\left\{0,\min\left\{1,\frac{r-\left|X-X_0\right|}{\varepsilon}\right\}\right\}\ \ \text{and}\ \ \eta_\varepsilon\left(X\right)=\left(X-X_0\right)\xi_\varepsilon\left(X\right).
 		\end{equation}
 		
 		It is easy to check that
 		\begin{equation*}
 			\nabla\xi_\varepsilon=-\frac{1}{\varepsilon}\frac{X-X_0}{\left|X-X_0\right|}I_{\{B_r\left(X_0\right)\setminus B_{r-\varepsilon}\left(X_0\right)\}}\ \ \text{and}\ \ D\eta_\varepsilon=\xi_\varepsilon \mathcal{I}+\nabla\xi_\varepsilon\left(X-X_0\right)^{T},
 		\end{equation*}
 		and
 		\begin{equation*}
 			\mathrm{div}\eta_\varepsilon\left(X\right)=2\xi_\varepsilon\left(X\right)+\left(X-X_0\right)\cdot\nabla\xi_\varepsilon\left(X\right).
 		\end{equation*}
 		
 		Substituting $\eta_\varepsilon$ as the test function into \eqref{c17}, we obtain that
 		\begin{equation*}
 			\begin{aligned}
 				0&=\int_{B_r\left(X_0\right)}\left(\frac{|\nabla\psi|^2}{y}+F(\psi,y)+\lambda^2yI_{\{\psi>0\}\cap D_{\mu,R}}\right)\left(2\xi_\varepsilon+\left(X-X_0\right)\cdot\nabla\xi_\varepsilon\right)~dX\\
 				&\quad-\int_{B_r\left(X_0\right)}\frac{2\nabla\psi\cdot\left(\xi_\varepsilon\mathcal{I}+\nabla\xi_\varepsilon\left(X-X_0\right)^T\right)\nabla\psi}{y}~dX\\
 				&\quad+\int_{B_r\left(X_0\right)}\left(y-y_0\right)\left(-\frac{|\nabla\psi|^2}{y^2}+\partial_2F(\psi,y)+\lambda^2I_{\{\psi>0\}\cap D_{\mu,R}}\right)\xi_\varepsilon~dX\\
 				&=2\int_{B_r\left(X_0\right)}\left(F(\psi,y)+\lambda^2yI_{\{\psi>0\}\cap D_{\mu,R}}\right)\xi_\varepsilon-\frac{\left(\left(X-X_0\right)\cdot\nabla\psi\right)\left(\nabla\xi_\varepsilon\cdot\nabla\psi\right)}{y}~dX\\
 				&\quad+\int_{B_r\left(X_0\right)}\left(\frac{|\nabla\psi|^2}{y}+F(\psi,y)+\lambda^2yI_{\{\psi>0\}\cap D_{\mu,R}}\right)\left(X-X_0\right)\cdot\nabla\xi_\varepsilon~dX\\
 				&\quad+\int_{B_r\left(X_0\right)}\left(y-y_0\right)\left(-\frac{|\nabla\psi|^2}{y^2}+\partial_2F(\psi,y)+\lambda^2I_{\{\psi>0\}\cap D_{\mu,R}}\right)\xi_\varepsilon~dX.\\
 			\end{aligned}
 		\end{equation*}
 		Letting $\varepsilon\to0$ in the above yields \eqref{c18}.
 		
 		\textbf{Step 4.} In this step, we will complete the proof of this theorem.
 		
 		Since
 		\begin{equation}\label{c20}
 			\int_{B_r\left(X_0\right)\cap\{\psi>0\}}\frac{\nabla\psi\cdot\nabla\zeta}{y}~dX=-\int_{B_r\left(X_0\right)\cap\{\psi>0\}}f(\psi,y)\zeta~dX
 		\end{equation}
 		holds
 		for any $\zeta\in H_0^1\left(B_r\left(X_0\right)\cap\{\psi>0\}\right)$, we
 	 take the test function to be $$\zeta_\varepsilon\left(X\right)=\psi\left(X\right)\xi_\varepsilon\left(X\right),$$where $\xi_\varepsilon$ is defined as in \eqref{c19}.
 	 Letting $\varepsilon\to0$ in \eqref{c20}, we obtain
 		\begin{equation}\label{c21}
 			\int_{B_r\left(X_0\right)}\frac{|\nabla\psi|^2}{y}+\psi f(\psi,y)~dX=\int_{\partial B_r\left(X_0\right)}\frac{\psi\partial_\nu\psi}{y}~d\mathcal{H}^1.
 		\end{equation}

 		By virtue of \eqref{c15}, \eqref{c18} and \eqref{c21}, one has
 		\begin{equation*}
 			\begin{aligned}
 				\partial_r M\left(\psi,X_0;r\right)
 				=&\frac{2}{r^3}\int_{ B_r\left(X_0\right)}\psi f(\psi,y)~dX+\frac{2}{r^3}\int_{\partial B_r\left(X_0\right)}\frac{r\left(\partial_\nu\psi\right)^2-\psi\partial_\nu\psi}{y}~d\mathcal{H}^1\\
 				&+\frac{1}{r^3}\int_{ B_r\left(X_0\right)}(y-y_0)\left(-\frac{|\nabla\psi|^2}{y^2}+\partial_2F(\psi,y)+\lambda^2I_{\{\psi>0\}\cap D_{\mu,R}}\right)~dX,
 			\end{aligned}
 		\end{equation*} and
 		$$\partial_r W\left(\psi,X_0;r\right)=\partial_r M\left(\psi,X_0;r\right)-\partial_r K\left(\psi,X_0;r\right).$$ These together with \eqref{c16} imply that $W\left(\psi,X_0;r\right)$ satisfies \eqref{c13}.		
 	\end{proof}
 We proceed to utilize the monotonicity formula (Theorem \ref{T3.4}) to prove the one-homogeneity of the blow-up limit $\psi_0$.
 	\begin{lemma}
 		Let $\psi$ be a  minimizer of the variational problem $(P_{\lambda,\mu,R})$ and  $X_0=(x_0,y_0)\in\Gamma_{\lambda,\mu,R}$.
 		Then
 		
 		$(1)$ every blow-up limit $\psi_0$ of $\psi_n$ is one-homogeneous, namely,
 		\begin{equation}\label{c22}
 			\psi_0\left(s X\right)=s\psi_0\left(X\right),
 		\end{equation}	
 		
 		$(2)$ $W\left(\psi,X_0;0^+\right)=\lambda^2y_0\int_{B_1(0)}I_{\{\psi_0>0\}}~dX.$
 		\end{lemma}
 		\begin{proof}
 			$(1)$.	\textbf{Step 1. }In this step, we will show that the limit $$W\left({\psi,X_0;0^+}\right)=\lim\limits_{r\to0^+}W\left(\psi,X_0;r\right)$$ exists and is finite.
 			
 			Set $$K_1=\frac{1}{r^4}\int_{\partial B_r\left(X_0\right)}\frac{y-y_0}{y^2}\psi^2~d\mathcal{H}^1+\frac{2}{r^3}\int_{ B_r\left(X_0\right)}\psi f(\psi,y)~dX,$$
 			and
 			\begin{equation*}
 				\begin{aligned} K_2&=\frac{1}{r^3}\int_{ B_r\left(X_0\right)}(y-y_0)\left(-\frac{|\nabla\psi|^2}{y^2}+\partial_2F(\psi,y)+\lambda^2I_{\{\psi>0\}\cap D_{\mu,R}}\right)~dX,\\
 				\end{aligned}
 			\end{equation*}
 			where $\partial_2F$ denotes the partial derivative of
 			$F$ with respect to the second argument.
 			It follows that
 			\begin{equation*}
 				\partial_rW\left(\psi,X_0;r\right)=\frac{2}{r^2}\int_{\partial B_r\left(X_0\right)}\frac{1}{y}\left(\partial_\nu\psi-\frac{\psi}{r}\right)^2~d\mathcal{H}^1+K_1+K_2.
 			\end{equation*}
 			It follows from Theorem \ref{TB.1} and Remark \ref{RB.1} that $$\text{$|\nabla\psi(X)|\leq C$ and $\psi(X)\leq C|X-X_0|$ in $B_r(X_0)$,} $$ where the constant $C$ is independent of $r$. By virtue of $y_0\geq a$ and $|f(\psi,y)|\leq C\psi$, we have
 			\begin{equation*}
 				|K_1|\leq\frac{C}{r^3}\int_{\partial B_r\left(X_0\right)}\psi^2~d\mathcal{H}^1+\frac{C}{r^3}\int_{ B_r\left(X_0\right)}\psi^2~dX\leq C,
 			\end{equation*} and
 			\begin{equation*}
 					|K_2|\leq\frac{2}{r^3}\int_{B_r\left(X_0\right)}|y-y_0|dX\leq C,
 			\end{equation*}
 where we have used the fact $$|\partial_2F(\psi,y)|=\left|2\mathcal{B}\left(\psi\right)+\frac{\Lambda^2\left(\psi\right)}{y^2}-2\mathcal{B}(0)\right|\leq C \ \ \text{in $B_r(X_0)$}. $$
 Therefore, $K_1$ and $K_2$ are integrable with respect to the small $r>0$.
 			
Since $|F(\psi,y)|\leq C\psi^2$ and $\psi(X)\leq C|X-X_0|$ in $B_r(X_0)$, one has
 			\begin{equation*}
 					W\left({\psi,X_0;r}\right)\geq\frac{1}{r^2}\int_{B_r(X_0)}F(\psi,y)\ dX-\frac{1}{r^3}\int_{\partial B_r\left(X_0\right)}\frac{\psi^2}{y}~d\mathcal{H}^1\geq -C>-\infty,
 			\end{equation*} for any small $r>0$, where the constant $C$ is independent of $r$.

 			\textbf{Step 2. }In this step, we will prove \eqref{c22}.
 			
 			Let $\{\psi_n\}$ be a blow-up sequence  satisfying \eqref{c4} and $\psi_0$ be the blow-up limit of $\psi_n$.
 			Integrating from $\rho_n r_1$ to $\rho_nr_2$ in \eqref{c13} with respect to $r$  with $0<r_1<r_2<\frac{y_0}{2}$, we have
 			\begin{equation*}
 				\begin{aligned}
 					&W\left(\psi,X_0;\rho_nr_2\right)-W\left(\psi,X_0;\rho_nr_1\right)\\
 =&\int_{\rho_nr_1}^{\rho_nr_2}\frac{2}{r^2}\int_{\partial B_r\left(X_0\right)}\frac{1}{y}\left(\partial_\nu\psi-\frac{\psi}{r}\right)^2~d\mathcal{H}^1dr+\int_{\rho_nr_1}^{\rho_nr_2} K_1+K_2~dr,
 				\end{aligned}
 			\end{equation*}
 		which gives that
 			\begin{equation*}
 				\begin{aligned}
 					0&=\lim\limits_{n\to\infty}\int_{\rho_nr_1}^{\rho_nr_2}\frac{2}{r^2}\int_{\partial B_r\left(X_0\right)}\frac{1}{y}\left(\partial_\nu\psi-\frac{\psi}{r}\right)^2~d\mathcal{H}^1dr\\	
 					&=\lim\limits_{n\to\infty}\int_{r_1}^{r_2}2s^{-4}\int_{\partial B_s(0)}\frac{1}{y_0+\rho_ny}\left(\nabla\psi_n\cdot X-\psi_n\right)^2~d\mathcal{H}^1ds\\
 					&=\frac{2}{y_0}\int_{B_{r_2(0)}\setminus B_{r_1(0)}}\left|X\right|^{-4}\left(\nabla\psi_0\cdot X-\psi_0\right)^2~dX.
 				\end{aligned}
 			\end{equation*}
 			Hence, $$\nabla\psi_0\left(X\right)\cdot X-\psi_0\left(X\right)=0\text{\quad a.e. in $\mathbb{R}^2$},$$
 			which implies
 			\eqref{c22}.
 			
 			$(2)$. It follows from  statement (3) in Lemma \ref{L3.3} and \eqref{c22} that
 		$$
 				\begin{aligned}
 					&	W\left(\psi,X_0;0^+\right)\\
 =&\lim\limits_{n\to\infty}\left(\frac{1}{\rho_n^2}\int_{B_{\rho_n\left(X_0\right)}}\frac{|\nabla\psi|^2}{y}+F\left(\psi,y\right)+\lambda^2yI_{\{\psi>0\}\cap D_{\mu,R}}~dX-\frac{1}{\rho_n^3}\int_{\partial B_{\rho_n\left(X_0\right)}}\frac{\psi^2}{y}~d\mathcal{H}^1\right)\\
 					=&\lim\limits_{n\to\infty}\int_{B_1(0)}\frac{|\nabla\psi_n|^2}{y_0+\rho_ny}+F\left(\rho_n\psi_n,y_0+\rho_ny\right)+\lambda^2(y_0+\rho_ny)I_{\{\psi_n>0\}\cap D_{\mu,\rho_n}}~dX\\
 					&-\lim\limits_{n\to\infty}\int_{\partial B_1(0)}\frac{\psi_n^2}{y_0+\rho_ny}~d\mathcal{H}^1\\
 					=&\int_{B_1(0)}\frac{|\nabla\psi_0|^2}{y_0}+\lambda^2y_0I_{\{\psi_0>0\}}~dX-\int_{\partial B_1(0)}\frac{\psi_0^2}{y_0}~d\mathcal{H}^1\\
 					=&\lambda^2y_0\int_{B_1(0)}I_{\{\psi_0>0\}}~dX,
 				\end{aligned}$$
 			where $D_{\mu,\rho_n}=\left\{X\mid X_0+\rho_nX\in D_{\mu,R}\right\}$.
 		\end{proof}	
 	Next, we show that the blow-up limit $\psi_0$ is a two-dimensional half-plane solution.	
 	\begin{lemma}\label{L3.6}
 		Every blow-up limit $\psi_0$ of $\psi_n$ is a half-plane solution, namely, there exists a unit vector $\nu\in\mathbb{R}^2$ such that
 		\begin{equation*}
 			\psi_0\left(X\right)=\lambda y_0\left(X\cdot\nu\right)^+\text{\quad for every }X\in\mathbb{R}^2,
 		\end{equation*}
 		where $\psi_n$ is defined in \eqref{c4}.
 	\end{lemma}
 	\begin{proof}
 		We write $\psi_0$ as $\psi_0(r,\theta)=rc(\theta)$ in polar coordinates, where the trace $c(\theta)=\psi_0|_{\partial B_1(0)}\in H^1(\partial B_1(0)).$ It follows that
 		\begin{equation*}
 0=\Delta\psi_0=\frac{1}{r}\left(c(\theta)+c''(\theta)\right)\ \ \text{\quad in }\ \ \{\psi_0>0\},
 		\end{equation*}
 		which implies that
 		$$c''(\theta)+c(\theta)=0\text{\quad in }\{c>0\}.$$
 		
 		Since $\psi_0$ is continuous, the set $\{c>0\}$ is open in $\mathbb{S}^1=\partial B_1(0)$ and thus it is a countable union of disjoint arcs. In light of $\psi_0(0)=0$ and \eqref{c11}, we deduce that
 		\begin{equation}\label{c23}
 			\{c>0\}\neq\mathbb{S}^1.
 		\end{equation}
 		Hence, on each maximal connected arc $I\subset\{c>0\}$, the trace $c(\theta)$ satisfies
 		\begin{equation*}
 			\left\{
 			\begin{aligned}
 				&	c''(\theta)+c(\theta)=0\text{\quad in }I;\\
 				&c>0\text{\quad in }I;~c=0\text{\quad on }\partial I,
 			\end{aligned}
 			\right.
 		\end{equation*}
 		which yields that
 		$\mathcal{H}^1\left(I\right)=\pi.$ By means of \eqref{c23}, the set $\{c>0\}$ is an arc of length $\pi$ and thus
 		\begin{equation*}
 			\psi_0=\hat a\left(X\cdot\nu\right)^+\text{\quad for some positive constant $\hat a$}.
 		\end{equation*}
 		
 		Finally, since $\psi_0$ is a minimizer of $J_0(\phi)$, the standard inner variational method gives that $$\hat a=\lambda y_0,$$
 		which completes the proof of Lemma \ref{L3.6}.
 	\end{proof}
 	Next, we aim to prove that the minimizer $\psi$ is a viscosity solution to equation \eqref{b15}. Then we introduce the definitions of touch and  the viscosity solution to \eqref{b15}.
 	\begin{definition}\label{dy3.2}
 		Let $\psi$, $\phi\in C(\Omega_{\mu,R})$. We say that $\phi$ touches $\psi$ from below (above) at $X_0\in\Omega_{\mu,R}$, provided that
 		$$\psi\left(X_0\right)=\phi\left(X_0\right)$$ and $$\psi\left(X\right)\geq\phi\left(X\right)~\left(\psi\left(X\right)\leq\phi\left(X\right)\right)\text{\quad in a neighborhood of $X_0$.}$$
 	\end{definition}
 	\begin{definition}\label{dy3.3}
 		Let  $\psi\in C(\Omega_{\mu,R})$ be a nonnegative  function. We say that $\psi$ is a viscosity solution to \eqref{b15} in $\Omega_{\mu,R}$, if the following holds:
 		
 		$(1)$ if $\phi\in C^2\left(\Omega_{\mu,R}\cap\{\psi>0\}\right)$ touches $\psi$ from below (above) at $X_0=(x_0,y_0)\in\Omega_{\mu,R}\cap\{\psi>0\}$, then
 		\begin{equation*}
 			\mathrm{div}\left(\frac{\nabla\phi}{y}\right)\leq f\left(\phi,y\right)\quad\left(\mathrm{div}\left(\frac{\nabla\phi}{y}\right)\geq f\left(\phi,y\right)\right)\text{\quad at $X_0$},
 		\end{equation*}
 		
 		$(2)$ if $\phi\in C^2(\Omega_{\mu,R})$ touches $\psi$ from below at $X_0=(x_0,y_0)\in D_{\mu,R}\cap\partial\{\psi>0\}$, then $|\nabla\phi(X_0)|\leq\lambda y_0$; if $\phi^+$ touches $\psi$ from above at $X_0\in D_{\mu,R}\cap\partial\{\psi>0\}$, then $|\nabla\phi(X_0)|\geq\lambda y_0$.
 	\end{definition}
 	In the sequel, we show that the minimizer $\psi$ solves equation \eqref{b15} in the viscosity sense.
 	\begin{lemma}\label{L3.7}
 		The minimizer $\psi$ is a viscosity solution to \eqref{b15} in the sense of Definition $\ref{dy3.3}$.
 	\end{lemma}
 	\begin{proof}
 		Suppose that $\phi\in C^2\left(\Omega_{\mu,R}\cap\{\psi>0\}\right)$ touches $\psi$ from below at $X_0=(x_0,y_0)\in\Omega_{\mu,R}\cap\{\psi>0\}$, then by Definition \ref{dy3.2}, one has
 		\begin{equation*}
 			\phi(X_0)=\psi(X_0)\text{\quad and\quad}\psi(X)\geq\phi(X)\text{\quad in a small neighborhood of $X_0$},
 		\end{equation*}
 		which implies that
 		\begin{equation*}
 			\nabla\left(\psi-\phi\right)\left(X_0\right)=0\text{\quad and\quad}\Delta\left(\psi-\phi\right)\left(X_0\right)\geq0.
 		\end{equation*}
 		Hence, by virtue of
 		\begin{equation*}
 			\mathrm{div}\left(\frac{\nabla\psi}{y}\right)-f(\psi,y)=0\text{\quad in }\Omega_{\mu,R}\cap\{\psi>0\},
 		\end{equation*}	
 		one has
 		\begin{equation*}
 			\mathrm{div}\left(\frac{\nabla\phi}{y}\right)-f(\phi,y)\leq\mathrm{div}\left(\frac{\nabla\psi}{y}\right)-f(\psi,y)=0\text{\quad at $X_0$}.
 		\end{equation*}	
 		The case when $\phi$ touches $\psi$ from above at $X_0$ can be obtained similarly.
 		
 		Next, it suffices to verify  the minimizer $\psi$ satisfies  statement (2) in Definition \ref{dy3.3}. Suppose that $\phi\in C^2(\Omega_{\mu,R})$ touches $\psi$ from below at $X_0=(x_0,y_0)\in D_{\mu,R}\cap\partial\{\psi>0\}.$ Set
 		\begin{equation*}
 			\psi_n\left(X\right)=\frac{\psi\left(X_0+\rho_nX\right)}{\rho_n}\text{\quad and\quad }	\phi_n\left(X\right)=\frac{\phi\left(X_0+\rho_nX\right)}{\rho_n},
 		\end{equation*}
 		where $X=(x,y)\in B_1(0)$ and $\rho_n\to0$ as $n\to\infty.$ By means of \eqref{c5} and $\phi\in C^2\left({\Omega_{\mu,R}}\right)$, we obtain that up to a subsequence,
 		\begin{equation*}
 			\psi_n\to\psi_0\text{\quad and\quad}\phi_n\to\phi_0\text{\quad uniformly in $B_1(0)$}.
 		\end{equation*}
 		
 		It is easy to check that $\phi_0(X)=\nabla\phi(X_0)\cdot X$. Without loss of generality, one can assume that $\nabla\phi(X_0)=ke_2$ for some $k\geq0$. Then we have
 		\begin{equation*}
 			\left|\nabla\phi(X_0)\right|=k\text{\quad and\quad}\phi_0(X)=ky.
 		\end{equation*}
 		If $k=0$, it is clear that $|\nabla\phi(X_0)|\leq\lambda y_0$. Next, it suffices to consider the case $k>0$. Since $\phi$ touches $\psi$ from below at $X_0$, we deduce that
 		\begin{equation*}
 			\psi_0\geq\phi_0>0\text{\quad in }\{y>0\}.
 		\end{equation*}
 		Thus, $\Delta\psi_0=0$ in $\{y>0\}$ due to \eqref{c8}. Since $\psi_0$ is one-homogeneous, it follows from Lemma 5.31 in \cite{MTV} that
 		$$\text{either\quad} \psi_0(X)=a_1y^+\text{\quad or\quad}\psi_0(X)=a_1y^++a_2y^-.$$
 		If the second case holds, we find that
 		\begin{equation*}
 			\frac{\mathcal{L}^2\left(\{\psi_0>0\}\cap B_1(0)\right)}{\mathcal{L}^2\left(B_1(0)\right)}=1,
 		\end{equation*}
 		which contradicts \eqref{c11}. Hence,
 		\begin{equation*}
 			\psi_0(X)=a_1y^+\text{\quad in $B_1(0)$},
 		\end{equation*}
 		where $a_1=\lambda y_0$ by Lemma \ref{L3.6}.
 		
 		Consequently,
 		\begin{equation*}
 			|\nabla\phi(X_0)|=k\leq\lambda y_0,
 		\end{equation*}
 		due to $\phi_0\leq\psi_0$.
 		
 		Similarly, one can also apply Lemma 5.31 in \cite{MTV} to consider the case when $\phi^+$ touches $\psi$ from above at $X_0$.
 	\end{proof}
 	With the aid of Lemma \ref{L3.6} and Lemma \ref{L3.7}, one can utilize  similar arguments in Theorem 1.4  of \cite{DFS} to prove that the free boundary $\Gamma_{\lambda,\mu,R}=D_{\mu,R}\cap\partial\{\psi>0\}$ is locally $C^{1,\varsigma}$-smooth for any $\varsigma\in(0,1)$.
 	
 	Higher regularity of the free boundary $\Gamma_{\lambda,\mu,R}$ can be obtained in Theorem 2 of \cite{KN}. The result can be stated as follows.
 	
 	\begin{corollary}
 		If $f(\psi,y)$ is $C^{k-1,\varsigma}$-smooth in its components with $k=1,2,\cdots$, then the free boundary $\Gamma_{\lambda,\mu,R}$ is locally $C^{k+1,\varsigma}$-smooth. Moreover, the free boundary $\Gamma_{\lambda,\mu,R}$ is locally analytic, provided that $f(\psi,y)$ is analytic.
 	\end{corollary}
 	\begin{remark}
 		In this paper, the function $f(\psi,y)$ is $C^{0,1}$-smooth in $\psi$ due to \eqref{b13}. Moreover, since $\Gamma_{\lambda,\mu,R}\subset D_{\mu,R}$ and $f(\psi,y)$ is $C^{0,1}$-smooth in $y$ if $y>a$, the free boundary $\Gamma_{\lambda,\mu,R}$ is locally $C^{2,\varsigma}$-smooth.
 	\end{remark}
 	Finally, since the free boundary $\Gamma_{\lambda,\mu,R}$ is locally $C^{2,\alpha}$-smooth, we shall verify the free boundary condition in the following lemma.
 	\begin{lemma}\label{L3.9}
 		The minimizer $\psi$ satisfies
 		$$\frac{\left|\nabla \psi \right|}{y}=\lambda \text{ on } \Gamma_{\lambda,\mu,R}\text{\quad and\quad}
 		\frac{\left|\nabla \psi \right|}{y}\geq\lambda\text{ on } l,$$
 		where $l$ is a segment of $l_R\cap\partial\left\{\psi>0\right\}$.
 	\end{lemma}
 	\begin{proof}
 		Similar to \eqref{c17}, for any $\eta\left(X\right)=\left(\eta_1\left(X\right),\eta_2\left(X\right)\right)\in C_c^1\left(D_{\mu,R};\mathbb{R}^2\right)$, one has
 		\begin{equation*}
 			\begin{aligned}
 				0&=\int_{D_{\mu,R}}\left(\frac{|\nabla\psi|^2}{y}
 				+F\left(\psi,y\right)+\lambda^2yI_{\{\psi>0\}\cap D_{\mu,R}}\right)\mathrm{div}\eta-\frac{2\nabla\psi\cdot D\eta\nabla\psi}{y}\\
 				&\quad+\left(-\frac{|\nabla\psi|^2}{y^2}+\partial_2F(\psi,y)+\lambda^2I_{\{\psi>0\}\cap D_{\mu,R}}\right)\eta_2~dX\\
 				&=\int_{D_{\mu,R}\cap\left\{\psi>0\right\}}\mathrm{div}\left(\left(\frac{|\nabla\psi|^2}{y}
 				+F\left(\psi,y\right)+\lambda^2 y\right)\eta
 				-\frac{2\left(\eta\cdot\nabla\psi\right)\nabla\psi}{y}\right)~dX\\
 				&=\int_{D_{\mu,R}\cap\partial\left\{\psi>0\right\}}\left(\lambda^2 y-\frac{|\nabla\psi|^2}{y}\right)\eta\cdot\nu
 				~d\mathcal{H}^1,
 			\end{aligned}
 		\end{equation*}
 		where $\nu=-\frac{\nabla\psi}{|\nabla\psi|}$ is the outer normal vector to $\Gamma_{\lambda,\mu,R}=D_{\mu,R}\cap\partial\left\{\psi>0\right\}$, which implies that $\frac{\left|\nabla \psi \right|}{y}=\lambda$ on $\Gamma_{\lambda,\mu,R}$.
 		
 		Next, we consider $\Psi_\varepsilon\left(X\right)=X+\varepsilon\eta\left(X\right)$ for any $\eta\left(X\right)\in C^1\left(D_{\mu,R}\cap\partial\left\{\psi>0\right\};\mathbb{R}^2\right)$ with $\eta=0$ on $\left(D_{\mu,R}\cap\partial\left\{\psi>0\right\}\right)\setminus l$ and $\eta\cdot\nu\leq0$ on $l$, where $\varepsilon>0$ is sufficiently small and $\nu$ is the outer normal vector of $l$. It follows from the similar arguments that
 		\begin{equation*}
 			0\leq\int_{l}\left(
 			\lambda^2 y-\frac{|\nabla\psi|^2}{y}\right)\eta\cdot\nu
 			~d\mathcal{H}^1,
 		\end{equation*}
 		which gives that $\frac{\left|\nabla \psi \right|}{y}\geq\lambda$ on $l$.		
 	\end{proof}
 	\section{The properties of the minimizer $\psi_{\lambda,\mu,R}$ and the free boundary $\Gamma_{\lambda,\mu,R}$}\label{s4}
 	In this section, we prove several significant properties of the minimizer $\psi_{\lambda,\mu,R}$ and the free boundary $\Gamma_{\lambda,\mu,R}$. Firstly, we prove the monotonicity and uniqueness of the minimizer $\psi_{\lambda,\mu,R}$. Subsequently, we establish the non-oscillation  lemma of the free boundary $\Gamma_{\lambda,\mu,R}$ and thereby prove that the free boundary $\Gamma_{\lambda,\mu,R}$ is a continuous curve. Finally, it is proved that the free boundary $\Gamma_{\lambda,\mu,R}$ satisfies an almost continuous fit condition, and the smooth fit condition of the free boundary will be established in Section 5.
 	
 	To verify that the minimizer $\psi_{\lambda,\mu,R}$ is unique and monotonic, we first need to show that $\psi_{\lambda,\mu,R}\geq\phi_\lambda$ in $\Omega_{\mu,R}$.
 	\begin{lemma}\label{L4.1}
 		For any $\lambda\geq\lambda_a$ and $\mu,R\geq\bar\mu$, one has $$\psi_{\lambda,\mu,R}\geq\phi_\lambda \text{\quad in } \Omega_{\mu,R},$$
 		where $\phi_\lambda(y)=\frac{\lambda+F_0}{\min\{a,1\}}\max\{0,y^3-b_\lambda^3\}$ and $b_\lambda^3=H^3-\frac{Q\min\{a,1\}}{\lambda+F_0}$.
 	\end{lemma}
 	\begin{proof}
 		It is clear that $\psi_{\lambda,\mu,R}\geq\phi_\lambda(y)$ in $\Omega_{\mu,R}\cap\{y\leq b_\lambda\}$. Next, it suffices to show  that
 		\begin{equation*}
 			\psi_{\lambda,\mu,R}\geq\phi_\lambda\text{\quad in }\Omega_{\mu,R}\cap\{y>b_\lambda\}.
 		\end{equation*}
 		Set $\phi_\lambda^\tau(y)=\phi_\lambda(y)-\tau$ for any $\tau\geq0$. Then
 		\begin{equation}\label{dy1} \mathrm{div}\left(\frac{\nabla\left(\phi_\lambda-\tau\right)}{y}\right)=\mathrm{div}\left(\frac{\nabla\phi_\lambda}{y}\right)>F_0\geq\mathrm{div}\left(\frac{\nabla\psi_{\lambda,\mu,R}}{y}\right)
 		\end{equation}
 	in $\Omega_{\mu,R}\cap\{\psi_{\lambda,\mu,R}>0\}\cap\{y>b_\lambda\}.$
 		Since $0\leq\psi_{\lambda,\mu,R}\leq Q$, let $\tau_0\geq0$ be the smallest constant such that
 		\begin{equation*}
 			\psi_{\lambda,\mu,R}\geq\phi_\lambda^{\tau_0}.
 		\end{equation*}
 		There exists a point $X_0=(x_0,y_0)$ such that $\psi_{\lambda,\mu,R}\left(X_0\right)=\phi_\lambda^{\tau_0}\left(X_0\right)$.
 		
 		Next, we claim that
 		\begin{equation}\label{d2}
 			\tau_0=0.
 		\end{equation}
 		Suppose that $\tau_0>0.$ Then combining  \eqref{dy1} with Theorem \ref{TA.1} implies that
 		\begin{equation*}
 			X_0\in\Gamma_{\lambda,\mu,R}\cap\partial\{\phi_{\lambda}^{\tau_0}>0\}.
 		\end{equation*}
 		Thanks to Hopf's lemma, one has
 		\begin{equation*}
 			\lambda=\frac{1}{y}\left|\frac{\partial\psi_{\lambda,\mu,R}}{\partial\nu}\right|\geq\frac{1}{y}\left|\frac{\partial\phi_\lambda^{\tau_0}}{\partial\nu}\right|=3y\frac{\lambda+F_0}{\min\{a,1\}}>3a\frac{\lambda+F_0}{\min\{a,1\}}>\lambda\text{\quad at }X_0,
 		\end{equation*}
 		which leads to a contradiction. Hence, the claim \eqref{d2} is true, and we complete the proof of Lemma \ref{L4.1}. 	
 	\end{proof}
 	By virtue of Lemma \ref{L4.1}, we  verify that the minimizer $\psi_{\lambda,\mu,R}$ is unique and monotonically decreasing with respect to $x$ in the following lemma.
 	\begin{lemma}\label{L4.2}
 		For any $\lambda\geq\lambda_a$ and $\mu,R\geq\bar\mu$, the minimizer   $\psi_{\lambda,\mu,R}\left(x, y\right)$ is unique and monotonically decreasing with respect to $x$.
 	\end{lemma}
 	\begin{proof}
 		Suppose that the truncated variational problem $\left(P_{\lambda,\mu,R}\right)$ admits two minimizers $\psi_1\left(x, y\right)=\psi_{\lambda,\mu,R}\left(x, y\right)$ and $\psi_2\left(x, y\right)=\tilde\psi_{\lambda,\mu,R}\left(x, y\right)$. For any $\varepsilon>0$, denote
 		$$
 		\psi_1^\varepsilon\left(x, y\right)=\psi_1\left(x-\varepsilon, y\right)\text{ and }\Omega_{\mu,R}^\varepsilon=\left\{\left(x, y\right) \mid\left(x-\varepsilon, y\right) \in \Omega_{\mu,R}\right\} .
 		$$
 		It is easy to check that $\psi_1^{\varepsilon}\left(x, y\right)$ is a minimizer of the functional $J_{\lambda,\mu,R}^\varepsilon$ with the corresponding admissible set $K_{\lambda,\mu,R}^{\varepsilon}=\left\{\phi\mid\phi\left(x-\varepsilon, y\right)\in K_{\lambda, \mu,R}\right\}.
 		$ We extend $\psi_1^\varepsilon\left(x, y\right)$ and $\psi_2\left(x, y\right)$ as follows,
 		$$
 		\psi_1^\varepsilon\left(x, y\right)=
 		\bar\psi\left(y\right) \text {\quad in }\left\{\left(x,y\right)\mid-\mu \leq x \leq-\mu+\varepsilon,~0\leq y\leq H\right\}
 		$$
 		and
 		$$
 		\psi_2\left(x,y\right)=\phi_\lambda\left(y\right)=\frac{\lambda+F_0}{\min\{a,1\}}\max\left\{0,y^3-b_\lambda^3\right\}\text {\quad in }\left\{\left(x,y\right)\mid R\leq x \leq R+\varepsilon,~a\leq y\leq H\right\}.
 		$$
 		Let $\phi_1=\min\left\{\psi_1^\varepsilon,\psi_2\right\} \text{ and }\phi_2=\max\left\{\psi_1^\varepsilon,\psi_2\right\}$. Then Lemma \ref{L4.1} implies that
 		$$\phi_1\in K_{\lambda,\mu,R}\text{ and }\phi_2\in K_{\lambda,\mu,R}^\varepsilon.$$
 		Thus, we can check that
 		\begin{equation*}
 			J_{\lambda,\mu,R}^\varepsilon\left(\psi_1^\varepsilon\right)+J_{\lambda,\mu,R}\left(\psi_2\right) =J_{\lambda,\mu,R}\left(\phi_1\right)+J_{\lambda,\mu,R}^\varepsilon\left(\phi_2\right),
 		\end{equation*}
 		which together with the minimality of $\psi_1^\varepsilon$ and $\psi_2$ implies that
 		$$J_{\lambda,\mu,R}^\varepsilon\left(\psi_1^\varepsilon\right)=J_{\lambda,\mu,R}^\varepsilon\left(\phi_2\right)\text{ and }J_{\lambda,\mu,R}\left(\psi_2\right)=J_{\lambda,\mu,R}\left(\phi_1\right).$$
 		In view of $\psi_2<\psi_1^\varepsilon$ near $N$, we will show that
 		\begin{equation}\label{d3}
 			\psi_2<\psi_1^\varepsilon\text{\quad in }\mathcal{O},	
 		\end{equation}	
 		where $\mathcal{O}$ is the  maximal connected component of $\Omega_{\mu,R}\cap\left\{\psi_2>0\right\}$ that contains an $\Omega_{\mu,R}$-neighborhood of $N$.

 		Suppose that there exists a point $X_0\in\mathcal{O}$ such that $0<\psi_1^\varepsilon\left(X_0\right)=\psi_2\left(X_0\right)<Q.$ Let $B_r\left(X_0\right)\subset \mathcal{O}$ for  some small $r$ such that  $$0<\psi_1^\varepsilon<Q\text{ and }  0<\psi_2<Q \text{\quad in  }B_r\left(X_0\right).$$
 		The minimality  of $\phi_1$ yields that
 		$$\mathrm{div}\left(\frac{\nabla\phi_1}{y}\right)-f(\phi_1,y)=0\text{ and }\mathrm{div}\left(\frac{\nabla\psi_1^\varepsilon}{y}\right)-f(\psi_1^\varepsilon,y)=0 \text{\quad in } B_r\left(X_0\right).$$
 		In light of Theorem \ref{TA.1}, we reach that $\psi_1^\varepsilon\equiv\phi_1\text{ in } B_r\left(X_0\right)$, due to $\psi_1^\varepsilon\left(X_0\right)=\psi_2\left(X_0\right)$. Applying Theorem \ref{TA.1} again yields $$\psi_1^\varepsilon\equiv\phi_1=\min\left\{\psi_1^\varepsilon,\psi_2\right\}\leq\psi_2 \text{\quad in }\mathcal{O}.$$However, this contradicts the fact $\psi_2<\psi_1^\varepsilon$ near $N.$
 		
 		Next, it remains to prove that
 		\begin{equation}\label{d4}
 			\mathcal{O}\text{ is connected and }	\mathcal{O}=\Omega_{\mu,R}\cap\left\{\psi_2>0\right\}.
 		\end{equation}
 		
 		Owing to the boundary value of $\psi_2$, we get the boundary  $S^+=\left\{\psi_2>0\right\}\cap\partial\Omega_{\mu,R}$ is a connected arc. Suppose that $\mathcal{O}\neq\Omega_{\mu,R}\cap\{\psi_2>0\}$. Then there exists a component $G$ of $\Omega_{\mu,R}\cap\{\psi_2>0\}$ such that $\bar G\cap S^+=\varnothing$. Moreover, one has
 		\begin{equation*}
 			\mathrm{div}\left(\frac{\nabla\psi_2}{y}=f(\psi_2,y)\right)\text{ in $G$ \quad and\quad $\psi_2=0$ on $\partial G$}.
 		\end{equation*}
 	By means of \eqref{b34}, we find that 0 is a solution to the same equation. Applying the statement (1) in  Theorem \ref{TA.1}, we obtain
 	\begin{equation*}
 		\psi_2\equiv0\text{\quad in }G.
 	\end{equation*}
 	This contradicts $\psi_2>0$ in $G$.  Hence, the closure of every component of $\Omega_{\mu,R}\cap\left\{\psi_2>0\right\}$ must intersect the boundary $S^+$ and thus \eqref{d4} follows. 

 		Combining \eqref{d3} and \eqref{d4} yields that
 		\begin{equation}\label{d6}
 			\psi_2\leq \psi_1^\varepsilon \text{\quad in }\Omega_{\mu,R}.
 		\end{equation}
 		Letting $\varepsilon\rightarrow 0$ in \eqref{d6} gives that $$\psi_2\leq \psi_1 \text{\quad in } \Omega_{\mu,R}.$$
 		A symmetric argument shows that
 		$$\psi_1\leq \psi_2 \text{\quad in } \Omega_{\mu,R}.$$
 		
 	In particular, taking $\psi_1=\psi_2=\psi_{\lambda,\mu,R}$ in \eqref{d6} proves that the minimizer $\psi_{\lambda,\mu,R}\left(x,y\right)$ is unique and monotone decreasing with respect to $x$.		
 	\end{proof}
 	Since $\psi_{\lambda,\mu,R}$ is monotone  decreasing with respect to $x$, there exists a mapping $x=k_{\lambda,\mu,R}(y)$ such that
 	\begin{equation*}
 		D_{\mu,R}\cap\{\psi_{\lambda,\mu,R}>0\}=\{(x,y)\in D_{\mu,R}\mid-\mu<x<k_{\lambda,\mu,R}(y)\}.
 	\end{equation*}
 	
 	In the sequel, we will prove that $k_{\lambda,\mu,R}(y)$ is continuous with respect to $y$. To this end, we establish the non-oscillation lemma in the following.
 	\begin{lemma}\label{L4.3}$(\text{Non-oscillation lemma})$
 		Suppose that the domain	$E\subset D_{\mu,R}\cap\{\psi_{\lambda,\mu,R}>0\}$ satisfies $\mathrm{dist}(X,E)\geq c_0>0$ for any $X\in\mathcal{P}$. Moreover, assume that $E$ is bounded by two disjoint arcs $\gamma_1$, $\gamma_2$ of the free boundary $\Gamma_{\lambda,\mu,R}$, the lines $x=\beta_1$ and $x=\beta_2$, where $\beta_1<\beta_2$. Let $(\beta_1,b_i)$ and $(\beta_2,c_i)$ be the endpoints of $\gamma_i$         $(i=1,2)$. Then there exists a  $\hat \delta>0$, such that if $\delta=\max\{|b_1-b_2|,|c_1-c_2|\}\leq\hat\delta$, then
 		\begin{equation*}
 			\beta_2-\beta_1\leq C\delta,
 		\end{equation*}
 		where  the constant $C$ depends on $\lambda$, $c_0$ and $F_0$.
 	\end{lemma}
 	\begin{proof}
 		It follows from  Theorem \ref{T2.2} that
 		\begin{equation*}
 			\mathrm{div}\left(\frac{\nabla\psi_{\lambda,\mu,R}}{y}\right)=f(\psi_{\lambda,\mu,R},y)\text{\quad in }E.
 		\end{equation*}	
 		Thus, by utilizing the divergence theorem to the function $\frac{\nabla\psi_{\lambda,\mu,R}}{y}$ in $E$, one has
 		\begin{equation*}
 			-\int_{\partial E}\frac{1}{y}\frac{\partial\psi_{\lambda,\mu,R}}{\partial\nu}~d\mathcal{H}^1=\int_{E}f(\psi_{\lambda,\mu,R},y)~dX,
 		\end{equation*}
 		where $\nu$ is the inner normal vector of $\partial E$.
 		In fact, one has
 		\begin{equation*}
 			\int_{\partial E}\frac{1}{y}\frac{\partial\psi_{\lambda,\mu,R}}{\partial\nu}~d\mathcal{H}^1=\int_{\gamma_1\cup\gamma_2}\lambda~d\mathcal{H}^1+\int_{\{x=\beta_1\}\cup\{x=\beta_2\}}\frac{1}{y}\frac{\partial\psi_{\lambda,\mu,R}}{\partial\nu}~d\mathcal{H}^1.
 		\end{equation*}	
 		By virtue of the Lipschitz continuity of the minimizer $\psi_{\lambda,\mu,R}$, we obtain that
 		\begin{equation*}
 			2\lambda(\beta_2-\beta_1)	\leq\int_{\gamma_1\cup\gamma_2}\lambda~d\mathcal{H}^1\leq\delta F_0(\beta_2-\beta_1)+C\delta,
 		\end{equation*}
 		where $\delta=\max\{|b_1-b_2|,|c_1-c_2|\}$. This implies that
 		\begin{equation*}
 			\beta_2-\beta_1\leq C\delta,
 		\end{equation*}
 		provided that $\delta\leq\frac{\lambda}{F_0}$. Here the constant $C$ depends on $\lambda$ and $c_0$.
 	\end{proof}
 	\begin{remark}\label{R4.1}
 		If the arc $\gamma_1$ is a line segment $T=\{\left(x,a\right)\mid\sigma\leq x\leq R-\sigma \}$ with $\sigma>0$, and
 		\begin{equation*}
 			\frac{1}{y}\frac{\partial\psi_{\lambda,\mu,R}}{\partial\nu}\geq\lambda\text{\quad on } T,
 		\end{equation*}
 		then the conclusion  of Lemma \ref{L4.3} continues to hold. Here $\nu=(0,1)$ is the inner normal vector of $T$.
 	\end{remark}
 	
 	By virtue of non-oscillation Lemma \ref{L4.3}, we can verify the continuity of the function $x=k_{\lambda,\mu,R}(y)$.
 	\begin{lemma}\label{L4.4}
 		The function $x=k_{\lambda,\mu,R}(y)$ is continuous in $(a,H)$. Moreover, $k_{\lambda,\mu,R}(a)=\lim\limits_{y\to a^+}k_{\lambda,\mu,R}(y)$ and $R=k_{\lambda,\mu,R}(H)=\lim\limits_{y\to H^-}k_{\lambda,\mu,R}(y)$ exist.
 	\end{lemma}
 	\begin{proof}
 		We prove the lemma by the following two steps.
 		
 		\textbf{Step 1. }In this step, we will show that $\liminf\limits_{y\to a^+}k_{\lambda,\mu,R}(y)=\limsup\limits_{y\to a^+}k_{\lambda,\mu,R}(y)$.
 		
 		Otherwise, one has $\liminf\limits_{y\to a^+}k_{\lambda,\mu,R}(y)<\limsup\limits_{y\to a^+}k_{\lambda,\mu,R}(y)$. Set $\underline\delta=\liminf\limits_{y\to a^+}k_{\lambda,\mu,R}(y)$ and $\bar\delta=\limsup\limits_{y\to a^+}k_{\lambda,\mu,R}(y)$. Then we will  consider two cases for $\underline\delta$ to reach a contradiction.
 		
 		\textbf{Case 1. }$\underline \delta<0$. Denote $\delta=\frac{1}{4}\min\{-\underline\delta,\bar\delta-\underline\delta\}$ and $L_\delta=\{\left(x,a\right)\mid\underline\delta+\delta\leq x\leq\underline\delta+2\delta\}$. Since $\partial_x\psi_{\lambda,\mu,R}(x,y)\leq0$ a.e. in $\Omega_{\mu,R}$, it follows that there exist two sequences $\{y_n\}$ and $\{\tilde y_n\}$ with $y_n\downarrow a$, $\tilde y_n\downarrow a$ and $y_n>\tilde y_n>y_{n+1}$, such that
 		$$k_{\lambda,\mu,R}(y_n)\to\bar\delta\text{\quad  and\quad}k_{\lambda,\mu,R}(\tilde y_n)\to\underline\delta.$$ Moreover, there holds
 		$$\psi_{\lambda,\mu,R}(x,y_n)>0\text{\quad and\quad}\psi_{\lambda,\mu,R}(x,\tilde y_n)=0\text{\quad for any $x\in[\underline\delta+\delta,\underline\delta+2\delta]$}.$$
 		
 		Choose $D_n\subset D_{\mu,R}\cap\{\psi_{\lambda,\mu,R}>0\}$ to be a domain bounded by
 		$$x=\gamma_n^1(y),~x=\gamma_n^2(y),~x=\underline\delta+\delta\text{ and }x=\underline\delta+2\delta,$$
 		where $\left(\gamma_n^1(y),y\right)$,  $\left(\gamma_n^2(y),y\right)\in\Gamma_{\lambda,\mu,R}$, and $x=\gamma_n^1(y)$ lies above $x=\gamma_n^2(y)$. It is easy to check that
 		$$\delta_n=\sup\limits_{\underline\delta+\delta<x<\underline\delta+2\delta}\{\gamma_n^1(x)-\gamma_n^2(x)\}\to0\text{\quad as $n\to\infty$}.$$
 		In view of  non-oscillation Lemma \ref{L4.3}, we find that
 		\begin{equation*}
 			0<\delta<C\delta_n,
 		\end{equation*} 	
 		which leads to a contradiction for sufficiently large $n$.
 		
 		\textbf{Case 2. }$\underline\delta\geq0.$ Set $\delta=\frac{1}{4}\min\{\bar\delta-\underline\delta\}$ and $L_\delta=\{(x,a)\mid\underline\delta+\delta\leq x\leq\underline\delta+2\delta\}$. Then  by repeating the proof of Case 1, we will derive a contradiction in a $D_{\mu,R}$-neighborhood of $L_\delta$.
 		
 		Similarly, one has $R=k_{\lambda,\mu,R}(H)=\lim\limits_{y\to H^-}k_{\lambda,\mu,R}(y)$.
 		
 		\textbf{Step 2. }In this step, we show that $$k_{\lambda,\mu,R}(y_0-0)=k_{\lambda,\mu,R}(y_0)=k_{\lambda,\mu,R}(y_0+0)\text{\quad if }y_0\in(a,H).$$
 		
 		Without loss of generality, we assume that there exists a $y_0\in(a,H)$, such that $k_{\lambda,\mu,R}(y_0)<k_{\lambda,\mu,R}(y_0+0)$. Denote $\delta=\frac{1}{4}\min\{k_{\lambda,\mu,R}(y_0+0)-k_{\lambda,\mu,R}(y_0),1\}$ and $L_\delta=\{(x,y_0)\mid k_{\lambda,\mu,R}(y_0)+\delta<x<k_{\lambda,\mu,R}(y_0)+2\delta\}$. Since $\psi_{\lambda,\mu,R}$ is continuous and $\partial_x\psi_{\lambda,\mu,R}(x,y)\leq0$, we conclude that
 		$$\psi_{\lambda,\mu,R}=0\text{\quad on $L_\delta$\quad   and\quad$\mathrm{div}\left(\frac{\nabla\psi_{\lambda,\mu,R}}{y}\right)=f(\psi_{\lambda,\mu,R},y)$\quad in $D_{\delta,\varepsilon}$},$$
 		where $D_{\delta,\varepsilon}=\{(x,y)\mid k_{\lambda,\mu,R}(y_0)+\delta<x<k_{\lambda,\mu,R}(y_0)+2\delta,y_0<y<y_0+\varepsilon\}$ with small $\varepsilon>0$.
 		Moreover, it follows that $L_\delta\subset\Gamma_{\lambda,\mu,R}$, and thus
 		\begin{equation}\label{d7} \frac{1}{y}\frac{\partial\psi_{\lambda,\mu,R}(x,y_0+0)}{\partial y}=\lambda\text{\quad on }L_\delta.
 		\end{equation}
 		
 		Set $\varphi=\partial_x\psi_{\lambda,\mu,R}\leq0$. A direct calculation yields that
 		\begin{equation*}
 			\mathrm{div}\left(\frac{\nabla\varphi}{y}\right)=\varphi\partial_{\psi_{\lambda,\mu,R}}   f(\psi_{\lambda,\mu,R},y),
 		\end{equation*}
 		which together with Theorem \ref{TA.1} gives that $\varphi<0$ in $D_{\delta,\varepsilon}$. Since $\varphi=0$ on $L_\delta$, one can apply Hopf's lemma to deduce that
 		\begin{equation}\label{d8}
 			\partial_{xy}\psi_{\lambda,\mu,R}=\partial_y\varphi<0\text{\quad on $L_\delta$}.
 		\end{equation}
 		On the other hand, the equation \eqref{d7} gives that
 		\begin{equation*}
 			\partial_{xy}\psi_{\lambda,\mu,R}=\partial_y\varphi=0\text{\quad on $L_\delta$},
 		\end{equation*}
 		which contradicts \eqref{d8}.
 	\end{proof}
 	Based on Theorem \ref{TB.1}, we derive a uniform gradient estimate for $\psi_{\lambda,\mu,R}$ near the separation point of the free boundary $\Gamma_{\lambda,\mu,R}$.
 	
 	\begin{lemma}\label{L4.5}
 		For any $\lambda\geq\lambda_a$ and $\mu,R\geq\bar\mu$, let $P=(k_{\lambda,\mu,R}(a),a)$ be the separation point of the free boundary $\Gamma_{\lambda,\mu,R}$. Then one has
 		\begin{equation}\label{d9}
 			\left|\nabla\psi_{\lambda,\mu,R}\left(X\right)\right|\leq C\text{\quad in }\Omega_{\mu,R}\cap B_{r_0}(P)\text{\quad for some small $r_0>0$},
 		\end{equation}
 		where the constant $C$ is independent of $r_0$ and $Q$. Moreover, $N\cup\overline{AP}\cup\Gamma_{\lambda,\mu,R}$ is $C^1$-smooth, and $\nabla\psi_{\lambda,\mu,R}$ is uniformly continuous in an $\Omega_{\mu,R}\cap\{\psi_{\lambda,\mu,R}>0\}$-neighborhood of $P$.
 	\end{lemma}
 	\begin{proof}
 		Without loss of generality, assume that $P=A$. Let $B_{2r_0}(A)\cap L_2=\varnothing$ for some small $r_0>0$. We then show that
 		\begin{equation*}
 			\left|\nabla\psi_{\lambda,\mu,R}\left(X\right)\right|\leq C\text{\quad in }\Omega_{\mu,R}\cap B_{r_0}(A),
 		\end{equation*}
 		where the constant $C$ is independent of $r_0$ and $Q$.
 		The proof  reduces to verifying that for any $r\leq\frac{r_0}{4}$,
 		\begin{equation}\label{d10}
 			\left|\nabla\psi_{\lambda,\mu,R}\left(X\right)\right|\leq C\text{\quad in }\Omega_{\mu,R}\cap\{2r<\rho<3r\},
 		\end{equation}
 		where $\rho=\left|X-A\right|$ and the constant $C$ is independent of $r$ and $Q$.
 		
 		Set $$\psi_r\left(X\right)=\frac{\psi_{\lambda,\mu,R}\left(A+rX\right)}{r}\text{\quad in }G_1=\{X\mid 1<|X|<4,~A+r X\in\Omega_{\mu,R}\}$$
 		and denote $G_2=\{X\mid 2<|X|<3,~A+r X\in\Omega_{\mu,R}\}$, where $X=(x,y)$.
 		It follows that $\psi_r$ fulfills
 		\begin{equation*}
 			\mathrm{div}\left(\frac{\nabla\psi_r}{a+ry}\right)=rf\left(r\psi_r,a+ry\right)\text{\quad in }G_1\cap\{\psi_r>0\}.
 		\end{equation*}
 		Moreover, we obtain that
 		\begin{equation*}
 			0\leq\psi_r\leq\frac{Q}{r}\text{\quad in }G_1,~\psi_r=0\text{\quad and\quad}\frac{\partial\psi_r}{\partial\nu}=\lambda(a+ry)\text{\quad on }\Gamma_{\lambda,r},
 		\end{equation*}
 		where $\Gamma_{\lambda,r}=\partial\{\psi_r>0\}\cap\left\{0<y<\frac{H-a}{r}\right\}$ is the free boundary of $\psi_r$, and $\nu$ is the inner normal vector of $\Gamma_{\lambda,r}$.
 		
 		Since $\psi_r=0$ on the boundary $\partial\tilde{G}:=\partial G_1\cap\{X\mid A+rX\in\partial\Omega_{\mu,R}\}$ and the boundary $\partial\tilde{G}$ is $C^{2,\varsigma}$-smooth,  Harnack's inequality remains valid up to the boundary $\partial\tilde G$ (see Theorem B.1 in \cite{FR}). Hence, one can utilize the similar arguments in Theorem \ref{TB.1} to derive that
 		\begin{equation*}
 			\left|\nabla\psi_{\lambda,\mu,R}\left(A+rX\right)\right|=	\left|\nabla\psi_r(X)\right|\leq C\text{\quad in }G_2,
 		\end{equation*}
 		where the constant $C$ is independent of $r$ and $\frac{Q}{r}$. This completes the proof of \eqref{d10}.
 		
 		We proceed to show that $N\cup\overline{AP}\cup\Gamma_{\lambda,\mu,R}$ is $C^1$-smooth. To this end, we consider the blow-up sequence defined by
 		\begin{equation*}
 			\varphi_n(X)=\frac{\psi_{\lambda,\mu,R}\left(A+\rho_nX\right)}{\rho_n},
 		\end{equation*}
 		where $\rho_n\to0$ as $n\to\infty$ and $X=(x,y)$.
 		It follows from \eqref{d9} that for any $R>0$, there exists a subsequence $\{\varphi_n\}$, such that
 		$$\varphi_n\to\varphi_0\text{\quad uniformly in }B_R(0).$$ Notice that $\varphi_n$ satisfies
 		\begin{equation}\label{d11}
 			\mathrm{div}\left(\frac{\nabla\varphi_n}{a+\rho_ny}\right)=\rho_nf\left(\rho_n\varphi_n,a+\rho_n y\right)\text{\quad in }B_R(0)\cap\{\varphi_n>0\}.
 		\end{equation}
 		Then by taking the limit $\rho_n\to0$ in \eqref{d11}, we deduce that
 		\begin{equation*}
 			\Delta\varphi_0=0\text{\quad in }B_R(0)\cap\{\varphi_0>0\}.
 		\end{equation*}
 		Therefore, one can employ the analogous proof in Theorem 6.1 and Theorem 6.4 of \cite{ACF8} to conclude that $N\cup\overline{AP}\cup\Gamma_{\lambda,\mu,R}$ is $C^1$-smooth, and $\nabla\psi_{\lambda,\mu,R}$ is uniformly continuous in an $\Omega_{\mu,R}\cap\{\psi_{\lambda,\mu,R}>0\}$-neighborhood of $P$.
 	\end{proof}
 	Next, we aim to establish the  almost continuous  fit condition for the free boundary $\Gamma_{\lambda,\mu,R}$. To this end, we establish the continuous dependence of $\psi_{\lambda,\mu,R}$ and $k_{\lambda,\mu,R}$ with respect to $\lambda$ in the following lemma.
 	\begin{lemma}\label{L4.6}
 		For any  $\lambda\geq\lambda_a$	and $\mu,R\geq\bar\mu$, if $\lambda_n\to\lambda$, then
 		$$\psi_{\lambda_n,\mu,R}\to\psi_{\lambda,\mu,R}\text{\quad weakly in }H^1\left(\Omega_{\mu,R}\right)\text{ and uniformly in any compact subset of $\Omega_{\mu,R}$}.$$Moreover, one has
 		\begin{equation}\label{d12}
 			k_{\lambda_n,\mu,R}(a)\to k_{\lambda,\mu,R}(a).
 		\end{equation}
 	\end{lemma}
 	\begin{proof}
 		Denote $\psi_n=\psi_{\lambda_n,\mu,R}$ for simplicity. By virtue of Lemma \ref{L3.1}, we obtain that
 		\begin{equation*}
 			||\nabla\psi_n||_{L^{\infty}(K)}\leq C,
 		\end{equation*}
 		where $K\subset\subset\Omega_{\mu,R}$, and the constant $C$ is independent of $n$, $\mu$ and $R$. Hence, by utilizing similar arguments in Lemma \ref{L3.3}, we obtain that there exists a subsequence $\{\psi_n\}$ such that
 		$$\psi_{n}\to\psi_0\text{\quad uniformly in $K$},$$ and $\psi_0$ is a minimizer to the variational problem $(P_{\lambda,\mu,R})$. Moreover, we can demonstrate that $\psi_0=\psi_{\lambda,\mu,R}$ via the uniqueness of the minimizer $\psi_{\lambda,\mu,R}$.	
 		
 		Next, we argue by contradiction to prove \eqref{d12}. Suppose that there exists a $\sigma\neq0$ such that
 		\begin{equation*}
 			k_{\lambda_n,\mu,R}(a)\to k_{\lambda,\mu,R}(a)+\sigma\text{\quad as $n\to\infty$}.
 		\end{equation*}
 		Then we consider three cases for $\sigma$ to obtain a contradiction.
 		
 		\textbf{Case 1.} $\sigma>0$ and $k_{\lambda,\mu,R}(a)\geq0$.
 		
 		In light of Lemma \ref{L3.9}, one has
 		\begin{equation*}
 			\frac{1}{y}\frac{\partial\psi_n\left(x,a+0\right)}{\partial y}\geq\lambda_n\text{\quad on }\left\{k_{\lambda,\mu,R}(a)+\frac{\sigma}{3}<x<k_{\lambda,\mu,R}(a)+\frac{2\sigma}{3}\right\},
 		\end{equation*}
 		for sufficiently large $n$.
 		Set $D_n$ to be a domain bounded by $x=k_{\lambda_n,\mu,R}(y),~y=a,~x=k_{\lambda,\mu,R}(a)+\frac{\sigma}{3}\text{ and }x=k_{\lambda,\mu,R}(a)+\frac{2\sigma}{3}$. It is easy to check that
 		\begin{equation*}
 			\sigma_n=\min\left\{y\mid k_{\lambda_n,\mu,R}(y)=k_{\lambda,\mu,R}(a)+\frac{2\sigma}{3}\right\}\to a\text{\quad as }n\to\infty.
 		\end{equation*}
 		Then  Remark \ref{R4.1} implies that
 		\begin{equation*}
 			0<\frac{\sigma}{3}\leq C\left(\sigma_n-a\right),
 		\end{equation*}
 		which leads to a contradiction for sufficiently large $n$.
 		
 		\textbf{Case 2.} $\sigma>0$ and $k_{\lambda,\mu,R}(a)<0$.
 		
 		By virtue of the convergence of the free boundary (see  Theorem 3.1 in  \cite{ACF3}), one has
 		\begin{equation*}
 			\frac{1}{y}\frac{\partial\psi_{\lambda,\mu,R}\left(x,a\right)}{\partial y}=-\lambda\text{\quad if }k_{\lambda,\mu,R}(a)<x<\min\left\{k_{\lambda,\mu,R}(a)+\frac{2\sigma}{3},0\right\}.
 		\end{equation*}
 		Since $\psi_{\lambda,\mu,R}$ is continuous, we deduce that for some small $\varepsilon>0$,
 		\begin{equation*}
 			\mathrm{div}\left(\frac{\nabla\psi_{\lambda,\mu,R}}{y}\right)=f(\psi_{\lambda,\mu,R},y),~0<\psi_{\lambda,\mu,R}<Q\text{\quad in }D_\varepsilon,
 		\end{equation*}
 		and
 		\begin{equation*}
 			\psi_{\lambda,\mu,R}=0\text{\quad on }\partial D_\varepsilon\cap\{y=a\},
 		\end{equation*}
 		where $D_\varepsilon=\left\{(x,y)\mid k_{\lambda,\mu,R}(a)<x<\min\left\{k_{\lambda,\mu,R}(a)+\frac{2\sigma}{3},0\right\},~a-\varepsilon<y<a\right\}$.
 		Then we can derive a contradiction similar to Step 2 in Lemma \ref{L4.4}.
 		
 		\textbf{Case 3.} $\sigma<0$.
 		
 		The monotonicity of $\psi_{\lambda,\mu,R}$ with respect to $x$ implies that $k_{\lambda,\mu,R}(a)+\sigma\geq0.$ Suppose not. It follows from $\psi_{n}\to\psi_{\lambda,\mu,R}$ that
 		\begin{equation*}
 			\psi_{\lambda,\mu,R}(x,a)=0\text{\quad if }k_{\lambda,\mu,R}(a)+\sigma<x<\min\{k_{\lambda,\mu,R}(a),0\}.
 		\end{equation*}
 		However, the monotonicity of $\psi_{\lambda,\mu,R}$ gives that $\psi_{\lambda,\mu,R}(x,a)>0$ if $x<\min\{k_{\lambda,\mu,R}(a),0\}$, which leads to a contradiction. As in Case 2, we get
 		\begin{equation*}
 			\frac{1}{y}\frac{\partial\psi_{\lambda,\mu,R}(x,a+0)}{\partial y}=\lambda\text{\quad on }\left\{k_{\lambda,\mu,R}(a)+\frac{2\sigma}{3}<x<k_{\lambda,\mu,R}(a)+\frac{\sigma}{3}\right\}.
 		\end{equation*}
 		Then we can obtain a contradiction similar to Step 2 in Lemma \ref{L4.4} again.
 	\end{proof}
 	We proceed to establish the almost continuous fit condition for the free boundary $\Gamma_{\lambda,\mu,R}$ by using Lemma \ref{L4.6}.
 	\begin{lemma}\label{L4.7}
 		For any $\mu,R\geq\bar\mu$, there exists a large constant $\bar\lambda>\lambda_a$ (independent of $\mu$), such that $k_{\lambda,\mu,R}(a)<0$ for any $\lambda\geq\bar\lambda$.	
 	\end{lemma}
 	\begin{proof}
 		We argue by contradiction. Suppose that for any $k>0$, there exists a $\lambda_k\geq k$, such that $k_{\lambda_k,\mu,R}(a)\geq0$. We then consider the following two cases.
 		
 		\textbf{Case 1.} $D_{\mu,R}\cap\Gamma_{\lambda_k,\mu,R}=\varnothing$.
 		
 		In this case, we have
 		\begin{equation*}
 			\mathrm{div}\left(\frac{\nabla\psi_{\lambda_k,\mu,R}}{y}\right)=f(\psi_{\lambda_k,\mu,R},y)\text{\quad in }D_{\mu,R} \text{\quad and\quad}\psi_{\lambda_k,\mu,R}=0\text{\quad on }l_R.
 		\end{equation*}
 		It follows from elliptic estimates that
 		\begin{equation*}
 			\frac{\left|\nabla\psi_{\lambda_k,\mu,R}(x,y)\right|}{y}\leq CQ\text{\quad at }\hat{X}=(1,a),
 		\end{equation*}
 		where the constant $C$ is independent of $k$, $\mu$ and $R$.
 		However, Lemma \ref{L3.9}  yields
 		that
 		\begin{equation*}
 			\frac{\left|\nabla\psi_{\lambda_k,\mu,R}(x,y)\right|}{y}\geq\lambda_k\text{\quad at }\hat{X}=(1,a),
 		\end{equation*}
 		which leads to a contradiction for sufficiently large $k$.
 		
 		\textbf{Case 2.} $D_{\mu,R}\cap\Gamma_{\lambda_k,\mu,R}\neq\varnothing$.
 		
 		It follows from $k_{\lambda_k,\mu,R}(a)\geq0$ that there exists a small disc $B_{r_0}(X_k)$ with $X_k=(x_k,y_k)\in D_{\mu,R}$ and $r_0\leq\min\left\{\frac{a}{2},\frac{C_*\lambda_a}{2F_0}\right\}$ such that
 		\begin{equation*}
 			A\notin B_{r_0}(X_k),~B_{\frac{r_0}{8}}\left(X_k\right)\cap\Gamma_{\lambda_k,\mu,R}\neq\varnothing,
 		\end{equation*}
 		and
 		\begin{equation*}
 			\psi_{\lambda_k,\mu,R}=0\text{ on }\partial\Omega_{\mu,R}\cap B_{r_0}(X_k),\text{\quad if }\partial\Omega_{\mu,R}\cap B_{r_0}(X_k)\neq\varnothing,
 		\end{equation*}
 		where $C_*$ coincides with that in \eqref{c1}.
 		Based on Remark \ref{R3.1}, one has
 		\begin{equation*}
 			\frac{Q}{r_0}\geq\frac{1}{r_0}\left(\fint_{B_{r_0}(X_k)}\psi_{\lambda_k,\mu,R}^2~dX\right)^{\frac{1}{2}}\geq C_*\lambda_k y_k\geq C_*\lambda_ka,
 		\end{equation*}
 		where $C_*$ is independent of $k$, $\mu$ and $R$. This yields a contradiction for  sufficiently large $k$.
 	\end{proof}
 In the  final  theorem of this section, we prove that if $\lambda_{\mu,R}>\lambda_a$, then the free boundary $\Gamma_{\lambda_{\mu,R},\mu,R}$ satisfies the continuous fit condition.
 \begin{theorem}\label{T4.8}
 	For any $\mu,R\geq\bar\mu$, there exists a $\lambda_{\mu,R}\in[\lambda_a,\bar\lambda]$ such that
 	\begin{equation*}
 		-\mu< k_{\lambda_{\mu,R},\mu,R}(a)\leq0.
 	\end{equation*}
 	In particular, if $\lambda_{\mu,R}>\lambda_a$, then
 	\begin{equation*}
 		k_{\lambda_{\mu,R},\mu,R}(a)=0.
 	\end{equation*}	
 \end{theorem}
 \begin{proof}
 	We define a set
 	\begin{equation*}
 		\Sigma_{\mu,R}=\{\lambda\geq \lambda_a\mid k_{\lambda,\mu,R}(a)<0\}.
 	\end{equation*}
 	It follows from Lemma \ref{L4.7} that
 	\begin{equation*}
 		\lambda\in\Sigma_{\mu,R} \text{\quad for any }\lambda\geq\bar\lambda.
 	\end{equation*}
 	Therefore, $\Sigma_{\mu,R}\neq\varnothing.$ Define
 	\begin{equation*}
 		\lambda_{\mu,R}=\inf\limits_{\lambda\in\Sigma_{\mu,R}}\lambda.
 	\end{equation*}
 	Then one has
 	\begin{equation*}
 		-\mu< k_{\lambda_{\mu,R},\mu,R}(a)\leq0\text{\quad and\quad} \lambda_a\leq\lambda_{\mu,R}\leq\bar\lambda.
 	\end{equation*}
 	
 	Moreover, if $\lambda_{\mu,R}>\lambda_a$, we assert that
 	\begin{equation*}
 		k_{\lambda_{\mu,R},\mu,R}(a)=0.
 	\end{equation*}
 	If not, in view of the continuous dependence of $k_{\lambda_{\mu,R},\mu,R}(a)$ on $\lambda_{\mu,R}$, we can find a $\tilde{\lambda}_{\mu,R}$ with $\lambda_a\leq\tilde{\lambda}_{\mu,R}<\lambda_{\mu,R}$ and with $\lambda_{\mu,R}-\tilde{\lambda}_{\mu,R}$ sufficiently small such that $k_{\tilde{\lambda}_{\mu,R},\mu,R}(a)<0$, which contradicts the definition of $\lambda_{\mu,R}$.
 \end{proof}

 \section{The smooth fit condition of the free boundary $\Gamma_{\lambda_\mu,\mu}$}\label{s5}
 In this section, by taking the limit $R$ to $+\infty$,
  we will demonstrate that the free boundary $\Gamma_{\lambda_\mu,\mu}$ satisfies the continuous  and smooth fit conditions.

 Firstly, we introduce a variational problem $(P_{\lambda_\mu,\mu})$ in the following.

 \textbf{The variational problem} $(P_{\lambda_\mu,\mu})$. For any bounded set $E_\mu\subset
\Omega_\mu=\Omega\cap\{x>-\mu\}$ with Lipschitz boundary, find a $\psi_{\lambda_\mu,\mu}\in K_\mu$ with $\lambda_\mu\geq\lambda_a$, such that
\begin{equation*}
	J_{\lambda_\mu,\mu}\left(\psi_{\lambda_\mu,\mu};E_\mu\right)\leq J_{\lambda_\mu,\mu}(\phi;E_\mu)\text{\quad for any $\phi\in K_\mu$ with $\phi=\psi_{\lambda_\mu,\mu}$ on }\partial  E_\mu,
\end{equation*}
where
\begin{equation*}
	J_{\lambda_\mu,\mu}(\phi;E_\mu)=\int_{E_\mu}\frac{|\nabla\phi|^2}{y}+F(\phi,y)+\lambda_\mu^2yI_{\{\phi>0\}\cap D_\mu}\ dX,
\end{equation*}
and $D_\mu=D\cap\{x>-\mu\}$. Moreover,
\begin{equation*}
	\begin{aligned}
	K_\mu=\{\phi\in H^1_{\mathrm{loc}}(\mathbb{R}^2)\mid ~&\phi=0\text{  lies below }I\cup N\cup l,\ \phi=Q\text{ lies above }L_2,\ \phi\leq\bar\psi\text{ a.e. in }\mathbb{R}^2,\\
	&\phi=\bar\psi\text{\quad on }\sigma_\mu^-\}.
	\end{aligned}
\end{equation*}

Next, we prove the existence of the  minimizer to the variational problem
$(P_{\lambda_\mu,\mu})$, and derive several of its  properties.
\begin{theorem}\label{T5.1}
	There exist a $\lambda_\mu\in[\lambda_a,\bar\lambda]$ and a minimizer $\psi_{\lambda_\mu,\mu}$ to the variational problem $(P_{\lambda_\mu,\mu})$. Moreover, $\psi_{\lambda_\mu,\mu}$ satisfies the following properties:
	
	$(1)$ $\psi_{\lambda_\mu,\mu}(x_1,y)\geq\psi_{\lambda_\mu,\mu}(x_2,y)$ for any $x_1<x_2$ and the free boundary $\Gamma_{\lambda_\mu,\mu}=D_\mu\cap\partial\{\psi_{\lambda_\mu,\mu}>0\}$ is $C^{2,\varsigma}$-smooth for some $\varsigma\in(0,1)$;
	
	$(2)$ $-\mu< k_{\lambda_\mu,\mu}(a)\leq0$;
	
	$(3)$ $\psi_{\lambda_\mu,\mu}(x,y)\leq \hat C y^2$ in $\Omega_\mu$.
\end{theorem}
\begin{proof}
	For any sequence $R_n\to+\infty$ as $n\to\infty$, it follows from Lemma \ref{L4.7} and Theorem \ref{T4.8} that there exists a $\lambda_{\mu,R_n}\in[\lambda_a,\bar\lambda]$, such that $-\mu<k_{\lambda_{\mu,R_n},\mu,R_n}(a)\leq0$. For simplicity, we denote $\psi_n=\psi_{\lambda_{\mu,R_n},\mu,R_n}$ in the following.
	
	Similar to Lemma \ref{L3.1}, one has
	\begin{equation*}
		||\nabla\psi_{n}||_{L^\infty(K)}\leq  C\text{\quad for any compact subset }K\subset\mathbb{R}^2,
	\end{equation*}
	for sufficiently large $n$, where the constant $C$ is independent of $n.$ Then there exists a subsequence $\{\lambda_{\mu,R_n}\}$, such that
	\begin{equation*}
		\lambda_{\mu,R_n}\to\lambda_\mu\text{ and }\psi_{n}\to\psi_{\lambda_\mu,\mu}\text{ weakly in  $H^1(K)$ and uniformly in $K$},
	\end{equation*}
	where $\lambda_\mu\in[\lambda_a,\bar \lambda]$.
	Next, by utilizing  similar arguments in the proof of statement (4) in Lemma \ref{L3.3}, we obtain that $\psi_{\lambda_\mu,\mu}$ is a minimizer to the variational problem $(P_{\lambda_\mu,\mu})$.

By means of Lemma \ref{L4.2}, one has $\psi_{\lambda_\mu,\mu}(x,y)$ is decreasing with respect to $x$. Hence, there exists a function $k_{\lambda_\mu,\mu}(y)$ such that the free boundary $\Gamma_{\lambda_\mu,\mu}$ satisfies
\begin{equation*}
\Gamma_{\lambda_\mu,\mu}=	D_\mu\cap\partial\{\psi_{\lambda_\mu,\mu}>0\}=\{(x,y)\in D_\mu\mid x=k_{\lambda_\mu,\mu}(y)\}.
\end{equation*}
The results in Section 3 imply that the free boundary $\Gamma_{\lambda_\mu,\mu}$ is $C^{2,\varsigma}$-smooth and
\begin{equation*}
	\frac{|\nabla\psi_{\lambda_\mu,\mu}|}{y}=\lambda_\mu\text{\quad on }\Gamma_{\lambda_\mu,\mu}.
\end{equation*}
The continuous dependence of $k_{\lambda,\mu,R}(a)$ with respect to $\lambda$  implies that
\begin{equation*}
-\mu<	k_{\lambda_\mu,\mu}(a)=\lim\limits_{n\to\infty}k_{\lambda_{\mu,R_n},\mu,R_n}(a)\leq0.
\end{equation*}
Moreover, in view of \eqref{b2}, there exists a constant $\hat C$, such that
$\psi_{\lambda_\mu,\mu}\leq\hat C y^2$.
\end{proof}
Next, we show that the free boundary $\Gamma_{\lambda_\mu,\mu}$ can be described as a continuous function $x=k_{\lambda_\mu,\mu}(y)$.
\begin{lemma}\label{L5.2}
	The free boundary $\Gamma_{\lambda_\mu,\mu}$ can be described as a continuous function $x=k_{\lambda_\mu,\mu}(y)$ for any $y\in(a,h_{\lambda_\mu})$, where $h_{\lambda_\mu}=\chi(0;\lambda_\mu)$ is the asymptotic height uniquely determined by  \eqref{b29}.
	 In addition,
	\begin{equation*}
		\lim\limits_{y\to h_{\lambda_\mu}^-}k_{\lambda_\mu,\mu}(y)=+\infty.
	\end{equation*}
	Furthermore, there exists a large $x^*$, such that the free boundary $\Gamma_{\lambda_\mu,\mu}$ can be described as $y=m_{\lambda_\mu,\mu}(x)$ if $x>x^*$, and
	\begin{equation*}
		\lim\limits_{x\to+\infty}m_{\lambda_\mu,\mu}(x)=h_{\lambda_\mu}\text{\quad and\quad}\lim\limits_{x\to+\infty}m_{\lambda_\mu,\mu}'(x)=0.
	\end{equation*}
\end{lemma}	
\begin{proof}
	In the sequel, we shall verify that the function $k_{\lambda_\mu,\mu}(y)$ is continuous in $(a,h_{\lambda_\mu})$ and $	\lim\limits_{y\to h_{\lambda_\mu}^-}k_{\lambda_\mu,\mu}(y)=+\infty.$
	The proof will be divided into two steps.
	
	\textbf{Step 1.} In this step, we show that  the free boundary $\Gamma_{\lambda_\mu,\mu}$ is a  continuous curve.
	
	It follows from statement (2) in Theorem \ref{T5.1}  that $-\mu< k_{\lambda_\mu,\mu}(a)\leq0$.  If the free boundary $\Gamma_{\lambda_\mu,\mu}$ is not a continuous curve, there exist two numbers $a_1$ and $a_2$ with $a<a_1<a_2<H$ such that
	$k_{\lambda_\mu,\mu}(y)$ is bounded and continuous in $(a,a_1)$
and
\begin{equation*}
 \lim\limits_{y\to a_1^-}k_{\lambda_\mu,\mu}(y)=+\infty\text{\quad and }\lim\limits_{y\to a_2^+}k_{\lambda_\mu,\mu}(y)=+\infty.
\end{equation*}	

For any $\varepsilon>0$, it follows from
$\lim\limits_{y\to a_1^-}k_{\lambda_\mu,\mu}(y)=+\infty$ that there exists a large  $x^*>0$, such that the free boundary $\Gamma_{\lambda_\mu,\mu}\cap\{x>x^*\}$ satisfies the flatness condition in $E_\varepsilon^1=\{(x,y)\mid x>x^*,a_1-\varepsilon<y<a_1+\varepsilon\}$ (see Section 3 in \cite{F}). Then the free boundary $\Gamma_{\lambda_\mu,\mu}\cap\{x>x^*\}$ can be written as $y=j_{\lambda_\mu,\mu}(x)$. Here the function $j_{\lambda_\mu,\mu}(x)$ is monotonically increasing with respect to $x$. Moreover, the flatness condition implies $j_{\lambda_\mu,\mu}(x)$ is smooth for any $x>x^*$ and
\begin{equation*}
j_{\lambda_\mu,\mu}(x)\to a_1,\ \lim\limits_{x\to+\infty}j_{\lambda_\mu,\mu}'(x)=0\text{ and }||j_{\lambda_\mu,\mu}||_{C^{2,\varsigma_1}\left([x^*,+\infty)\right)}\leq C,
\end{equation*}
where the constant $C$ is independent of $x^*$ and $0<\varsigma_1<\varsigma<1$.

	Similarly, the results in the above remain valid for the free boundary $\Gamma_{\lambda_\mu,\mu}\cap\{x>x^*\}$ in $(a_2-\varepsilon,a_2+\varepsilon)$.
	
Set $$\psi_{n}(x,y)=\psi_{\lambda_\mu,\mu}(x+x_n,y)\text{\quad for any sequence $\{x_n\}$ with $x_n\rightarrow\infty$,}$$	
and $E=\{(x,y)\mid-\infty<x<+\infty,\ a_1<y<a_2\}$. By virtue of the standard elliptic estimates, there exists a subsequence $\{\psi_n\}$ such that
\begin{equation*}
	\psi_n\to\psi_0\text{\quad in $C^{2,\varsigma_2}(E_1)$ \ as $n\to\infty$},
\end{equation*}
where $0<\varsigma_2<\varsigma_1$ and $E_1\subset\subset E$.	
Here the blow-up limit $\psi_0$ solves the  problem
\begin{equation}\label{e1}
	\left\{
	\begin{aligned}
	&\mathrm{div}\left(\frac{\nabla\psi_0}{y}\right)=f(\psi_0,y)\text{\quad in }E;\\
	&\psi_0(x,a_1)=\psi_0(x,a_2)=0;\\
	&\frac{1}{y}\frac{\partial\psi_0(x,a_1)}{\partial y}=\lambda_\mu;\ \frac{1}{y}\frac{\partial\psi_0(x,a_2)}{\partial y}=-\lambda_\mu.
	\end{aligned}
	\right.
\end{equation}
It follows from \eqref{b33} that $0$ is a solution to the elliptic equation $\eqref{e1}_1$.
Next, by utilizing the similar arguments in the proof of Lemma \ref{LA.2}, we obtain that the solution to \eqref{e1} is unique and thus
\begin{equation*}
	\psi_0\equiv0\text{\quad in }E,
\end{equation*}
which contradicts $\eqref{e1}_3$.


\textbf{Step 2.} In this step, we show that the asymptotic height of the free boundary $\Gamma_{\lambda_\mu,\mu}$ is  $h_{\lambda_\mu}=\chi(0;\lambda_\mu)$.

From the results in Step 1, it follows that there exists an $h_0$ such that
\begin{equation}\label{e2}
	\lim\limits_{y\to h_0^-}k_{\lambda_\mu,\mu}(y)=+\infty\text{\quad and\quad }\psi_{\lambda_\mu,\mu}>0\text{\quad in }D_\mu\cap\{y>h_0\}.
\end{equation}
Next, we claim that $$h_0=h_{\lambda_\mu}.$$
It follows from \eqref{e2} that there exists a large $x^*>0$, such that the free boundary $\Gamma_{\lambda_\mu,\mu}\cap\{x>x^*\}$ satisfies the flatness condition in $E^2_\varepsilon=\{(x,y)\mid x>x^*,h_0-\varepsilon<y<h_0+\varepsilon\}$. Then the free boundary $\Gamma_{\lambda_\mu,\mu}\cap\{x>x^*\}$ can be written as $y=m_{\lambda_\mu,\mu}(x)$. Here the function $m_{\lambda_\mu,\mu}$ is monotonically increasing with respect to $x$.  Moreover, we get $m_{\lambda_\mu,\mu}$ is smooth for any $x>x^*$ and
\begin{equation*}
m_{\lambda_\mu,\mu}(x)\to h_0,\ \lim\limits_{x\to+\infty}m_{\lambda_\mu,\mu}'(x)=0\text{ and }||m_{\lambda_\mu,\mu}||_{C^{2,\varsigma_1}\left([x^*,+\infty)\right)}\leq C,
\end{equation*}
where the constant $C$ is independent of $x^*$ and $0<\varsigma_1<\varsigma<1$.

Denote
\begin{equation*}
\psi_n(x,y)=\psi_{\lambda_\mu,\mu}(x+n,y),
\end{equation*}
and $\bar E=\{(x,y)\mid -\infty<x<+\infty,\ h_0<y<H\}$. The elliptic estimates imply that there exists a subsequence $\{\psi_n\}$ such that
\begin{equation*}
	\psi_n\to\psi_1\text{\quad in $C^{2,\varsigma_2}(E_2)$ as  }n\to\infty,
\end{equation*}
where $0<\varsigma_2<\varsigma_1$ and $E_2\subset\subset\bar E$. Here $\psi_1$ is a solution to the problem
\begin{equation}\label{e3}
	\left\{
	\begin{aligned}
	&\mathrm{div}\left(\frac{\nabla\psi_1}{y}\right)=f(\psi_1,y)\text{\quad in }\bar E;\\
	&\psi_1(x,h_0)=0;\ \psi_1(x,H)=Q;\\
	&\frac{1}{y}\frac{\partial\psi_1(x,h_0)}{\partial y}=\lambda_\mu.
	\end{aligned}
	\right.
\end{equation}

Set
\begin{equation*}
	\psi_1(y)=\int_{h_0}^{y}tu_1(t)\ dt,
\end{equation*}where $u_1$ is defined in \eqref{b32} with $\lambda=\lambda_\mu$ and $h_0=\chi(0;\lambda_\mu)$. 
 It is easy to check that $\psi_1(y)$ is a solution to the elliptic equation $\eqref{e3}_1$. Hence,
 Lemma \ref{LA.2} implies that  $\psi_1(y)$ is the unique solution to \eqref{e3}.

However, one has $h_{\lambda_\mu}=\chi(0;\lambda_\mu)$.
Then the monotonicity of $h$ with respect
to $\lambda$ in Subsection 2.2 implies $h_0=h_{\lambda_\mu}$.
\end{proof}
We are now in a position to establish the continuous and smooth fit conditions  of the free boundary $\Gamma_{\lambda_\mu,\mu}$.
\begin{lemma}\label{L5.3}
	The free boundary $\Gamma_{\lambda_\mu,\mu}$ satisfies the continuous and smooth fit conditions
	\begin{equation*}
		k_{\lambda_\mu,\mu}\left(a\right)=g\left(a\right)=0\text{\quad and\quad}\lim\limits_{y\to a^+}k_{\lambda_\mu,\mu}'\left(y\right)=k_{\lambda_\mu,\mu}'\left(a\right)=g'\left(a\right).
	\end{equation*}	
	Moreover, $\nabla\psi_{\lambda_\mu,\mu}$ is uniformly continuous in a $\left\{\psi_{\lambda_\mu,\mu}>0\right\}$-neighborhood of $A.$
\end{lemma}
\begin{proof}
It follows from statement (2) in Theorem \ref{T5.1} that
$$-\mu<k_{\lambda_\mu,\mu}(a)\leq0.$$

If 	$-\mu<k_{\lambda_\mu,\mu}(a)<0$, we consider the following two cases.

\textbf{Case 1.} $\lambda_{\mu}>\lambda_a$.
	
By virtue of  the continuous dependence of $k_{\lambda,\mu,R}$ with respect to $\lambda$, there exists a large $R_n$  with $\lambda_{\mu,R_n}>\lambda_a$ such that $$k_{\lambda_{\mu,R_n},\mu,R_n}(a)<0,$$
which contradicts Theorem \ref{T4.8}.

	\textbf{Case 2.} $\lambda_{\mu}=\lambda_a$.
	
	We first claim that
	\begin{equation}\label{e4}
	\text{the free boundary }	\Gamma_{\lambda_\mu,\mu}=\varnothing,
	\end{equation}
	namely, $0<\psi_{\lambda_\mu,\mu}<Q$ in $D_\mu$.
If not, one has the asymptotic height $h_{\lambda_\mu}$ of the free boundary $\Gamma_{\lambda_\mu,\mu}$ fulfills $h_{\lambda_\mu}>a$. Hence,
\begin{equation}\label{e5}
	\Gamma_{\lambda_\mu,\mu}=\{(x,y)\in D_\mu\mid x=k_{\lambda_\mu,\mu}(y), a<y<h_{\lambda_\mu}\}.
\end{equation}
Since $\lambda_\mu=\lambda_a$,
 the monotonicity of  the  asymptotic height $h$ with respect to $\lambda$ implies that  $$h_{\lambda_{\mu}}=a,$$
 which contradicts \eqref{e5}. Hence, the claim \eqref{e4} is true.

 In light of Theorem \ref{T4.8}, it follows that the free boundary $x=k_{\lambda_{\mu,R_n},\mu,R_n}(y)$ is non-empty and satisfies $-\mu< k_{\lambda_{\mu,R_n},\mu,R_n}(a)\leq0$.
 Then by the convergence of the free boundary (see Theorem 3.1 in  \cite{ACF3}), one has
	\begin{equation*}
		\psi_{\lambda_{\mu},\mu}(x,a)=0\text{\quad and\quad}\frac{1}{y}\frac{\partial\psi_{\lambda_{\mu},\mu}(x,a+0)}{\partial y}=\lambda_\mu\text{\quad on }\{x>0\}.
	\end{equation*}
	Therefore, we can derive a contradiction as in Step 2 of Lemma \ref{L4.4}.
	
	By virtue of Lemma \ref{L4.5},
	the continuous fit condition implies the smooth fit condition $$\lim\limits_{y\to a^+}k_{\lambda_\mu,\mu}'\left(y\right)=k_{\lambda_\mu,\mu}'\left(a\right)=g'\left(a\right),$$
	and $\nabla\psi_{\lambda_\mu,\mu}$ is uniformly continuous in a $\left\{\psi_{\lambda_\mu,\mu}>0\right\}$-neighborhood of $A$.
\end{proof}
 		
\section{The existence of the solution to the cavity flow problem with swirl}\label{s6}
In this section, we will establish the existence of the solution to the cavity flow with swirl by taking the limit $\mu\to+\infty$.

To begin with, we define the following variational problem.

\textbf{The variational problem $(P_\lambda)$}. For any bounded set $E\subset\Omega$ with Lipschitz boundary, find a $\psi_\lambda\in K$ with $\lambda\in[\lambda_a,\bar\lambda]$, such that
\begin{equation*}
	J_{\lambda}\left(\psi_\lambda;E\right)\leq J_{\lambda}(\phi;E)\text{\quad for any $\phi\in K$ with $\phi=\psi_\lambda$ on }\partial  E,
\end{equation*}
where
\begin{equation*}
	J_{\lambda}(\phi;E)=\int_{E}\frac{|\nabla\phi|^2}{y}+F(\phi,y)+\lambda^2yI_{\{\phi>0\}\cap D}\ dX,
\end{equation*}
 Moreover,
\begin{equation*}
	\begin{aligned}
		K=\left\{\phi\in H^1_{\mathrm{loc}}(\mathbb{R}^2)\mid\phi=0\text{  lies below }I\cup N\cup l,\ \phi=Q\text{ lies above }L_2,\ \phi\leq\bar\psi\text{ a.e. in }\mathbb{R}^2\right\}.
	\end{aligned}
\end{equation*}

Next, we establish the existence of the minimizer to the variational problem and study some important properties of the minimizer.
\begin{theorem}\label{T6.1}
	There exist a $\lambda\in[\lambda_a,\bar\lambda]$ and a minimizer $\psi_{\lambda}$ to the variational problem $(P_{\lambda})$. Moreover, $\psi_{\lambda}$ satisfies the following properties:
	
	$(1)$ $\psi_{\lambda}(x_1,y)\geq\psi_{\lambda}(x_2,y)$ for any $x_1<x_2$ and the free boundary $\Gamma_\lambda=D\cap\partial\{\psi_\lambda>0\}$ is $C^{2,\varsigma}$-smooth for some $\varsigma\in(0,1)$. Moreover, $\frac{|\nabla\psi_\lambda|}{y}=\lambda$ on $\Gamma_\lambda$;
	
	$(2)$ the free boundary $\Gamma_\lambda$ satisfies the continuous and smooth fit conditions
\begin{equation*}
	k_\lambda(a)=g(a)=0\text{\quad and\quad}\lim\limits_{y\to a^+}k_\lambda'(y)=k_\lambda'(a)=g'(a).
\end{equation*}
Moreover, $\nabla\psi_\lambda$ is uniformly continuous in a $\{\psi_\lambda>0\}$-neighborhood of $A$;
	
	$(3)$  the free boundary $\Gamma_\lambda$ can be described as a continuous function $x=k_\lambda(y)$ for any $y\in[a,h)$, where $h=h_\lambda$ is the asymptotic height uniquely determined by \eqref{b29}. Furthermore, there exists a large $x^*$, such that the free boundary $\Gamma_{\lambda}$ can be described as $y=m_\lambda(x)$ if $x>x^*$, and
	\begin{equation*}
		\lim\limits_{x\to+\infty}m_\lambda(x)=h\text{\quad and }\lim\limits_{x\to+\infty}m_\lambda'(x)=0;
	\end{equation*}

	$(4)$ $\psi_{\lambda}(x,y)\leq \hat C y^2$ in $\Omega$.
\end{theorem}
\begin{proof}
	For any sequence $\mu_n\to+\infty$, it follows from Lemma \ref{L5.3} that there exists a $\lambda_{\mu_n}\in[\lambda_a,\bar\lambda]$ such that the free boundary $\Gamma_{\lambda_{\mu_n},\mu_n}$ of the minimizer $\psi_{\lambda_{\mu_n},\mu_n}$ satisfies the continuous and smooth fit conditions
	\begin{equation*}
	k_{\lambda_{\mu_n},\mu_n}(a)=g(a)=0\text{\quad and\quad}\lim\limits_{y\to a^+}k_{\lambda_{\mu_n},\mu_n}'(y)=k_{\lambda_{\mu_n},\mu_n}'(a)=g'(a).
	\end{equation*}
	
	Denote $\psi_n=\psi_{\lambda_{\mu_n},\mu_n}$ in the following. Arguments similar to those in Theorem \ref{T5.1} show that there exists a subsequence $\{\lambda_{\mu_n}\}$, such that $\lambda_{\mu_n}\to\lambda\in[\lambda_a,\bar\lambda]$ and
	\begin{equation*}
		\psi_n\to\psi_\lambda\text{ weakly in $H^1(K)$ and uniformly in $K$},
	\end{equation*}
	where $K\subset\subset\mathbb{R}^2$. Here $\psi_\lambda$ is a minimizer of the variational problem $(P_\lambda)$. The statement (1) in Theorem \ref{T5.1} gives that $\psi_\lambda(x,y)$ is decreasing with respect to $x$ and the free boundary $\Gamma_\lambda=D\cap\partial\{\psi_\lambda>0\}$ is $C^{2,\varsigma}$-smooth for some $\varsigma\in(0,1)$. Moreover, $\frac{|\nabla\psi_\lambda|}{y}=\lambda$ on $\Gamma_\lambda$. Hence, the free boundary $\Gamma_\lambda\subset D$ can be described as a function $x=k_\lambda(y)$ and
	$k_\lambda(a)=\lim\limits_{n\to\infty}k_{\lambda_{\mu_n},\mu_n}(a)$. Moreover, it follows from Lemma \ref{L5.3} that $N\cup\Gamma_\lambda$ is $C^1$-smooth at $A$, that is
	\begin{equation}\label{f1}
		k_\lambda(a)=g(a)=0\text{\quad and\quad}\lim\limits_{y\to a^+}k_\lambda'(y)=k_\lambda'(a)=g'(a),
	\end{equation}
	and $\nabla\psi_\lambda$ is uniformly continuous in a $\{\psi_\lambda>0\}$-neighborhood of $A$.
	
	Next, we claim that the function $x=k_\lambda(y)$ is continuous for any $y\in(a,h)$, where $h=h_\lambda$ is the asymptotic height uniquely determined by \eqref{b29}.
	In view of \eqref{f1}, one has
	\begin{equation*}
		k_\lambda(y)>-\infty\text{\quad in }(a,a+\delta)\text{ for some small $\delta>0$}.
	\end{equation*}
	
	In the sequel, we verify that
	\begin{equation}\label{f2}
		k_\lambda(y)>-\infty\text{\quad for any }y\in(a,h),
	\end{equation}
	where $h=h_\lambda=\lim\limits_{n\to\infty}h_{\lambda_{\mu_n}}$ is uniquely determined by \eqref{b29}.
We argue by contradiction. Then there exists $b_1>a$, such that
\begin{equation*}
	x=k_\lambda(y) \text{\quad is bounded and continuous in $(a,b_1)$},
\end{equation*}
and
\begin{equation*}
	\lim\limits_{y\to b_1^-}k_\lambda(y)=-\infty.
\end{equation*}	
Set
\begin{equation*}
	\psi_n(x,y)=\psi_\lambda(x-n,y)\text{\quad for  sufficiently large $n$}
\end{equation*}
and $E=\{(x,y)\mid-\infty<x<+\infty,\ 0<y<b_1\}$.
Similar to Step 1 in Lemma \ref{L5.2}, we obtain that there exists a subsequence $\{\psi_n\}$ such that
\begin{equation*}
\psi_n\to\psi_0\text{\quad in $C^{2,\alpha}(E_1)$ as $n\to\infty$},
\end{equation*}
where $E_1\subset\subset E.$ Moreover, $\psi_0$ is a solution to the problem
\begin{equation}\label{f3}
	\left\{
	\begin{aligned}
		&\mathrm{div}\left(\frac{\nabla\psi_0}{y}\right)=f(\psi_0,y) \text{\quad in $E$};\\
		&\psi_0(x,0)=\psi_0(x,b_1)=0;\\
		&\frac{1}{y}\frac{\partial\psi_0(x,b_1)}{\partial y}=-\lambda.
	\end{aligned}
	\right.
\end{equation}
By virtue of Lemma \ref{LA.2}, one has
\begin{equation*}
	\psi_0\equiv0\text{\quad in $E$},
\end{equation*}
which contradicts $\eqref{f3}_3$. Hence, the conclusion \eqref{f2} is true.

It follows from Lemma \ref{L5.2} that there exist a large $x^*$ and a function $m_\lambda(x)=\lim\limits_{n\to\infty}m_{\lambda_{\mu_n},\mu_n}$, such that the free boundary $\Gamma_\lambda$ can be described as $y=m_\lambda(x)$ if $x>x^*$, and
\begin{equation*}
	\lim\limits_{x\to+\infty}m_\lambda(x)=h\text{\quad and }\lim\limits_{x\to+\infty}m_\lambda'(x)=0.
\end{equation*}

 Finally, the statement (3) in Theorem \ref{T5.1} gives that
 \begin{equation*}
 	\psi_\lambda(x,y)\leq\hat Cy^2\text{\quad in $\Omega$}.
 \end{equation*}
\end{proof}
We are now in a position to establish the regularity of $\frac{\nabla\psi_\lambda}{y}$ near the axis $I$ in the following lemma.
\begin{lemma}\label{L6.2}
	$\frac{\nabla\psi_\lambda}{y}$ is H\"{o}lder continuous up to the axis $I\setminus B$, and it is proved that
	\begin{equation*}
		\lim\limits_{y\to0^+}\frac{\partial_x\psi_\lambda(x,y)}{y}=0\text{\quad for any $x\in(-\infty,b)$}.
	\end{equation*}
	Moreover, one has
	\begin{equation}\label{f4}
		\lim\limits_{X\to B}\frac{\nabla\psi_{\lambda}\left(X\right)}{y}=0 \text{\quad for any $X=(x,y)\in\Omega_0$}.
	\end{equation}
\end{lemma}
\begin{proof}
	The proof proceeds in two steps.	
	
	\textbf{Step 1.} In this step, we will prove that $\frac{\nabla\psi_\lambda}{y}$ is H\"{o}lder continuous near the axis $I\setminus B.$
	
	It follows from statement (4) in Theorem \ref{T6.1} that
	\begin{equation}\label{f5}
		\psi_\lambda\leq \hat Cy^2\text{\quad in }\Omega,
	\end{equation} 	
	which together with the similar arguments in Lemma \ref{L3.1} implies that
	\begin{equation}\label{f6}
		\left|\frac{\nabla\psi_\lambda(x,y)}{y}\right|\leq C\text{\quad in }\Omega\cap\left\{y<\frac{a}{4}\right\},
	\end{equation}
	where the constant $C$ is independent of $y.$
	
	Next, we define an auxiliary function $$\varphi\left(x,y\right)=\frac{\psi_\lambda(x,y)}{y^2},$$
	which satisfies
	\begin{equation}\label{f7}
		\Delta \varphi+\frac{3}{y}\partial_y\varphi=\frac{f\left(y^2\varphi,y\right)}{y}\text{\quad in }\Omega_0.
	\end{equation}
	By virtue of \eqref{f5}, it is easy to check that
	\begin{equation*}
		\varphi\leq C\text{\quad near  $I$},
	\end{equation*}
	which gives that $\varphi$ is well defined in $\overline{\Omega_0}.$ This together with \eqref{f6} implies that
	\begin{equation}\label{f8}
		\left|\nabla\varphi\right|^2=\frac{(\partial_x\psi_\lambda)^2}{y^4}+\left(\frac{\partial_y\psi_\lambda}{y^2}-\frac{2\varphi}{y}\right)^2\leq C\frac{1}{y^2}.
	\end{equation}
	
	Next, we define a five-dimensional function	
	$$\Psi(\tilde X)=\varphi(x_1,|x'|)\text{\quad in }B_{4r}\left( \tilde X_0\right)\text{ for some small $r$},$$
	where $\tilde X=(x_1,x')$ with $x'=(x_2,x_3,x_4,x_5)$ and $\tilde X_0=(x_0,0)$ with $x_0<b$.
	With the aid of \eqref{f8}, one has
	\begin{equation*}
			\int_{B_{4r}(\tilde X_0)}|\nabla\Psi|^2~d\tilde X\leq C\int_{B_{4r}(\tilde X_0)}\frac{1}{|x'|^2}~d\tilde X\leq C r^3,
	\end{equation*}
	which gives that
	\begin{equation}\label{f9}
		\Psi\in H^1\left(B_{4r}\left(\tilde X_0\right)\right).
	\end{equation}
	By means of \eqref{f7}, we obtain that $\Psi$ solves equation
	\begin{equation}\label{f10}
			\Delta\Psi=\frac{f(|x'|^2\Psi,|x'|)}{|x'|}\ \text{\quad in }\ B_{4r}^\varepsilon\left( \tilde X_0\right),
	\end{equation}
	for any $\varepsilon>0,$  where $B_{4r}^\varepsilon\left(\tilde X_0\right)=B_{4r}\left(\tilde X_0\right)\cap\left\{|x'|>\varepsilon\right\}.$ Denote
$$G(s,t)=\frac{f(st,\sqrt{s})}{\sqrt{s}}=\mathcal{B}'\left(st\right)-\frac{\Lambda\left(st\right)\Lambda'\left(st\right)}{s}.$$

	Similar to the proof of \eqref{b11}, one has
	\begin{equation}\label{f11}
		\left|\frac{f(\psi,y)}{y}\right|\leq \left|\frac{F^*\psi(x,y)}{y}\right|\leq \left|\frac{F^*\bar\psi(y)}{y}\right|\leq C,
	\end{equation}
which implies that
	\begin{equation}\label{f12}
		\left|G\left(|x'|^2,\Psi(\tilde X)\right)\right|\leq C.
	\end{equation}
	
	Next, we claim that $\Psi$ satisfies
	\begin{equation}\label{f13}
		\Delta\Psi=G\left(|x'|^2,\Psi(\tilde X)\right) \text{\quad in $B_{4r}(\tilde X_0)$ in the weak sense}.
	\end{equation}
	For any $\eta\in H_0^1\left(B_{4r}(\tilde X_0)\right)$, we have
	\begin{equation*}
		\begin{aligned}
			&\left|\int_{B_{4r}(\tilde X_0)}\nabla\Psi\cdot\nabla\eta+	G\eta~dX\right|\\
			\leq&	\left|\int_{B_{4r}^\varepsilon(\tilde X_0)}\nabla\Psi\cdot\nabla\eta+	G\eta~dX\right|+\left|	\int_{B_{4r}(\tilde X_0)\setminus B_{4r}^\varepsilon(\tilde X_0)}\nabla\Psi\cdot\nabla\eta+G\eta~dX\right|\\
			:=&I_1^\varepsilon+I_2^\varepsilon.
		\end{aligned}
	\end{equation*}
	According to \eqref{f9} and \eqref{f10}, one has
	\begin{equation}\label{f14}
		\begin{aligned}
			I_1^\varepsilon&\leq\int_{-4r+x_0}^{4r+x_0}\int_{\partial B_1(0)}|\nabla\Psi|\varepsilon^3|\eta|~d\mathcal{H}^3dx_1\leq C\varepsilon^2\to0,
		\end{aligned}
	\end{equation}
	as $\varepsilon\to0$.
	Moreover, one  can utilize \eqref{f9} and \eqref{f12} to obtain that
	\begin{equation*}
		I_2^\varepsilon\leq\int_{-4r+x_0}^{4r+x_0}\int_{0}^{\varepsilon}\int_{\partial B_1(0)}|\nabla\Psi||\nabla\eta|\rho^3+|G||\eta|\rho^3~d\mathcal{H}^3d\rho dx_1\leq C\varepsilon^3\to0,
	\end{equation*}
	as $\varepsilon\to0,$ which together with \eqref{f14} implies that the claim \eqref{f13} is true. Combining \eqref{f12} with Theorem 8.24 in \cite{GT}, we then reach that
	\begin{equation}\label{f15}
		\Psi\in C^\gamma\left(B_{2r}(\tilde X_0)\right)\text{\quad for some $\gamma\in(0,1).$}
	\end{equation}
	
	We proceed to verify that
	\begin{equation}\label{f16}
		G\in  C^\gamma\left(B_{2r}\left(\tilde X_0\right)\right).
	\end{equation}
	
	A direct calculation gives that
	\begin{equation*}
		\partial_sG(s,t)=\mathcal{B}''\left(st\right)t+\frac{\Lambda\left(st\right)\Lambda'\left(st\right)}{s^2}-\frac{t\left[\Lambda'\left(st\right)\right]^2+t\Lambda\left(st\right)\Lambda''\left(st\right)}{s},
	\end{equation*}
	and
	\begin{equation*}
			\partial_tG(s,t)=\mathcal{B}''\left(st\right)s-\left[\Lambda'\left(st\right)\right]^2-\Lambda\left(st\right)\Lambda''\left(st\right).
	\end{equation*}
	By virtue of \eqref{b13}, one has
	\begin{equation}\label{f17}
		\left|\mathcal{B}''\left(|x'|^2\Psi(\tilde X)\right)\right|\leq CF^*.
	\end{equation}
	Moreover, it follows from \eqref{b4} and \eqref{b10} that
	\begin{equation*}
		\left|\Lambda\left(|x'|^2\Psi(\tilde X)\right)\right|\leq C|x'|^3,\quad \left|\Lambda'\left(|x'|^2\Psi(\tilde X)\right)\right|\leq C|x'|\text{ and }	\frac{\Lambda\left(|x'|^2\Psi(\tilde X)\right)\Lambda''\left(|x'|^2\Psi(\tilde X)\right)}{|x'|^2}\leq C,
	\end{equation*}
	which together with \eqref{f17} implies that
	\begin{equation}\label{f18}
		|\partial_{s}G(|x'|^2,\Psi(\tilde X))|\leq C_1 \text{\quad and\quad}|\partial_{t}G(|x'|^2,\Psi(\tilde X))|\leq C_2.
	\end{equation}
 By virtue of  \eqref{f15} and \eqref{f18}, one has
	\begin{equation*}
		\begin{aligned}
			&\left|G\left(|x_1'|^2,\Psi(\tilde X_1)\right)-G\left(|x_2'|^2,\Psi(\tilde X_2)\right)\right|\\
			\leq& C_1||x_1'|^2-|x_2'|^2|+C_2|\Psi\left(\tilde X_1\right)-\Psi\left(\tilde X_2\right)|\\
			\leq& C|\tilde X_1-\tilde X_2|^\gamma,
		\end{aligned}
	\end{equation*}
	which gives that \eqref{f16} is true.
	Therefore, by the standard elliptic regularity theory and \eqref{f12}, one has
	\begin{equation*}
		\Psi(\tilde X)\in C^{2,\gamma} \left(B_{2r}(\tilde X_0)\right),
	\end{equation*}
	and
	\begin{equation*}
		||\Psi||_{C^{2,\gamma}(B_r(\tilde X_0))}\leq C\left(||\Psi||_{L^\infty(B_{2r}(\tilde X_0))}+\bar C\right)\leq C.
	\end{equation*}
	
	Then for any $d_1<d_2<b$, one has
	\begin{equation*}
		\begin{aligned}
			\left[\frac{\nabla\psi_\lambda}{y}\right]_{C^\gamma\left(\left(d_1,d_2\right)\times(0,r)\right)}&=\left[(y\partial_x\varphi,2\varphi+y\partial_y\varphi)\right]_{C^\gamma\left(\left(d_1,d_2\right)\times(0,r)\right)}\\
			&\leq C\left(\left[\varphi\right]_{C^\gamma\left(\left(d_1,d_2\right)\times(0,r)\right)}+\left[\nabla\varphi\right]_{C^\gamma\left(\left(d_1,d_2\right)\times(0,r)\right)}\right)\\
			&\leq C(d_2-d_1),
		\end{aligned}
	\end{equation*}
	which gives that $(u,v)$ is Hölder continuous up to the axis $I\setminus B.$
	
	Moreover, we conclude that
	\begin{equation*}
		\lim\limits_{y\to0^+}\frac{\partial_x\psi_\lambda(x,y)}{y}=\lim\limits_{y\to0^+}y\partial_x\varphi=0.
	\end{equation*}
	
	\textbf{Step 2. }In this step, we prove \eqref{f4}.
	
	To this end, we shall derive a uniform estimate of $\psi_\lambda$ near the point $B$ in the following.
	Recalling that $g(y)\in C^{2,\alpha}\left([0,a]\right)$,  one has $|g'(0)|<\infty.$
	This implies that $I$ and the tangent line to $N$ at $B$ form an angle $\theta_0=\pi-\arccot g'(0)\in\left(0,\pi\right).$
	
	We establish a polar coordinate system at point $B$, with the polar axis being the ray from $B$ along the negative $x$-axis, and the clockwise direction designated as positive.
	Denote
	\begin{equation*}
		x-b=-r\cos\theta \text{\quad and\quad}y=r\sin\theta,
	\end{equation*}
	where $r=\sqrt{\left(x-b\right)^2+y^2}$. Moreover, set
	\begin{equation*}
		E_{r_1,\theta_1}=\left\{(r,\theta)\mid0<\theta<\theta_1,0<r<r_1\right\}\text{\quad and\quad}E_{r_1}=\Omega\cap B_{r_1}\left(B\right),
	\end{equation*}
	where $\theta_1=\frac{\theta_0+\pi}{2}\in\left(0,\pi\right).$ It is easy to check that
	\begin{equation*}
		E_{r_1}\subset E_{r_1,\theta_1} \text{ for some sufficiently small }r_1.
	\end{equation*}
	Then $\psi(r,\theta)=\psi_\lambda\left(b-r\cos\theta,r\sin\theta\right)$ satisfies
	\begin{equation*}
		\frac{\partial^2\psi}{\partial r^2}+\frac{1}{r^2}\left(\frac{\partial^2\psi}{\partial\theta^2}-\cot\theta\frac{\partial\psi}{\partial\theta}\right)-r\sin\theta f\left(\psi,r\sin\theta\right)=0\text{\quad in }E_{r_1}.
	\end{equation*}
	
	Next, we introduce a barrier function
	\begin{equation*}
		\mathcal{F}(r,\theta)=M_0r^{2+\sigma}\exp\left\{-\varepsilon\tan^2\frac{\theta}{2}\right\}\sin^2\theta.
	\end{equation*}
	Here, we set
	\begin{equation*}
		3\sigma+\sigma^2=\varepsilon=\frac{1}{2}\min\left\{\frac{\cos^6\frac{\theta_1}{2}}{\sin^2\frac{\theta_1}{2}},1\right\},
	\end{equation*}
	and the constant $M_0$ will be determined subsequently.
	Denote $$L=\frac{\partial^2}{\partial r^2}+\frac{1}{r^2}\left(\frac{\partial^2}{\partial \theta^2}-\cot\theta\frac{\partial}{\partial\theta}\right).$$
	It follows that
	\begin{equation*}
		\begin{aligned}
			L\left(\mathcal{F}\right)&\leq M_0r^\sigma\exp\left\{-\varepsilon\tan^2\frac{\theta}{2}\right\}\sin^2\theta\left(3\sigma+\sigma^2-2\varepsilon+\varepsilon^2\frac{\sin^2\frac{\theta}{2}}{\cos^6\frac{\theta}{2}}\right)\\
			&\leq\varepsilon M_0\exp\left\{-\varepsilon\tan^2\frac{\theta}{2}\right\}\left(-1+\varepsilon\frac{\sin^2\frac{\theta}{2}}{\cos^6\frac{\theta}{2}}\right)r^\sigma\sin^2\theta\\
			&\leq-\frac{1}{2}\varepsilon M_0\exp\left\{-\varepsilon\tan^2\frac{\theta}{2}\right\}r^\sigma\sin^2\theta.\\
		\end{aligned}
	\end{equation*}
	In view of \eqref{f11}, one has
	\begin{equation*}
		|r\sin\theta f(\psi,r\sin\theta)|\leq  C_3r^2\sin^2\theta.
	\end{equation*}
	Hence, we derive that
	\begin{equation*}
		L(\mathcal{F})\leq-C_3r^2\sin^2\theta\leq r\sin\theta f(\psi,r\sin\theta)\text{\quad in }E_{r_1},
	\end{equation*}
	provided that $r_1\leq\left(\frac{\varepsilon M_0\exp\left\{-\varepsilon\tan^2\frac{\theta_1}{2}\right\}}{2C_3}\right)^{\frac{1}{2-\sigma}}$.
	
	Moreover, taking $M_0\geq\hat Cr_1^{-\sigma}\exp\left\{\varepsilon\tan^2\frac{\theta_1}{2}\right\} $, one can apply  statement (4) in Theorem \ref{T6.1} to deduce that
	\begin{equation*}
		\psi_\lambda(x,y)=\psi(r,\theta)\leq \hat C r_1^2\sin^2\theta\leq\mathcal{F}(r_1,\theta)\leq M_0r_1^\sigma y^2\text{\quad on }\partial B_{r_1}(B)\cap\Omega,
	\end{equation*}
	which together with the maximum principle gives that
	\begin{equation}\label{f19}
		\psi_\lambda(x,y)\leq\mathcal{F}(r,\theta)\leq M_0 r^\sigma y^2\leq M_0\left((x-b)^2+y^2\right)^{\frac{\sigma}{2}}y^2\text{\quad in }E_{r_1}.
	\end{equation}
	
	For any sequences $\{x_n\}$ and $\{y_n\}$ with $x_n\to b^-$ and $y_n\to0^+$ as $n\to\infty$, we consider
	\begin{equation*}
		\psi_n(\bar x,\bar y)=\frac{\psi_\lambda\left(x_n+y_n\bar x,y_n\bar y\right)}{y_n^2},
	\end{equation*}
	which satisfies that
	\begin{equation*}
		\Delta\psi_n-\frac{1}{\bar y}\frac{\partial\psi_n}{\partial\bar y}-y_n\bar yf\left(y_n^2\psi_n,y_n\bar y\right)=0\text{\quad in }E_n,
	\end{equation*}
	and
	\begin{equation*}
		\psi_n=0\text{\quad on }N_n,
	\end{equation*}
	where $E_n=B_2(0)\cap\{(\bar x,\bar y)\mid\bar x<g_n(\bar y),\bar y>0\}$ and $N_n:\bar x=g_n(\bar y)=\frac{g(y_n\bar y)-x_n}{y_n}.$
	
	By virtue of \eqref{f6}, one has
	\begin{equation*}
		\left|\nabla\psi_n\left(\bar x,\bar y\right)\right|=\frac{\left|\nabla\psi_\lambda(x_n+y_n\bar x,y_n\bar y)\right|}{y_n\bar y}\bar y\leq C\bar y\text{\quad in }E_n,
	\end{equation*}
	where the constant $C$ is independent of $n.$ This implies that there exists a subsequence $\{\psi_n\}$ such that
	\begin{equation*}
		\psi_n\to\psi_0\text{\quad uniformly in }E_n.
	\end{equation*}
	It follows from \eqref{f19} that
	\begin{equation*}
		\psi_n\left(\bar x,\bar y\right)\leq M_0\left((x_n+y_n\bar x-b)^2+y_n^2\bar y^2\right)^{\frac{\sigma}{2}}\bar y^2\text{\quad in }\bar E_n,
	\end{equation*}
	where $\bar E_n=B_{\frac{r_1}{y_n}}\left(\frac{b-x_n}{y_n},0\right)\cap\{(\bar x,\bar y)\mid\bar x<g_n(\bar y),\bar y>0\}.$ By means of $x_n\to b^-$ and $y_n\to0^+$ as $n\to\infty$, we have
	\begin{equation*}
		\Omega\cap B_{2y_n}(x_n,0)\subset E_{r_1}\text{ for sufficiently large $n$,}
	\end{equation*}
	which implies that
	\begin{equation*}
		E_n\subset\bar E_n \text{ for sufficiently large $n$.}
	\end{equation*}
	Hence, we obtain that
	\begin{equation}\label{f20}
		\psi_0(\bar x,\bar y)=\lim\limits_{n\to\infty}\psi_n(\bar x,\bar y)=0\text{\quad in $B_2(0)$}.
	\end{equation}
	Noting that $g_n'(\bar y)=g'(y_n\bar y)$ and $g$ is $C^{2,\alpha}$-smooth, we deduce that
	\begin{equation*}
		\left|\left|\psi_n\right|\right|_{C^{2,\alpha}\left(\overline{B_{\frac{1}{4}}(0,1)\cap\{\bar x<g_n(\bar y)\}}\right)}\leq C\left(||\psi_n||_{L^\infty\left(E_n\right)}+F_0\right)\leq C,
	\end{equation*}
	for sufficiently large $n$, where the constant $C$ is independent of $n.$ This together with \eqref{f20}
	yields that
	\begin{equation*}
		\lim\limits_{n\to\infty}\frac{|\nabla\psi_\lambda(x_n,y_n)|}{y_n}=\lim\limits_{n\to\infty}\left|\nabla\psi_n(0,1)\right|=0.
	\end{equation*}
\end{proof}
Next, we present the proof of Theorem \ref{T1.1} and thereby establish the existence  of the solution to the cavity flow with swirl.

\textbf{Proof of Theorem \ref{T1.1}.}
\begin{proof}
\textbf{Step 1.} In this step, we will establish the asymptotic behavior of $\psi_\lambda$ in the upstream and the downstream.

The minimality of $\psi_\lambda$ implies that
\begin{equation*}
	\mathrm{div}\left(\frac{\nabla\psi_\lambda}{y}\right)=f(\psi_\lambda,y)\text{\quad in }\Omega_0.
\end{equation*}
Let
\begin{equation*}
u(x,y)=\frac{1}{y}\partial_y\psi_\lambda(x,y),\ v(x,y)=-\frac{1}{y}\partial_x\psi_\lambda(x,y)\text{ and } w(x,y)=\frac{1}{y}\Lambda(\psi_\lambda(x,y)).
\end{equation*}
 Bernoulli's law \eqref{b14} gives that
\begin{equation*}
	p(x,y)=\mathcal{B(\psi_\lambda)}-\frac{\Lambda^2(\psi_\lambda)}{2y^2}-\frac{1}{2}\left|\frac{\nabla\psi_\lambda}{y}\right|^2.
\end{equation*}
By virtue of Lemma \ref{L6.2}, we obtain that $(u,v,w,p)\in\left(C^{1,\alpha}(\Omega_0)\cap C^0(\overline{\Omega_0})\right)^4$.
Next, we consider the blow-up sequence
\begin{equation*}
	\psi_n(x,y)=\psi_\lambda(x-n,y)\text{\quad for  sufficiently large }n
\end{equation*}
and set $E=\{(x,y)\mid-\infty<x<+\infty,\ 0<y<H\}$. The elliptic estimates yield that  there exists a subsequence $\{\psi_n\},$ such that
\begin{equation*}
	\psi_n(x,y)\to\psi_0(x,y)\text{\quad in $C^{2,\alpha}(E_1)$},
\end{equation*}
where $E_1\subset\subset E$.
Here $\psi_0$ is a solution to the problem
\begin{equation}\label{f21}
	\left\{
	\begin{aligned}	
		&\mathrm{div}\left(\frac{\nabla\psi_0}{y}\right)=f(\psi_0,y)\text{\quad in }E;\\
		&\psi_0(x,0)=0;\ \psi_0(x,H)=Q.
	\end{aligned}
	\right.
\end{equation}
It is easy to check that $\bar\psi(y)=\int_{0}^{y}tu_0(t)\ dt$ is a solution to \eqref{f21}.
Hence, it follows from Lemma \ref{LA.2} that $\psi_0=\bar\psi(y)$ is the unique solution to \eqref{f21}.
For any $S>0$, by virtue of  Bernoulli's law \eqref{b14} for any $|x|\leq S$ and $y\in(0,H)$, one has
\begin{equation*}
	\begin{aligned}
		\lim\limits_{n\to\infty}p(x-n,y)&=\lim\limits_{n\to\infty}\frac{u_0^2(\kappa(\psi_n(x,y)))+w_0^2(\kappa(\psi_n(x,y)))}{2}+\lim\limits_{n\to\infty}p_0(\kappa(\psi_n(x,y)))\\
		&\quad-\lim\limits_{n\to\infty}\frac{\Lambda^2(\psi_n(x,y))}{2y^2}-\frac{1}{2}\left|\frac{\nabla\psi_n}{y}\right|^2\\
		&=\frac{u_0^2(\kappa(\psi_0))+w_0^2(\kappa(\psi_0))}{2}+p_0(\kappa(\psi_0))-\frac{\Lambda^2(\psi_0)}{2y^2}-\frac{(\psi_0'(y))^2}{2y^2}\\
		&=p_0(y),
	\end{aligned}
\end{equation*}
where we used the fact that $\kappa$ satisfies \eqref{b3}.
By using the uniqueness of $\psi_0$ again, we deduce that
\begin{equation*}
\nabla\psi_\lambda\to\nabla\psi_0=(0,yu_0(y)),\ \Lambda(\psi_\lambda)\to yw_0(y)\text{ and }p(x,y)\to p_0(y),
\end{equation*}
and
\begin{equation*}
	\nabla u(x,y)\to(0,u_0'(y)),\ \nabla v(x,y)\to(0,0),\ \nabla w(x,y)\to(0,w_0'(y))\text{ and }\nabla p(x,y)\to\left(0,\frac{w_0^2(y)}{y}\right)
\end{equation*}
uniformly in any compact subset of $(0,H)$ as $x\to-\infty$.

Similarly, we set
\begin{equation*}
\tilde\psi_n(x,y)=\psi_\lambda(x+n,y)\text{\quad for  sufficiently large }n,
\end{equation*}
and $\tilde{E}=\{(x,y)\mid-\infty<x<+\infty,\ h<y<H\}$. Then the blow-up limit $\psi_1$ of $\{\tilde \psi_n\}$ is a solution  to the problem
\begin{equation}\label{f22}
	\left\{
	\begin{aligned}
		&\mathrm{div}\left(\frac{\nabla\psi_1}{y}\right)=f(\psi_1,y)\text{\quad in } \tilde E;\\
		&\psi_1(x,h)=0;\ \psi_1(x,H)=Q.
	\end{aligned}
	\right.
\end{equation}
Let $w_1$, $p_1$  and $u_1$ be defined as in Remark \ref{R2.4}. Moreover, denote
\begin{equation*}
	\psi_1(y)=\int_{h}^{y}tu_1(t)\ dt.
\end{equation*}
It is easy  to check that $\psi_1(y)$ is a solution to \eqref{f22}.
By using Lemma \ref{LA.2} again, we reach that
$\psi_1(y)$ is the  unique solution to \eqref{f22}.

Applying  Bernoulli's law  to any $|x|\leq S$ and $y\in(h,H)$, one has
\begin{equation*}
\begin{aligned}
\lim\limits_{n\to\infty}p(x+n,y)&=\frac{u_1^2(\chi(\kappa(\psi_1);\lambda))+w_1^2(\chi(\kappa(\psi_1);\lambda))}{2}+p_1(\chi(\kappa(\psi_1);\lambda))-\frac{\Lambda^2(\psi_1)}{2y^2}-\frac{(\psi_1'(y))^2}{2y^2}\\
&=p_1(y),
\end{aligned}
\end{equation*}
where $\chi(s;\lambda)$ is defined as in Subsection 2.2.

Reapplying the uniqueness of $\psi_1$, one has
\begin{equation*}
	\nabla\psi_\lambda\to\nabla\psi_1=(0,yu_1(y)),\ \Lambda(\psi_\lambda)\to yw_1(y) \text{ and }p(x,y)\to p_1(y),
\end{equation*}
and
\begin{equation*}
	\nabla u(x,y)\to(0,u_1'(y)),\ \nabla v(x,y)\to(0,0),\ \nabla w(x,y)\to(0,w_1'(y))\text{ and }\nabla p(x,y)\to\left(0,\frac{w_1^2(y)}{y}\right).
\end{equation*}

\textbf{Step 2.}
	$v=-\frac{1}{y}\partial_x\psi_\lambda>0$ in $\overline{\Omega_0}\setminus\{I\cup L_2\}$.

	It follows that $\partial_x\psi_\lambda$ satisfies the elliptic equation
	\begin{equation*}
	\mathrm{div}\left(\frac{\nabla(\partial_x\psi_\lambda)}{y}\right)=\partial_x\psi_\lambda\partial_{\psi_\lambda}f(\psi_\lambda,y)\text{\quad in }\Omega_0.
	\end{equation*}
	Thus, Theorem \ref{TA.1} implies that $\partial_x\psi_\lambda<0$ in $\Omega_0$ due to $\partial_x\psi_\lambda\leq0$ in $\Omega_0.$ Since $\psi_\lambda(x,y)$ takes its minimal value $0$ on the obstacle boundary $N$,  one can apply Hopf's lemma to derive that
	\begin{equation*}
		\partial_x\psi_\lambda=\partial_x\psi_\lambda(g(y),y)=-\frac{\partial\psi_\lambda(g(y),y)}{\partial\nu}\frac{1}{\sqrt{1+(g'(y))^2}}<0\text{\quad on }N\setminus A,
	\end{equation*}
	where $\nu=\frac{(-1,g'(y))}{\sqrt{1+(g'(y))^2}}$ is the inner normal vector to $N$.
	
	Similarly, we can show that
	\begin{equation*}
		\partial_x\psi_\lambda=\frac{-\lambda y}{\sqrt{1+(g'(y))^2}}<0\text{\quad at }A,
	\end{equation*}
	due to $|g'(a)|<+\infty.$
	
	Next, we verify that $\partial_x\psi_\lambda<0$ on the free boundary $\Gamma_\lambda$.
	Assume that  there exists a point $X_0\in\Gamma_\lambda$ such that $\partial_x\psi_\lambda(X_0)=0$. Since $\Gamma_\lambda$ is $C^{2,\varsigma}$-smooth at $X_0$, it follows from Hopf's lemma that
	\begin{equation}\label{f23}
		\partial_{xy}\psi_\lambda=\frac{\partial(\partial_x\psi_\lambda)}{\partial\nu}<0\text{\quad at }X_0,
	\end{equation}
	where we choose $\nu=(0,1)$ as the inner normal vector of  $\Gamma_\lambda$ at $X_0$ without loss of generality.
	
	On the other hand, one has
	\begin{equation*}
		|\nabla\psi_\lambda|^2=\lambda^2y^2\text{\quad  on the free boundary $\Gamma_\lambda$},
	\end{equation*}
	which implies that
	\begin{equation*}
		2\partial_y\psi_\lambda\partial_{xy}\psi_\lambda=2\left(\partial_x\psi_\lambda\partial_{xx}\psi_\lambda+\partial_y\psi_\lambda\partial_{xy}\psi_\lambda\right)=\frac{\partial}{\partial s}\left((\partial_x\psi_\lambda)^2+(\partial_y\psi_\lambda)^2\right)=0\text{\quad at $X_0$},
	\end{equation*}
	where $s=(1,0)$ is the tangential vector of $\Gamma_\lambda$ at $X_0$. This contradicts \eqref{f23}.

Combining Step 2 with the implicit function theorem, we reach that $k_\lambda(y)$ is $C^1$-smooth for any $y\in(a,h)$.

By means of the results in Step 1, Step 2, Proposition \ref{P2.1} and Theorem \ref{T6.1}, one can derive that $(u,v,w,p)$ satisfies the Euler equations \eqref{a2}, and fulfills Definition \ref{d1.1} and Theorem \ref{T1.1}.
\end{proof}	
Finally, we prove the uniqueness of $\lambda$.

\begin{lemma}\label{L6.3}
Let $(\psi_{1},\Gamma_{1},\lambda_1)$ and $(\psi_{2},\Gamma_{2},\lambda_2)$ be two solutions to the axisymmetric incompressible cavity flow problem with
\begin{equation*}
	\Gamma_i=D\cap\partial\{\psi_i>0\}:x=k_i(y)\ (a<y<h_i),\ i=1,2.
\end{equation*}
Then $\lambda_1=\lambda_2$.
\end{lemma}
\begin{proof}
Without loss of generality, suppose for contradiction that $\lambda_1>\lambda_2$. It follows from the monotonicity of $h$ with respect to $\lambda$ that
\begin{equation*}
h_1>h_2,
\end{equation*}
where $h_i$ is the asymptotic height of $\Gamma_i$, $i=1,2.$

For any $\varepsilon>0$, we consider
\begin{equation*}
	\psi_1^\varepsilon(x,y)=\psi_1(x+\varepsilon,y),
\end{equation*}
and set
\begin{equation*}
\Omega_1=\Omega\cap\{\psi_1>0\},\ \Omega_1^\varepsilon=\{(x,y)\mid(x+\varepsilon,y)\in\Omega_1\} \text{ and }\Gamma_1^\varepsilon=\{(x,y)\mid(x+\varepsilon,y)\in\Gamma_1\}.
\end{equation*}
Let $\varepsilon_0$ be the smallest number such that
\begin{equation*}
	\Omega\cap\{\psi_1^{\varepsilon_0}>0\}\subset\Omega\cap\{\psi_2>0\},
\end{equation*}
and there exists a point $X_0=(x_0,y_0)\in\overline{\Omega_1^{\varepsilon_0}}$ such that $\psi_1^{\varepsilon_0}(X_0)=\psi_2(X_0)$. Notice that
\begin{equation*}
\mathrm{div}\left(\frac{\nabla\psi_1^{\varepsilon_0}}{y}\right)=f(\psi_1^{\varepsilon_0},y)\text{\quad and\quad}\mathrm{div}\left(\frac{\nabla\psi_2}{y}\right)=f(\psi_2,y) \text{\quad in }\Omega\cap\{\psi_1^{\varepsilon_0}>0\}.
\end{equation*}
It is easy to see that 	$\psi_1^{\varepsilon_0}$  and $\psi_2$ have the same asymptotic behavior as $x\to-\infty$. Moreover, the asymptotic behavior of $\psi_\lambda$ in the downstream implies that
\begin{equation*}
	\psi_1^{\varepsilon_0}<\psi_2\text{\quad as }x\to+\infty.
\end{equation*}
Therefore, we can utilize statement (1) in Theorem \ref{TA.1} to deduce that
\begin{equation}\label{f24}
 \psi_1^{\varepsilon_0}\leq\psi_2\text{\quad in\quad} \Omega\cap\{\psi_1^{\varepsilon_0}>0\}.
 \end{equation} Moreover, the  statement (2) in Theorem \ref{TA.1} implies that $\psi_1^{\varepsilon_0}<\psi_2$  in $\Omega\cap\{\psi_1^{\varepsilon_0}>0\}$. Then we can take the point $X_0\in\Gamma_1^{\varepsilon_0}\cap\Gamma_2$ for $\varepsilon_0>0$ and take $X_0=A$ for $\varepsilon_0=0$. Hence, one can apply \eqref{f24} to obtain that
 \begin{equation*}
 \lambda_2=\left|\frac{1}{y}\frac{\partial\psi_2}{\partial\nu}\right|\geq	\left|\frac{1}{y}\frac{\partial\psi_1^{\varepsilon_0}}{\partial\nu}\right|=\lambda_1\text{\quad at }X_0,
 \end{equation*}
 which leads to a contradiction.
\end{proof}
With the aid of Lemma \ref{L6.3}, we complete the proof of Theorem \ref{T1.2}.
	\appendix
	\section{The comparison principle}\label{sa}
	In this appendix, we establish weak and strong comparison principles
	for the semilinear elliptic equation satisfied by the stream function.
	We also prove the uniqueness of solutions to the corresponding
	Dirichlet problem in an infinite strip under the prescribed upper bound.
	
	\begin{theorem}\label{TA.1}
Suppose that	$\psi_1,~\psi_2\in H^1(\Omega_{\mu,R})$ satisfy
  $$\int_{\Omega_{\mu,R}}\frac{\nabla\psi_1\cdot\nabla\eta}{y}+f(\psi_1,y)\eta~dX\leq 0\ \text{and}\ \int_{\Omega_{\mu,R}}\frac{\nabla\psi_2\cdot\nabla\eta}{y}+f(\psi_2,y)\eta~dX\geq 0,$$
  for any $\eta\in H_0^1(\Omega_{\mu,R})$ with $\eta\geq 0$.
 Then the following statements hold:

  $(1)$ if
 $$\psi_1\leq\psi_2\text{\quad on } \partial\Omega_{\mu,R},$$
   then $\psi_1\leq\psi_2$ in $ \Omega_{\mu,R}$,

   $(2)$ if $$\psi_1\leq\psi_2\text{\quad in } \Omega_{\mu,R},$$then either $\psi_1<\psi_2$  or $\psi_1\equiv\psi_2$ in $\Omega_{\mu,R}$.
	\end{theorem}
	\begin{proof}
 (1). Let $\eta=\left(\psi_1-\psi_2\right)^+\in H_0^1(\Omega_{\mu,R})$. It follows  that
		\begin{equation*}
		\int_{\Omega_{\mu,R}}\frac{\left|\nabla\eta\right|^2}{y}~dX+\int_{\Omega_{\mu,R}}\left(f\left(\psi_1, y\right)-f\left(\psi_2,y\right)\right)\eta~dX\leq 0,
		\end{equation*}
		therefore,
		\begin{equation}\label{A1}
			\int_{\Omega_{\mu,R}}\frac{\left|\nabla\eta\right|^2}{y}~dX\leq-\int_{\Omega_{\mu,R}} C\left(X\right)(\psi_1-\psi_2)\eta~dX,
		\end{equation}
		where
		\begin{equation*}
		 C\left(X\right)=\int_{0}^{1}\partial_zf\left(t\psi_1+(1-t)\psi_2,y\right)\ dt.
		\end{equation*}
		Next, we proceed to estimate $-C(X)$. It follows that
		\begin{equation*}
		\begin{aligned}
&\partial_zf\left(t\psi_1+(1-t)\psi_2,y\right)\\
=&\frac{y}{\zeta u_0(\zeta)}\left(\frac{u_0'(\zeta)}{\zeta}\right)'+\frac{y\left(\zeta(w_0'(\zeta))^2+3w_0(\zeta)w_0'(\zeta)+\zeta w_0(\zeta)w_0''(\zeta)\right)}{u_0^2(\zeta)\zeta}\left(\frac{1}{\zeta^2}-\frac{1}{y^2}\right)\\
	&+\frac{y\left(\zeta w_0(\zeta)w_0'(\zeta)+w_0^2(\zeta)\right)}{u_0^3(\zeta)\zeta}\left(\frac{u_0'(\zeta)}{y^2}-\frac{u_0'(\zeta)\zeta+2u_0(\zeta)}{\zeta^3}\right),
		\end{aligned}	
		\end{equation*}
		where $\zeta=\kappa\left(t\psi_1+(1-t)\psi_2\right)$. Similar to the proof of \eqref{b13}, we derive that
		\begin{equation*}
		-C(X)\leq
			\frac{C_0||w_0||_{C^2\left([0,H]\right)}}{y}\leq\frac{C_0\delta_1}{y},
		\end{equation*}
		which together with \eqref{A1} yields that
		\begin{equation*}
			\begin{aligned}
			\int_{\Omega_{\mu,R}}\frac{\left|\nabla\eta\right|^2}{y}~dX&\leq C_0\delta_1\int_{\Omega_{\mu,R}}\frac{\eta^2}{y^2}y~dX\\
		&\leq C_1H\delta_1\int_{\Omega_{\mu,R}}|\nabla\eta|^2\ dX,
			\end{aligned}
		\end{equation*}
		where we used the Hardy inequality (see Theorem 21.3 in \cite{OK}).
		Hence,
		\begin{equation*}
		\int_{\Omega_{\mu,R}}\left|\nabla\eta\right|^2~dX\leq C_1H^2\delta_1\int_{\Omega_{\mu,R}}\left|\nabla\eta\right|^2~dX.
		\end{equation*}
	This implies $$\eta=\left|\nabla\eta\right|=0\text{\quad in } \Omega_{\mu,R},$$provided that $\delta_1\leq\frac{1}{2C_1H^2}$.
	
	(2). 	It follows from $\psi_1\leq\psi_2$ in  $\Omega_{\mu,R}$ that
	\begin{equation*}
		\begin{aligned}
			\mathrm{div}\left(\frac{\nabla\left(\psi_1-\psi_2\right)}{y}\right)&\geq f(\psi_1,y)-f(\psi_2,y)\\
			&=\left(C^+\left(X\right)-C^-\left(X\right)\right)\left(\psi_1-\psi_2\right)\\
			&\geq C^+\left(X\right)\left(\psi_1-\psi_2\right),
		\end{aligned}
	\end{equation*}
	where $$C\left(X\right)=\int_{0}^{1}\partial_zf\left(t\psi_1+(1-t)\psi_2,y\right)~dt,$$
	$C^+\left(X\right)=\max\{0,C\left(X\right)\}$ and $C^-\left(X\right)=-\min\{0,C\left(X\right)\}$.
	
	If there exists a domain ${E}\subset \Omega_{\mu,R}$  such that
	$$\sup\limits_{ E}\left(\psi_1-\psi_2\right)=\sup\limits_{ \Omega_{\mu,R}}\left(\psi_1-\psi_2\right)=0,$$ then Theorem 8.19 in \cite{GT} yields that $\psi_1\equiv\psi_2$ in $\Omega_{\mu,R}.$
	\end{proof}
	\begin{remark}
	Assertion (2) of Theorem A.1 remains valid with $\Omega_{\mu,R}$ replaced by the unbounded domain $\Omega$.
	\end{remark}
	\begin{lemma}\label{LA.2}
	 Let $E=\left\{(x,y)\mid-\infty<x<+\infty,\ 0<y<H\right\}$.  Then the solution to the Dirichlet problem
		\begin{equation}\label{A2}
			\left\{
			\begin{aligned}
				\mathrm{div}\left(\frac{\nabla\phi}{y}\right)=f(\phi,y)\text{\quad in }E;\\
				\phi(x,0)=0;\quad \phi(x,H)=Q,
			\end{aligned}
			\right.
		\end{equation}
		is unique, where $\phi\in C^{2,\alpha}(E)$ and satisfies $\phi\leq\bar\psi(y)=\int_{0}^{y}tu_0(t)\ dt$.
	\end{lemma}
	\begin{proof}
		Suppose that the functions  $\phi_i\in C^{2,\alpha}(E)\ (i=1,2)$  satisfy $\phi_i\leq\bar\psi(y)$ and \eqref{A2}.   By utilizing the similar arguments in Lemma \ref{L3.1}, one has
		\begin{equation}\label{A3}
			\frac{|\nabla\phi_i(x,y)|}{y}\leq C \text{\quad in }E\cap\left\{y<\frac{a}{4}\right\},
		\end{equation}
		where the constant $C$ is independent of $y$.
		
		Set $\varphi=\phi_1-\phi_2$. We derive that
		\begin{equation}\label{A4}
			\left\{
			\begin{aligned}
				&\mathrm{div}\left(\frac{\nabla\varphi}{y}\right)=C(X)\varphi\text{\quad in }E;\\
				&\varphi(x,0)=0;\quad \varphi(x,H)=0,
			\end{aligned}
			\right.
		\end{equation}
		where $C(X)=\int_{0}^{1}\partial_zf(t\phi_1+(1-t)\phi_2,y)\ dt$.
		
		Let $\eta(x)\in C_c^\infty(\mathbb{R})$ be a cutoff function satisfying
		$$\eta=1 \text{\quad if\quad} |x|<l,\ \eta=0\text{\quad if\quad}|x|>l+1\text{\quad and\quad}|\eta'(x)|\leq 2.$$
		Then multiplying $\eqref{A4}_1$ by $\eta^2(x)\varphi$ and integrating by parts over $E$ yields
		\begin{equation*}
			\iint\limits_{E}\frac{|\nabla\varphi|^2}{y}\eta^2\ dX=-2\iint\limits_{E}\frac{\nabla\varphi\cdot\nabla\eta}{y}\eta\varphi\ dX-\iint\limits_{E}C(X)\eta^2\varphi^2\ dX.
		\end{equation*}
Arguing as in the proof of \eqref{b13}, one has
		\begin{equation}\label{A5}
			\begin{aligned}
				\int_{-l}^{l}\int_{0}^{H}|\nabla\varphi|^2\ dydx&\leq H\int_{-l-1}^{l+1}\int_{0}^{H}\frac{|\nabla\varphi|^2}{y}\eta^2\ dydx\\
				&\leq 4H\left(\int_{-l-1}^{-l}\int_{0}^{H}+\int_{l}^{l+1}\int_{0}^{H}\right)\frac{|\varphi|}{y}|\nabla\varphi|\ dydx\\
				&\quad+C_1H\delta_1\int_{-l-1}^{l+1}\int_{0}^{H}\frac{\varphi^2}{y}\ dydx.
			\end{aligned}
		\end{equation}
Subsequently, we extend $\varphi$ by zero to the domain $y\geq H$ so that one can apply the  Hardy inequality (see Lemma 1.3 in \cite{OK}) to deduce that
\begin{equation*}
\int_{0}^{H}\left|\frac{\varphi}{y}\right|^2\ dy=\int_{0}^{+\infty}\left|\frac{\varphi}{y}\right|^2\ dy\leq4\int_{0}^{+\infty}|\nabla\varphi|^2\ dy=4\int_{0}^{H}|\nabla\varphi|^2\ dy,
\end{equation*}
which together with \eqref{A5} implies that
		\begin{equation}\label{A6}
			\begin{aligned}
				\int_{-l}^{l}\int_{0}^{H}|\nabla\varphi|^2\ dydx\leq C\left(\int_{-l-1}^{-l}\int_{0}^{H}+\int_{l}^{l+1}\int_{0}^{H}\right)|\nabla\varphi|^2\ dydx,
			\end{aligned}
		\end{equation}
		provided that $\delta_1\leq\frac{1}{8HC_1}$. It follows from \eqref{A3} that $|\nabla\varphi|\leq C$ in $E$, then by taking $l\to+\infty$, we reach that
		\begin{equation*}
			\iint\limits_{E} |\nabla\varphi|^2\ dX<+\infty.
		\end{equation*}
		This in turn implies that the right hand side of \eqref{A6} converges  to $0$ as $l\to+\infty$. Consequently, we obtain that
		\begin{equation*}
			\iint\limits_{E}|\nabla\varphi|^2\ dX=0.
		\end{equation*}
		Hence, $\varphi\equiv0$ in $E$. 	
	\end{proof}
	\section{The bounded gradient lemma}\label{sb}
	In this appendix, we establish a uniform gradient estimate for
	$\psi_{\lambda,\mu,R}$ near the free boundary, with a constant
	independent of $Q$, $\mu$ and $R$.
	The proof relies on a linear growth estimate near the free boundary
	and interior elliptic estimates.
	
	\begin{theorem}\label{TB.1}
		For any $X_0=(x_0,y_0)\in\Gamma_{\lambda,\mu,R}$, let
		$B_s\left(X_0\right)\subset B_r\left(X_0\right)\subset\Omega_{\mu,R}$ with $0<s<r\leq \frac{y_0}{2}$. Then one has
		\begin{equation*}
			\left|\nabla\psi_{\lambda,\mu,R}\left(X\right)\right|\leq C\lambda y \text{\quad in $B_s\left(X_0\right)$}.
		\end{equation*}
		Here the constant $C$ depends on $\left(1-\frac{s}{r}\right)^{-1}$ and the constant $F_0$ from \eqref{b11}, but not on $Q$, $\mu$ and $R$.
	\end{theorem}
	\begin{proof}
		Denote $$d\left(X\right)=\mathrm{dist}\left(X,\Gamma_{
			\lambda,\mu,R}\right) \text{ and }d_0=r-s.$$
		We aim to prove that for any $X_1=(x_1,y_1)\in B_s\left(X_0\right)\cap\{\psi_{\lambda,\mu,R}>0\}$,
		\begin{equation}\label{B1}
			\psi_{\lambda,\mu,R}\left(X_1\right)\leq C\lambda y_1d\left(X_1\right),\text{\quad if }d\left(X_1\right)<d_0,
		\end{equation}
		where the constant $C$ is independent of $X_1$, $Q$, $\mu$ and $R$. To this end, assume that
		\begin{equation}\label{B2}
			\psi_{\lambda,\mu,R}\left(X_1\right)>My_1d\left(X_1\right),
		\end{equation}
		and we will establish an upper bound for $M$ in the following. It is easy to check that $$B_{d\left(X_1\right)}\left(X_1\right)\subset B_r\left(X_0\right)\cap\{\psi_{\lambda,\mu,R}>0\},$$ and there exists a point $\tilde X =\left(\tilde x,\tilde y\right)\in\Gamma_{\lambda,\mu,R}\cap\partial B_{d\left(X_1\right)}\left(X_1\right)$.
		
		For any $X=(x,y)\in B_1(0)$, set
		$$\psi_\delta\left(X\right)=\frac{\psi_{\lambda,\mu,R}\left(X_1+\delta X\right)}{\delta y_1}\text{\quad with }\delta=d\left(X_1\right),$$
		which satisfies
		\begin{equation*}
			\mathrm{div}\left(\frac{y_1\nabla\psi_\delta}{y_1+\delta y}\right)=\delta f\left(\delta y_1\psi_\delta,y_1+\delta y\right)\text{\quad in }B_1(0).
		\end{equation*}
		Moreover, the free boundary point  $\bar X=\left(\bar x,\bar y\right)=\left(\frac{\tilde x-x_1}{\delta},\frac{\tilde y-y_1}{\delta}\right)\in\partial B_1(0)\cap\partial\{\psi_\delta>0\}.$
		By virtue of \eqref{B2}, one has
		\begin{equation*}
			\psi_\delta\left(0\right)>M.
		\end{equation*}
		It is easy to check that $\frac{1}{2}\leq\frac{y_1}{y_1+\delta y}\leq3$.
	Then it follows from  Harnack's inequality in \cite{GT} that
		\begin{equation}\label{B3}
			\psi_\delta\left(X\right)\geq c_0M-C_0F_0\text{\quad in } B_{\frac{3}{4}}(0),
		\end{equation}
		where the constants $c_0$ and $C_0$ are independent of $\delta$, $y_1$, $\mu$ and $R$.
		
		Let $\varPsi$ be the solution of the following Dirichlet problem
		\begin{equation*}
			\begin{cases}
				\mathrm{div}\left(\frac{y_1\nabla\varPsi}{y_1+\delta y}\right)=\delta f\left(\delta y_1\varPsi,y_1+\delta y\right)&\text{\quad in }B_1\left(\bar X\right),\\
				\varPsi=\psi_\delta&\text{\quad outside }B_1\left(\bar X\right).
			\end{cases}
		\end{equation*}
		It follows from  Theorem \ref{T2.2} that
		\begin{equation*}
			\begin{aligned}
				\mathrm{div}\left(\frac{y_1\nabla\psi_\delta}{y_1+\delta y}\right)\geq\delta f\left(\delta y_1\psi_\delta,y_1+\delta y\right)&\text{\quad in }B_1\left(\bar X\right).\\
			\end{aligned}
		\end{equation*}
		Utilizing the similar arguments in Theorem \ref{TA.1}, we conclude that
		\begin{equation}\label{B4}
			\psi_\delta\leq\varPsi \text{\quad in }B_1\left(\bar X\right).
		\end{equation}
		Hence, the minimality of $\psi_\delta$ implies that
		\begin{equation*}
			\begin{aligned}
				0&\leq\int_{B_1(\bar X)}\frac{y_1^2}{y_1+\delta y}\left(\left|\nabla\varPsi\right|^2-\left|\nabla\psi_\delta\right|^2\right)+F\left(\delta y_1\varPsi,y_1+\delta y\right)-F\left(\delta y_1\psi_\delta,y_1+\delta y\right)~dX\\
				&\quad+\int_{B_1(\bar X)}\lambda^2\left(y_1+\delta y\right)
				\left(I_{\{\varPsi>0\}\cap D_{\mu,r}}-
				I_{\{\psi_\delta>0\}\cap D_{\mu,r}}\right)~dX\\
				&\leq\int_{B_1(\bar X)}-\frac{y_1^2}{y_1+\delta y}\left|\nabla\left(\varPsi-\psi_\delta\right)\right|^2+C\delta^2y_1^2\delta_1\left(\varPsi-\psi_\delta\right)^2+\lambda^2(y_1+\delta y)I_{\{\psi_\delta=0\}\cap D_{\mu,r}}~dX\\
				&\leq\int_{B_1(\bar X)}-\frac{y_1^2}{y_1+\delta y}\left|\nabla\left(\varPsi-\psi_\delta\right)\right|^2+\hat C\delta^2y_1^2\delta_1\left|\nabla\left(\varPsi-\psi_\delta\right)\right|^2~dX\\
				&\quad +\int_{B_1(\bar X)}\lambda^2(y_1+\delta y)I_{\{\psi_\delta=0\}\cap D_{\mu,r}}~dX,
			\end{aligned}
		\end{equation*}
		where $ D_{\mu,r}=\left\{X\mid X_1+\delta X\in D_{\mu,R}\right\}$. This yields that		\begin{equation}\label{B5}
			\begin{aligned}
				\int_{B_1(\bar X)}\left|\nabla(\varPsi-\psi_\delta)\right|^2~dX
				&\leq\frac{6\lambda^2}{y_1}\int_{B_1(\bar X)}\left(y_1+\delta y\right)I_{\{\psi_\delta=0\}\cap D_{\mu,r}}\ dX\\
				&\leq 18\lambda^2\int_{B_1\left(\bar X\right)}I_{\{\psi_\delta=0\}\cap D_{\mu,r}}~dX,
			\end{aligned}
		\end{equation}
		provided that $\delta_1\leq\frac{1}{6\hat CH^3}$.
		In view of \eqref{B3} and \eqref{B4}, we reach that
		\begin{equation*}
			\varPsi\geq\psi_\delta\geq c_0M-C_0F_0\text{\quad in } B_{\frac{3}{4}}(0)\cap B_1\left(\bar X\right).
		\end{equation*}
		Moreover, Harnack's inequality also gives that
		\begin{equation}\label{B6}
			\varPsi\geq C_1\text{\quad in }B_{\frac{1}{2}}\left(\bar X\right),
		\end{equation}
		where the constant $C_1=	c_0M-C_0F_0$.
		
		Next, we consider the auxiliary function
		\begin{equation*}
			\varphi(X)=C_0\left(e^{-\vartheta\left|X-\bar X\right|^2}-e^{-\vartheta}\right)\text{\quad for any $X\in B_1\left(\bar X\right)\setminus B_{\frac{1}{2}}\left(\bar X\right)$}.
		\end{equation*}
		It follows that
		\begin{equation*}
			\begin{aligned}
				&\mathrm{div}\left(\frac{y_1\nabla\varphi}{y_1+\delta y}\right)-\delta f\left(\delta y_1\varphi,y_1+\delta y\right)\\
				=&\frac{y_1}{y_1+\delta y}C_0e^{-\vartheta\left|X-\bar X\right|^2}\left(4\vartheta^2\left|X-\bar X\right|^2-4\vartheta+\frac{2\delta\vartheta}{y_1+\delta y}\left(y-\bar y\right)\right)\\
				&-\delta f\left(\delta y_1\varphi,y_1+\delta y\right)\\
				>&0,
			\end{aligned}
		\end{equation*}
		provided that $\vartheta$ is  sufficiently large.
		By virtue of Theorem \ref{TA.1}, we conclude that
		\begin{equation}\label{B7}
			\varPsi\left(X\right)\geq\varphi(X)\geq c_1C_0\left(1-\left|X-\bar X\right|\right) \text{\quad in }B_1\left(\bar X\right)\setminus B_{\frac{1}{2}}\left(\bar X\right),
		\end{equation}
		where the constant $c_1>0$.
		
		By combining \eqref{B6} with \eqref{B7}, one has
		\begin{equation}\label{B8}
			\varPsi\left(X\right)\geq\left(c_0M-C_0F_0\right)\left(1-\left|X-\bar X\right|\right) \text{\quad in }B_1\left(\bar X\right).
		\end{equation}
		Utilizing \eqref{B5} and \eqref{B8} together with Lemma 3.2 in \cite{AC} and Lemma 2.2 in \cite{ACF7}, we deduce the estimate
		\begin{equation*}
			M\leq C\lambda,
		\end{equation*}
		where the constant $C$ is independent of $Q$, $\mu$ and $R$. Hence, we obtain that \eqref{B1} holds.
		
		Finally, for any $X_1\in B_s(X_0)\cap\left\{\psi_{\lambda,\mu,R}>0\right\}$, we apply \eqref{B1} and distinguish two cases to conclude the proof.
		
		\textbf{Case 1. }$d\left(X_1\right)<d_0$.
		
		Denote $\psi_\delta\left(X\right)=\frac{\psi_{\lambda,\mu,R}\left(X_1+\delta X\right)}{\delta y_1}$ with $\delta=d\left(X_1\right)$.	In view of  \eqref{B1}, we find that
		$$0\leq\psi_\delta\leq\frac{C\lambda d\left(X_1+\delta X\right)\left(y_1+\delta y\right)}{\delta y_1}\leq C\lambda \text{\quad in }B_1\left(0\right),$$ which together with  the standard elliptic estimates implies that
		\begin{equation*}
			\left|\nabla\psi_{\lambda,\mu,R}\left(X_1\right)\right|=y_1\left|\nabla{\psi}_\delta\left(0\right)\right|\leq Cy_1\left(\left|\left|\psi_\delta\right|\right|_{L^{\infty}\left(B_1\left(0\right)\right)}+\delta F_0\right)\leq C\lambda y_1,
		\end{equation*}
		where the constant $C$ depends on $\left(1-\frac{s}{r}\right)^{-1}$ and $F_0$.
		
		\textbf{Case 2. }$d\left(X_1\right)\geq d_0$.
		
		Set $$\psi_{0}\left(X\right)=\frac{\psi_{\lambda,\mu,R}\left(X_1+d_0X\right)}{d_0y_1},$$which satisfies
		$$\mathrm{div}\left(\frac{y_1\nabla\psi_0}{y_1+d_0 y}\right)=d_0 f\left(d_0 y_1\psi_0,y_1+d_0 y\right)\text{\quad in }B_1(0).$$ It follows from \eqref{B1} that
		$$ 0\leq\psi_{0}\leq\frac{C\lambda d\left(X_1+d_0X\right)\left(y_1+d_0y\right) }{d_0y_1}\leq C\lambda\text{\quad in }B_1\left(0\right).$$Hence, the standard elliptic estimates  yield that
		\begin{equation*}
			\left|\nabla\psi_{\lambda, \mu,R}\left(X_1\right)\right|=y_1\left|\nabla\psi_{0}\left(0\right)\right|\leq Cy_1\left(\left|\left|\psi_{0}\right|\right|_{L^\infty\left(B_1\left(0\right)\right)}+d_0 F_0\right)\leq C\lambda y_1,
		\end{equation*}
		where the constant $C$ depends  on $\left(1-\frac{s}{r}\right)^{-1}\text{ and }F_0.$
	\end{proof}
	
	\begin{remark}\label{RB.1}
		Theorem \ref{TB.1} implies that
		\begin{equation*}
			\psi_{\lambda,\mu,R}\left(X\right)\leq C\lambda y\left|X-X_0\right|\text{\quad in }B_s\left(X_0\right).
		\end{equation*}
	\end{remark}
		
	\bigskip
	
	{\bf Conflict of interest statement.} The authors declare that they have no conflict of interest.
	
	\	
	
	{\bf Data availability statement.} The authors declare that the paper has no associated data.
	
	\
	
		{\bf AI declaration.} OpenAI’s GPT was used only for grammar, spelling and citation
			checks, with all edits reviewed to safeguard mathematical reasoning.
	\
	\bibliographystyle{plain}
    
\end{document}